\documentclass[a4paper,11pt,reqno]{amsart}
\PassOptionsToPackage{expansion=false}{microtype}
\usepackage[T1]{fontenc}
\usepackage{lmodern,amsmath,amssymb,amsthm,booktabs,mathtools,microtype}
\usepackage[top=27mm,bottom=27mm,left=28mm,right=28mm]{geometry}

\usepackage[hidelinks]{hyperref}
\hypersetup{pdfauthor={M. Fazeel Anwar},pdftitle={Extremal permanents of regular matrices, symmetric designs and girth},bookmarksnumbered=true}
\allowdisplaybreaks[2]
\newtheorem{theorem}{Theorem}[section]
\newtheorem{lemma}[theorem]{Lemma}
\newtheorem{corollary}[theorem]{Corollary}
\newtheorem{proposition}[theorem]{Proposition}
\newtheorem*{conjecture}{Conjecture}
\theoremstyle{definition}

\theoremstyle{remark}

\numberwithin{equation}{section}
\DeclareMathOperator{\per}{per}
\newcommand{\Z}{\mathbb Z}

\DeclareMathOperator{\tr}{tr}

\newcommand{\e}{\varepsilon}
\newcommand{\E}{\mathbb E}
\newcommand{\pr}{\mathbb P}
\newcommand{\op}{\mathrm{op}}
\newcommand{\T}{\mathbb T}
\newcommand{\F}{\mathcal F}
\newcommand{\A}{\mathcal A}
\newcommand{\C}{\mathcal C}
\title[Extremal permanents of regular matrices]{Extremal permanents of regular matrices, symmetric designs and girth}
\author{M. Fazeel Anwar}
\address{Department of Mathematics, Sukkur IBA University, Sukkur, Pakistan}
\date{}
\begin{document}
\raggedbottom
\begin{abstract}
Let $\Lambda_n^k$ consist of the $(0,1)$-matrices of order $n$
with line sum $k$. For a fixed prime power $q$ let
$n=(q^{d+1}-1)/(q-1)$. We prove that, for large $d$, the complement
of point--hyperplane incidence in $\mathrm{PG}(d,q)$ uniquely
minimizes the permanent in $\Lambda_n^{q^d}$, up to row and column
permutations. Incidence itself uniquely maximizes the permanent
among designs with its parameters. In $\Lambda_n^{q^d}$ the
relative increases from the minimum to each fixed subsequent
distinct value, to the largest value among designs and to the least value
outside the designs have orders $n^{-5}$, $n^{-4}$ and $n^{-3}$,
respectively.

For a fixed number $\ell\ge3$ of zeros per line and large $n$, the
zero pattern of a minimizer has maximum girth and the fewest
cycles of that girth. For three ones or three zeros we determine
when a circulant attains the minimum. We also find the maximum
for three zeros.

Let $n=mk+r$, $m\ge1$. For large $k$ and $0\le r\le k^{1/8}$
we determine the orders of the blocks of every maximizing
matrix in $\Lambda_n^k$. For $m\ge r$ we obtain Merriell's
formula. For $2r\le k^{1/8}$ we also characterize the simple
$k$-regular graphs on $2n$ vertices having the greatest number
of perfect matchings.
\end{abstract}
\maketitle

\section{Introduction}\label{intro}
Let $A=(a_{ij})$ be a square matrix of order $n$. The permanent
of $A$ is defined by
\[
                  \per A=\sum_{\sigma\in S_n}\prod_{i=1}^n a_{i,\sigma(i)}.
\]
We denote by $\Lambda_n^k$ the set of
$(0,1)$-matrices of order $n$ having $k$ ones in each row and
column. We are interested in the least and greatest values of
$\per A$ for $A\in\Lambda_n^k$ and in the matrices for which
these values are attained. Two matrices are said to be equivalent
if one can be obtained from the other by permuting rows and
columns independently. We write $J$ for the all-one matrix.

By the theorem of Egorychev \cite{Egorychev} and Falikman
\cite{Falikman}, $\per A\ge n!(k/n)^n$. Equality is impossible for
$0<k<n$. A conjecture of Ryser \cite{Ryser} concerns the matrices
at which the minimum occurs. We state it in the form given by
Minc \cite[Conjecture~5]{Minc}. See also Cheon and Wanless \cite{CW}.
\begin{conjecture}[Ryser]
If $\Lambda_v^k$ contains incidence matrices of symmetric $(v,k,\lambda)$ designs, then the permanent on $\Lambda_v^k$ attains its least value at one of these matrices.
\end{conjecture}
Here a matrix $D\in\Lambda_v^k$ is the incidence matrix of a symmetric $(v,k,\lambda)$ design if any two different rows of $D$ have exactly $\lambda$ common ones. The same then holds for the columns. The cases $k=1$ and $k=v-1$ are trivial. Apart from these the conjecture has been verified for $v\le12$, by an enumeration of Wanless \cite{W07}, and for the parameters $(13,9,6)$ by Wang and Zhu \cite{WZ}, in both cases by finite comparison.

Suppose that the conjecture holds for given parameters. If there
are two inequivalent designs with these parameters, which of the
two has the smaller permanent? The matrices $DD^T$ are the same
for all these designs. We shall see how the number of $3$ by $3$ submatrices
all of whose entries are one enters the comparison.

Let $P_d$ be the incidence matrix of the points and hyperplanes
of $\mathrm{PG}(d,q)$, where $q$ is a prime power. Our main result
on the minimum is Theorem~\ref{pg:main}. For fixed $q$ and
sufficiently large $d$, it gives
\[
 \min_{A\in\Lambda_n^{q^d}}\per A=\per(J-P_d),
 \qquad n=\frac{q^{d+1}-1}{q-1}.
\]
Equality holds precisely for the matrices equivalent to $J-P_d$.
We also prove that $P_d$ has the greatest permanent among
the symmetric designs with its parameters. Here the restriction
to designs is essential.

Let us compare the distinct values of the permanent in $\Lambda_n^{q^d}$. For each fixed $j\ge2$ the $j$th smallest distinct value
differs from the minimum by a proportion of order $n^{-5}$.
The relative difference between the two extreme values among designs has order $n^{-4}$.
To reach the least value outside the designs one needs a relative increase of order $n^{-3}$ (Theorems~\ref{pg:main} and
\ref{separation}). Corollary~\ref{pg:latin} gives the corresponding
result for extending Latin rectangles.

We first state the binary case. We use $d$ for the vector space
dimension in this statement, so the projective dimension is $d-1$.
\begin{theorem}\label{binary}
Let $N=2^d$, $n=N-1$ and
\[
 A_d=\bigl([x\cdot y=1]\bigr)_{x,y\in\mathbb F_2^d\setminus\{0\}} .
\]
For all sufficiently large $d$, the unique matrix of least
permanent in $\Lambda_n^{N/2}$ is $A_d$, up to independent row
and column permutations. Among symmetric designs with
parameters $(N-1,N/2-1,N/4-1)$ the unique matrix of
\emph{greatest} permanent is $J-A_d$, with the same convention.
\end{theorem}
We also obtain a stability estimate in the binary case. For designs with the parameters of $A_d$ the relative increase in the permanent is comparable to the least number of changed entries divided by $N^6$. In particular the next distinct value has relative gap of order $N^{-5}$. We prove the corresponding assertion for every fixed number of initial values in Theorem~\ref{newgap}.

Sheng \cite{Sheng} states that, when a symmetric design exists,
its permanent is less than that of any nonnegative integral
matrix of the same order and line sum which is not a design,
for sufficiently large $n$, $n^{3/4+\delta}\le k<n$ and fixed
$0<\delta<1/4$. The same preprint treats the decrease of the least normalized
permanent in this range. In Sections~\ref{defectsec}--\ref{proofs}
we give quantitative comparisons for binary matrices of positive
density. To distinguish designs with the same parameters we retain the terms through excess five in Section~\ref{small}.

For example, consider the following two designs of order fifteen. In $H=((-1)^{x\cdot y})_{x,y\in\mathbb F_2^4}$
index vectors by their binary values, starting at zero. Negate
the entries in rows $4,5,6,7$ and columns $1,5,9,13$ at their
intersections. This preserves orthogonality. Indeed a changed
row and an unchanged row have zero inner product on those
columns alone by summation over the two free bits. Delete the
first row and column and replace signs by their indicators.
The permanents obtained are
\[
\begin{array}{c|rr}
 \text{entries used}&\text{original}&\text{after negation}\\ \hline
 -1&160319488&160323584\\
 +1&24601472&24582016
\end{array}
\]
These values follow by expanding successively along the last
row of the submatrices on the first $j$ rows and all sets of
$j$ columns, starting with the empty permanent one.

We also consider a fixed number of zeros in each line. Here the
first cycles of the bipartite graph of the zeros enter the
comparison. At the other extreme, Br\`egman's bound \cite{Bregman}
determines the maximum if $k$ divides $n$. For $n=mk+r$ we find
the orders of the maximizing blocks for large $k$ and
$0\le r\le k^{1/8}$ (Theorem~\ref{c:large}).
For $m\ge r$ we obtain Merriell's formula. Corollary~\ref{c:allgraphs}
shows that, for $2r\le k^{1/8}$, every simple $k$-regular graph
on $2n$ vertices with the maximum number of perfect matchings
is bipartite.

We first compare a design with a matrix having the same line
sum which is not a design.
\begin{theorem}\label{main}
Let $\e>0$. There are positive numbers $v_0(\e)$ and $c(\e)$ with the following property. Let $v\ge v_0(\e)$ and $k\ge\e v$, and let $D$ be the incidence matrix of a symmetric $(v,k,\lambda)$ design. If $M\in\Lambda_v^k$ is not the incidence matrix of a symmetric $(v,k,\lambda)$ design, then
\[
 \per M\ \ge\ \Bigl(1+\frac{c(\e)\,s}{v^4}\Bigr)\per D,
 \qquad
 s=\sum_{i\ne j}\Bigl(\sum_{l}M_{il}M_{jl}-\lambda\Bigr)^2 .
\]
\end{theorem}
Under the existence hypothesis of Theorem~\ref{main}, every matrix of least permanent in $\Lambda_v^k$ is the incidence matrix of a symmetric design. Moreover, every matrix which does not come from a design has larger permanent than every matrix which does. For a nondesign in this comparison $s$ is a positive integer, and we show in Lemma~\ref{gap} that it is at least $\sqrt v$ for large $v$. For $\e=\frac12$ we see that Ryser's conjecture is true for all but finitely many parameters with $k\ge v/2$. Since the complement of a symmetric design is a symmetric design, it is true for at least one of any two complementary parameter sets if $v$ is large.

We mention some special cases. A Hadamard matrix of order $4t\ge8$ exists if and only if there is a symmetric $(4t-1,2t-1,t-1)$ design. The complement of a projective plane of order $q$ has the parameters $(q^2+q+1,\,q^2,\,q^2-q)$.
\begin{corollary}\label{cases}
\textup{(a)} There is $t_0$ such that the following holds for $t\ge t_0$. If there is a Hadamard matrix of order $4t$, then every matrix of least permanent in $\Lambda_{4t-1}^{2t-1}$ is the incidence matrix of a symmetric $(4t-1,2t-1,t-1)$ design, and every matrix of least permanent in $\Lambda_{4t-1}^{2t}$ is the complement of such a matrix.

\textup{(b)} There is $q_0$ such that the following holds for $q\ge q_0$. If there is a projective plane of order $q$, then every matrix of least permanent in $\Lambda_{q^2+q+1}^{q^2}$ is the complement of the incidence matrix of a projective plane of order $q$.

\textup{(c)} Let $q$ be a prime power, and put $v=(q^{d+1}-1)/(q-1)$ and $k=(q^d-1)/(q-1)$. If $d$ is sufficiently large in terms of $q$, then every matrix of least permanent in $\Lambda_v^k$ is the incidence matrix of a symmetric design with the parameters of the points and hyperplanes in the projective space of dimension $d$ over the field of $q$ elements.
\end{corollary}
In cases (a), (b) and (c) the quotient $k/v$ is close to $\frac12$, to $1$ and to $1/q$, respectively.

A Latin rectangle with $k$ rows and order $n$ is an array with $k$ rows and $n$ columns filled with $n$ symbols, such that no symbol is repeated in a row or a column.
\begin{corollary}\label{latin}
Let $\e>0$, let $n\ge v_0(\e)$ and $2\le k\le(1-\e)n$, and suppose that there is a symmetric $(n,k,\lambda)$ design. If a Latin rectangle with $k$ rows and order $n$ has the least number of extensions by a further row, then the sets of symbols in its columns are the blocks of a symmetric $(n,k,\lambda)$ design.
\end{corollary}
\begin{proof}
Let $A$ be the matrix whose entry $A_{ij}$ is one if the symbol $j$ occurs in column $i$. Then $A\in\Lambda_n^k$, and by Hall's theorem every matrix in $\Lambda_n^k$ arises in this way. The number of further rows is the permanent of the complement of $A$, which belongs to $\Lambda_n^{n-k}$. The complement of a symmetric design is a symmetric design. Now apply Theorem~\ref{main}.
\end{proof}

Conjecture~6 in the list of Minc \cite{Minc} says that for fixed $n$ the least value of $\per(\frac1kA)$ for $A\in\Lambda_n^k$ is a decreasing function of $k$. Wanless \cite{W07} proved this for $n\le11$, and for large $n$ in the ranges $k=o(n^{1/4})$ and $n-k=o(n^{6/7})$. Lavi \cite{Lavi} reports an extension of the first range to $k=o((n/\log n)^{1/2})$. In positive density we also obtain a uniform error term for the first difference.
\begin{theorem}\label{monotone}
Let $\e>0$. There is a number $n_0(\e)$ such that for $n\ge n_0(\e)$ and $\e n\le k<n$
\[
 \min_{A\in\Lambda_n^{k+1}}\per\Bigl(\frac1{k+1}A\Bigr)\ <\ \min_{A\in\Lambda_n^k}\per\Bigl(\frac1kA\Bigr) .
\]
More precisely, if $p(n,k)$ denotes the minimum on the right, then
\[
 \log\frac{p(n,k+1)}{p(n,k)}
     =-\frac{n}{2k(k+1)}+O_\e(n^{-3/2}) .
\]
\end{theorem}

Theorems~\ref{main} and~\ref{monotone} are consequences of a result on all matrices in $\Lambda_n^k$, which does not refer to designs. For $M\in\Lambda_n^k$ put
\begin{equation}\label{sdef}
 s(M)=\sum_{i\ne j}\Bigl(\sum_{l}M_{il}M_{jl}-\lambda\Bigr)^2,\qquad \lambda=\frac{k(k-1)}{n-1}.
\end{equation}
Here $\lambda$ is the mean of the inner products of two different rows. So $s(M)$ is $n(n-1)$ times the variance of these numbers, and it vanishes exactly for the incidence matrices of symmetric designs. We may also regard $M$ as a $k$-regular bipartite graph whose vertices are the rows and the columns. Let $c_4(M)$ be the number of its quadrilaterals. The sum of the inner products is the same for all matrices in $\Lambda_n^k$, and it follows that
\begin{equation}\label{quad}
 s(M)-s(M')=4\bigl(c_4(M)-c_4(M')\bigr)\qquad(M,M'\in\Lambda_n^k).
\end{equation}
\begin{theorem}\label{variance}
Let $\e>0$. There are positive constants $C$ and $\eta$, which depend only on $\e$, with the following properties. Let $n\ge C$ and $\e n\le k<n$, let $M,M'\in\Lambda_n^k$ and put $S=s(M)+s(M')$.

\textup{(a)} If $S\le\eta n^4$, then
\[
 \Bigl|\frac{\per M}{\per M'}-1-\frac{s(M)-s(M')}{4k^4}\Bigr|\ \le\ \frac C{n^4}\Bigl(1+\sqrt S+\frac Sn+\frac{S^{3/2}}{n^2}\Bigr).
\]

\textup{(b)} If $s(M)\ge C(1+s(M'))$, then $\per M\ge\bigl(1+\eta\,s(M)/n^4\bigr)\per M'$.
\end{theorem}
We always have $s(M)\le n^4$. If $S$ tends to infinity and $S=o(n^4)$, then the right side of (a) is of smaller order than $S/n^4$. The main term orders two permanents if the difference in the quadrilateral counts dominates the error in (a). It gives no ordering for a difference of one quadrilateral in general. Part~(b) covers large disparities in variance even when one matrix is far from a design. McCullagh \cite{McCullagh} found the asymptotic value of the permanent itself for a large class of doubly stochastic matrices, with a relative error of order $1/n$. Pouly \cite[Theorems 1.1 and 1.2, Section~8]{Pouly} gives results under a fixed singular gap, including an expansion to arbitrary fixed order under moment hypotheses. Here we compare the terms for two matrices, including differences on the scale $n^{-4}$.

We give a bound on the variance of a minimizing matrix which also applies when there is no design.
\begin{corollary}\label{allorders}
Let $\e>0$. There is a constant $C$ which depends only on $\e$ such that the following holds for $n\ge C$ and $\e n\le k<n$. Let $s_0$ be the least value of $s$ on $\Lambda_n^k$. If $M$ has the least permanent in $\Lambda_n^k$, then
\[
 s_0\ \le\ s(M)\ \le\ s_0+C\Bigl(1+\sqrt{s_0}+\frac{s_0}{\sqrt n}\Bigr).
\]
\end{corollary}
So a matrix of least permanent has nearly the smallest possible variance of the inner products of its rows, and by \eqref{quad} nearly the smallest number of quadrilaterals. We also obtain a second order estimate for the minimum in terms of $s_0$.
\begin{corollary}\label{leastvalue}
Let $\e>0$. Uniformly for $\e n\le k<n$, with $s_0$ as in
Corollary~\ref{allorders},
\[
 \log\left(\frac{n^n}{n!}\,p(n,k)\right)
  =\frac{n-k}{2k}+\frac{1-(n/k)^2}{12n}
    +\frac{s_0}{4k^4}+O_\e(n^{-3/2}).
\]
\end{corollary}

We outline the proof of Theorem~\ref{variance}. The matrix $M/k$ is doubly stochastic. Its largest singular value is one. Let $\vartheta$ be the second largest. If $\vartheta$ is close to one, then the columns can be divided into two parts of positive proportion such that most rows have nearly all their ones in one of the parts. We apply a theorem of Gurvits \cite{Gurvits} on stable polynomials to the two parts separately. This shows that $\per M$ exceeds the permanents of designs by a large factor.

If $\vartheta$ is bounded away from one, we represent the permanent by $2n$ correlated Gaussian coordinates constructed from at most $n-1$ independent standard complex Gaussian variables and by one Gamma variable, as Divoux and Wang \cite{DW} did in their work on Hamiltonian cycles in tournaments. The main term is a determinant which was found by McCullagh. It contains the number $s(M)$. We expand the other factor into a sum over graphs in which all degrees are at least three. The contribution of a graph with $V$ vertices and $E$ edges is $O(n^{V-E})$. For an error of order $n^{-5}$ one needs only the finitely many graphs with $E-V\le4$. For these we show that the difference of the contributions for $M$ and $M'$ is $o(S/n^4)$ when $S\to\infty$.

Finally, if $M$ is not a design although $\lambda$ is an integer, then $s(M)$ cannot be small. This proves Theorem~\ref{main}. For Theorem~\ref{monotone} we add a permutation matrix to a matrix of least permanent in $\Lambda_n^k$ and compare the expansions of the two permanents up to terms of the order $n^{-3/2}$.

Section~\ref{defectsec} contains the properties of $s(M)$. Almost decomposable matrices are treated in Section~\ref{decomp} and the expansion in Section~\ref{expansion}. We compare two matrices in Section~\ref{comparison} and complete the proofs in Section~\ref{proofs}. Section~\ref{small} compares designs with identical parameters and proves Theorems~\ref{binary} and~\ref{pg:main}.

The case of a fixed number of zeros is treated in
Sections~\ref{g:intro}--\ref{g:small}. Sections~\ref{c:intro}--\ref{c:finite}
deal with the questions of Minc concerning circulants, with three
ones or three zeros in a line, and with the greatest permanent
for large line sums.

\section{The variance of the inner products}\label{defectsec}
We denote by $I$ and $J$ the identity matrix and the all-one matrix of order $n$, and we put $P=I-\frac1nJ$. By $\|\cdot\|$ we mean the Euclidean norm of a matrix, that is $\|X\|^2=\tr(XX^T)$, and by $\|\cdot\|_{\op}$ the operator norm. Let $1\le k<n$ and
\[
 \lambda=\frac{k(k-1)}{n-1},\qquad \mu=k-\lambda=\frac{k(n-k)}{n-1},\qquad \beta=\frac\mu{k^2}=\frac{n-k}{k(n-1)} .
\]
For $M\in\Lambda_n^k$ we consider the matrices
\begin{equation}\label{EE}
 E=MM^T-\mu I-\lambda J,\qquad E^*=M^TM-\mu I-\lambda J .
\end{equation}
They are symmetric with zero diagonal, and their row sums are $k^2-\mu-\lambda n=0$. The entries of $E$ outside the diagonal are the differences between the inner products of two rows and $\lambda$. Hence $s(M)=\|E\|^2$ by \eqref{sdef}. Since $\tr E=\tr(EJ)=0$, we have $\|MM^T\|^2=\|\mu I+\lambda J\|^2+\|E\|^2$, and the same holds for $M^TM$ and $E^*$. But $\|MM^T\|^2=\tr(MM^T)^2=\|M^TM\|^2$. Therefore
\begin{equation}\label{both}
 s(M)=\|E\|^2=\|E^*\|^2 .
\end{equation}
The inner products and the number $\lambda$ lie between $0$ and $k$, so that $s(M)\le n^2k^2\le n^4$.

We put
\[
 U=U_M=\frac1kM-\frac1nJ .
\]
All rows and columns of $U$ have sum zero. Since $MJ=JM=kJ$ and $n\lambda-k^2=-\mu$, we obtain from \eqref{EE}
\begin{equation}\label{gram}
 UU^T=\beta P+\frac1{k^2}E,\qquad U^TU=\beta P+\frac1{k^2}E^* .
\end{equation}
The matrix $\frac1kM$ is doubly stochastic. One of its singular values is one, with constant singular vectors. The others are the singular values of $U$ on the vectors with sum zero. We write $\vartheta(M)=\|U\|_{\op}$ for the largest of these. By \eqref{gram},
\begin{equation}\label{theta}
 \vartheta(M)^2\le\beta+\frac{\sqrt{s(M)}}{k^2} .
\end{equation}

\begin{lemma}\label{exist}
There is a matrix $M\in\Lambda_n^k$ with $s(M)\le3\lambda n^2\le3n^3$.
\end{lemma}
\begin{proof}
If $k=1$, then $s(M)=0$ for all $M$. Let $k\ge2$. Let $S$ be a random set of $k$ elements of $\mathbb Z/n\mathbb Z$, and let $M$ be the circulant with $M_{ij}=1$ for $j-i\in S$. The inner product of two rows whose indices differ by $d\ne0$ is the number $r(d)$ of all $x$ with $x,x+d\in S$. The probability that two given elements belong to $S$ is $k(k-1)/(n(n-1))=\lambda/n$. Hence $r(d)$ has the expectation $\lambda$. Two events $\{x,x+d\in S\}$ and $\{y,y+d\in S\}$ whose pairs are disjoint have a nonpositive covariance, because
\[
 \frac{(k-2)(k-3)}{(n-2)(n-3)}\le\frac{k(k-1)}{n(n-1)} .
\]
For given $x$ the pairs are not disjoint for at most three values of $y$, and then the covariance is at most $\lambda/n$. So the variance of $r(d)$ is at most $3\lambda$, and the expectation of $s(M)=n\sum_{d\ne0}(r(d)-\lambda)^2$ is at most $3\lambda n^2$.
\end{proof}

If $\lambda$ is an integer, then $s(M)$ cannot be small unless it is zero. The first inequality below also appears in Sheng \cite[Part IV, Section~1, (1)]{Sheng} in the presence of a design. The proof needs only integrality.
\begin{lemma}\label{gap}
Let $\lambda$ be an integer and let $M\in\Lambda_n^k$ with $s=s(M)>0$.

Then $s\ge4(\mu-\sqrt{s})$. In particular if $\e n\le k\le n-2$
and $n$ is sufficiently large in terms of $\e$, then $s\ge\sqrt n$.
\end{lemma}
\begin{proof}
Write $r,r'$ for the numbers of nonzero rows of $E,E^*$.
By transposing $M$ if necessary suppose $r\ge r'$.
Let $e$ be a nonzero row of $E$ of least norm, so
$\|e\|^2\le s/r$. Since $eJ=0$,
\[
 \|eM\|^2=\mu\|e\|^2+eEe^T\ge(\mu-\sqrt{s})\|e\|^2.
\]
Every entry of $eM$ is a sum of some entries of $e$.
They are integers with sum zero, so its absolute value is
at most $\frac12\sum_l|e_l|\le\frac12\|e\|^2$.
But $EM=ME^*$, so $eM$ is supported on at most $r'$ columns.
Consequently
\[
 (\mu-\sqrt{s})\|e\|^2\le\tfrac14r'\|e\|^4
                               \le\tfrac14s\|e\|^2.
\]

For the second assertion, $\lambda'=n-2k+\lambda$ is a
positive integer since $(n-k)(n-k-1)=\lambda'(n-1)$.
Thus $(n-k)^2\ge n$. If $k\ge n/2$, then $\mu\ge\frac12(n-k)\ge\frac12\sqrt n$. If $k<n/2$, then $\mu\ge\frac12k\ge\frac12\sqrt n$ for large $n$. If $s<\sqrt n$, the first bound gives
$s\ge2\sqrt n-4n^{1/4}>\sqrt n$ for large $n$, a contradiction.
\end{proof}

In the following $\e>0$ is fixed, and we always suppose that $\e n\le k<n$. We write $C$ and $c$ for positive constants which depend only on $\e$, and later also on a number $\vartheta_0$, and which may change from line to line. The symbol $O(\cdot)$ has the corresponding meaning. We suppose that $n$ is sufficiently large in terms of these data. In particular $\beta\le C/n$. We compare the permanents of the matrices in $\Lambda_n^k$ by means of the numbers
\[
 b(M)=\frac{n^n}{k^n\,n!}\per M .
\]
By the theorem of Egorychev and Falikman $b(M)\ge1$ for all $M\in\Lambda_n^k$.

\section{Almost decomposable matrices}\label{decomp}
A polynomial with nonnegative coefficients in the variables $x_1,\dots,x_m$ is called H-stable if it does not vanish when all $x_i$ have positive real part. For instance, products of nonzero linear forms with nonnegative coefficients are H-stable. If $p$ is H-stable, then $\partial p/\partial x_i$ and the polynomial which arises from $p$ for $x_i=0$ are H-stable or zero \cite{Gurvits}. Let $p$ be H-stable and homogeneous of degree $m$ in the $m$ variables $x_1,\dots,x_m$. Gurvits \cite{Gurvits} proved that
\begin{equation}\label{gurvits}
 \frac{\partial^mp}{\partial x_1\cdots\partial x_m}\ \ge\ \frac{m!}{m^m}\,\inf_{x>0}\frac{p(x)}{x_1\cdots x_m} .
\end{equation}
Here $x>0$ means that all $x_i$ are positive. If $A$ is a nonnegative matrix without zero rows and $p(x)=\prod_i\sum_jA_{ij}x_j$, then the left side is $\per A$. We apply \eqref{gurvits} twice, to two parts of the variables.

\begin{proposition}\label{capacity}
Let $A$ be a doubly stochastic matrix of order $n$. Let $\mathcal C$ be a set of $m$ columns, where $1\le m<n$. Let $p_i$ be the sum of the entries of the $i$th row in these columns, and put $V=\sum_ip_i(1-p_i)$. Then
\[
 \per A\ \ge\ \frac3{32\bigl(1+\sqrt{2V}\bigr)}\cdot\frac{m!}{m^m}\cdot\frac{(n-m)!}{(n-m)^{n-m}} .
\]
\end{proposition}
If $V=0$, then $A$ is a direct sum of two matrices of orders $m$ and $n-m$, and up to the constant this is the theorem of Egorychev and Falikman for the two summands.
\begin{proof}
Let $p(x)=\prod_i\sum_jA_{ij}x_j$, and let $f(x)$ be the sum of the terms of $p$ which have degree $m$ in the variables $x_j$ with $j\in\mathcal C$. We fix positive values of the other variables. Then $f$ is a homogeneous polynomial of degree $m$ in the $m$ variables from $\mathcal C$. It is the coefficient of $t^{n-m}$ in the polynomial which arises from $p$ if the variables outside $\mathcal C$ are multiplied by $t$. This is a product of nonzero linear forms with nonnegative coefficients in $t$ and the variables from $\mathcal C$. We obtain $f$, up to a positive factor, by $n-m$ differentiations with respect to $t$ and the substitution $t=0$. Hence $f$ is H-stable or zero, and by \eqref{gurvits} its derivative $g$ with respect to all variables from $\mathcal C$ is at least $m!/m^m$ times the infimum of $f(x)\prod_{j\in\mathcal C}x_j^{-1}$. We now consider $g$ as a polynomial in the variables outside $\mathcal C$. It arises from $p$ if we differentiate with respect to the variables from $\mathcal C$ and replace them by zero. So it is H-stable or zero, and it is homogeneous of degree $n-m$ in $n-m$ variables. Its derivative with respect to all of them is $\per A$. We apply \eqref{gurvits} to $g$ and obtain
\begin{equation}\label{twice}
 \per A\ \ge\ \frac{m!}{m^m}\cdot\frac{(n-m)!}{(n-m)^{n-m}}\,\inf_{x>0}\frac{f(x)}{x_1\cdots x_n} .
\end{equation}

Let $x>0$. We put $a_i=\sum_{j\in\mathcal C}A_{ij}x_j$, $b_i=\sum_{j\notin\mathcal C}A_{ij}x_j$ and $q_i=a_i/(a_i+b_i)$. If we multiply the variables from $\mathcal C$ by a positive number, then the quotient in \eqref{twice} does not change. The sum of the $q_i$ varies continuously between the number of all $i$ with $p_i=1$ and the number of all $i$ with $p_i>0$. The number $m=\sum_ip_i$ lies strictly between these two, unless all $p_i$ are zero or one. In the latter case $q_i=p_i$ for all $i$. So we may suppose that $\sum_iq_i=m$.

Let $\xi_1,\dots,\xi_n$ be independent random variables with values in $\{0,1\}$ such that $\xi_i=1$ with probability $q_i$. Then
\[
 f(x)=\pr\Bigl(\sum_i\xi_i=m\Bigr)\prod_i(a_i+b_i) .
\]
The expectation of $\sum_i\xi_i$ is the integer $m$. By a theorem of Darroch \cite{Darroch} $m$ is its most probable value. Let $V'=\sum_iq_i(1-q_i)$ be the variance. By Chebyshev's inequality $\sum_i\xi_i$ differs from $m$ by at most $2\sqrt{V'}$ with probability at least $\frac34$, and there are at most $1+4\sqrt{V'}$ integers in this range. Hence
\begin{equation}\label{mode}
 \pr\Bigl(\sum_i\xi_i=m\Bigr)\ \ge\ \frac3{4\bigl(1+4\sqrt{V'}\bigr)}\ \ge\ \frac3{16\bigl(1+\sqrt{V'}\bigr)} .
\end{equation}

Let $0<p_i<1$. By the inequality of the arithmetic and the geometric mean
\[
 a_i\ge p_i\prod_{j\in\mathcal C}x_j^{A_{ij}/p_i},\qquad b_i\ge(1-p_i)\prod_{j\notin\mathcal C}x_j^{A_{ij}/(1-p_i)} .
\]
Here $a_i=q_i(a_i+b_i)$ and $b_i=(1-q_i)(a_i+b_i)$. We raise the two inequalities to the powers $p_i$ and $1-p_i$ and multiply them. This gives
\[
 a_i+b_i\ \ge\ e^{K_i}\prod_jx_j^{A_{ij}},\qquad K_i=p_i\log\frac{p_i}{q_i}+(1-p_i)\log\frac{1-p_i}{1-q_i} .
\]
If $p_i$ is zero or one, then the same holds with $K_i=0$. Since the column sums of $A$ are one, it follows that
\begin{equation}\label{entropy}
 \prod_i(a_i+b_i)\ \ge\ e^K\,x_1\cdots x_n,\qquad K=\sum_iK_i .
\end{equation}
We compare $V'$ with $V$. Put
\[
 h_i=\Bigl(\bigl(\sqrt{p_i}-\sqrt{q_i}\bigr)^2+\bigl(\sqrt{1-p_i}-\sqrt{1-q_i}\bigr)^2\Bigr)^{1/2} .
\]
Since $\log u\le u-1$ for $u>0$, we have
\[
 K_i\ \ge\ -2p_i\Bigl(\sqrt{\tfrac{q_i}{p_i}}-1\Bigr)-2(1-p_i)\Bigl(\sqrt{\tfrac{1-q_i}{1-p_i}}-1\Bigr)=h_i^2 .
\]
By the Cauchy-Schwarz inequality
\[
 \sqrt{q_i(1-q_i)}-\sqrt{p_i(1-p_i)}=\sqrt{q_i}\bigl(\sqrt{1-q_i}-\sqrt{1-p_i}\bigr)+\sqrt{1-p_i}\bigl(\sqrt{q_i}-\sqrt{p_i}\bigr)\le\sqrt2\,h_i .
\]
Hence $q_i(1-q_i)\le2p_i(1-p_i)+4K_i$, and $V'\le2V+4K$. From \eqref{mode} and \eqref{entropy} we obtain
\[
 \frac{f(x)}{x_1\cdots x_n}\ \ge\ \frac{3\,e^K}{16\bigl(1+\sqrt{2V+4K}\bigr)}\ \ge\ \frac{3\,e^K}{16\bigl(1+\sqrt{2V}\bigr)\bigl(1+2\sqrt K\bigr)}\ \ge\ \frac3{32\bigl(1+\sqrt{2V}\bigr)} ,
\]
because $1+2\sqrt K\le2+K\le2e^K$. Now the assertion follows from \eqref{twice}.
\end{proof}

\begin{lemma}\label{almost}
For every $G>0$ there are numbers $\vartheta_0<1$ and $n_0$, which depend only on $\e$ and $G$, such that $b(M)\ge G$ for all $n\ge n_0$ and all $M\in\Lambda_n^k$ with $\vartheta(M)\ge\vartheta_0$.
\end{lemma}
\begin{proof}
Let $A=\frac1kM$. The matrix $A^TA$ is symmetric and doubly stochastic. Its largest eigenvalue is one and the second largest is $\vartheta(M)^2$. We regard it as the transition matrix of a reversible Markov chain with uniform stationary distribution. By Cheeger's inequality for such chains \cite{LS,SJ} there is a nonempty set $\mathcal C$ of $m\le n/2$ columns such that
\[
 \sum_{j\in\mathcal C,\,l\notin\mathcal C}(A^TA)_{jl}\ \le\ \eta m,\qquad \eta=\sqrt{2(1-\vartheta(M)^2)} .
\]
With the notation of Proposition~\ref{capacity} the left side is $\sum_ip_i(1-p_i)=V$. Let $\vartheta_0$ be so close to one that $\eta<\frac12$ for $\vartheta(M)\ge\vartheta_0$. If $m\le k/2$, then $p_i\le m/k\le\frac12$ for all $i$, and $V\ge\frac12\sum_ip_i=\frac12m$, a contradiction. Hence $m>k/2\ge\e n/2$. By Stirling's formula $r!=\sqrt{2\pi r}\,(r/e)^re^{\varrho}$ with $0<\varrho<\frac1{12r}$, so that
\[
 \frac{n^n}{n!}\cdot\frac{m!}{m^m}\cdot\frac{(n-m)!}{(n-m)^{n-m}}\ \ge\ \Bigl(\frac{2\pi m(n-m)}n\Bigr)^{1/2}e^{-1/(12n)}\ \ge\ \sqrt m .
\]
Proposition~\ref{capacity} gives
\[
 b(M)\ \ge\ \frac{3\sqrt m}{32\bigl(1+\sqrt{2\eta m}\bigr)}=\frac3{32\bigl(m^{-1/2}+\sqrt{2\eta}\bigr)} .
\]
If $\vartheta_0$ is sufficiently close to one and $n$ is sufficiently large, the right side is larger than $G$.
\end{proof}

\section{An expansion of the permanent}\label{expansion}
In this section we fix a number $\vartheta_0$ with $0<\vartheta_0<1$. We consider a matrix $M\in\Lambda_n^k$ with $\vartheta(M)\le\vartheta_0$, and $U=U_M$. The constants may now depend on $\vartheta_0$. We put
\[
 y_1=\vartheta_0^{-1/3},\qquad y_2=\vartheta_0^{-2/3},\qquad \rho=\vartheta_0y_1=\vartheta_0^{2/3} ,
\]
so that $1<y_1<y_2<\vartheta_0^{-1}$ and $\rho<1$. Let $U=\sum_l\sigma_lu_lv_l^T$ be a singular value decomposition with positive $\sigma_l$ and orthonormal systems $(u_l)$ and $(v_l)$. We have $|U_{ij}|\le\frac1k$, and the entries of $U$ in each row and column have the sum of squares
\[
 k\Bigl(\frac{n-k}{kn}\Bigr)^2+(n-k)\frac1{n^2}=\frac{n-k}{kn} .
\]
Hence
\begin{equation}\label{sizes}
 |U_{ij}|\le\frac1{\e n},\qquad \sum_jU_{ij}^2\le\frac1{\e n},\qquad \sum_l\sigma_l^2=\|U\|^2\le\frac1\e,\qquad \sum_l\sigma_l\le\sqrt{n/\e} .
\end{equation}

For $m\ge1$ let $r_m(U)$ be the sum of the permanents of all square submatrices of order $m$ of $U$. We put $r_0(U)=1$ and
\[
 Z(y)=Z_M(y)=\sum_{m=0}^nr_m(U)\,y^m .
\]
Let $T$ be a random variable with the density $t^ne^{-t}/n!$ on the positive half line. For $m\le n$ the expectation of $T^{-m}$ is $(n-m)!/n!$. We expand $\per(J+nU)$ by the rows and columns in which the factors are taken from $nU$. This gives
\begin{equation}\label{gamma}
 b(M)=\frac{\per(J+nU)}{n!}=\sum_{m=0}^n\frac{(n-m)!}{n!}\,n^m\,r_m(U)=\E\,Z(n/T) .
\end{equation}
Next we represent $Z(y)$ by complex Gaussian variables. Let $z_l$ be independent standard complex Gaussian variables, that is $\E z_l^2=0$ and $\E|z_l|^2=1$. For a complex number $y\ne0$ we put
\[
 X_i=|y|^{1/2}\sum_l\sqrt{\sigma_l}\,u_l(i)\,z_l,\qquad Y_j=y|y|^{-1/2}\sum_l\sqrt{\sigma_l}\,v_l(j)\,\bar z_l,\qquad \mathcal Q=\sum_l\sigma_l|z_l|^2 .
\]
Then $\E X_iY_j=yU_{ij}$ and $\E X_iX_{i'}=\E Y_jY_{j'}=0$. By Wick's formula the expectation of a product of $m$ different $X_i$ and $m'$ different $Y_j$ is zero for $m\ne m'$, and for $m=m'$ it is $y^m$ times the permanent of the corresponding submatrix of $U$. Therefore
\begin{equation}\label{wick}
 Z(y)=\E\prod_{i=1}^n(1+X_i)\prod_{j=1}^n(1+Y_j) .
\end{equation}
The formulas \eqref{gamma} and \eqref{wick} are due to Divoux and Wang \cite{DW}. Since the lines of $U$ have sum zero, the coordinates of each $u_l$ and $v_l$ have sum zero. Hence $\sum_iX_i=\sum_jY_j=0$, and $\sum_i|X_i|^2=\sum_j|Y_j|^2=|y|\mathcal Q$. By the inequality of the arithmetic and the geometric mean
\[
 \prod_i|1+X_i|^2\ \le\ \Bigl(\frac1n\sum_i|1+X_i|^2\Bigr)^n=\Bigl(1+\frac{|y|\mathcal Q}n\Bigr)^n ,
\]
and the same holds for the $Y_j$. So the product in \eqref{wick} satisfies
\begin{equation}\label{agm}
 \Bigl|\prod_i(1+X_i)\prod_j(1+Y_j)\Bigr|\ \le\ \Bigl(1+\frac{|y|\mathcal Q}n\Bigr)^n\ \le\ e^{|y|\mathcal Q} .
\end{equation}
For $0\le a\le y_2$ we have by \eqref{sizes}
\begin{equation}\label{expQ}
 \E e^{a\mathcal Q}=\prod_l\frac1{1-a\sigma_l}\ \le\ \exp\Bigl(\frac a{1-a\vartheta_0}\sum_l\sigma_l\Bigr)\ \le\ e^{C\sqrt n} .
\end{equation}
In particular $|Z(y)|\le e^{C\sqrt n}$ for $|y|\le y_2$.

\begin{lemma}\label{smallT}
We have $b(M)=\E\bigl[Z(n/T);\,T\ge n/y_1\bigr]+O(e^{-cn})$.
\end{lemma}
\begin{proof}
We use \eqref{wick} and the first bound in \eqref{agm} for $y=n/t$. The contribution of $T<n/y_1$ to \eqref{gamma} has absolute value at most
\[
 \E\int_0^{n/y_1}\Bigl(1+\frac{\mathcal Q}t\Bigr)^n\frac{t^ne^{-t}}{n!}\,dt\ =\ \E\,e^{\mathcal Q}\int_{\mathcal Q}^{\mathcal Q+n/y_1}\frac{t^ne^{-t}}{n!}\,dt\ \le\ \E\bigl[e^{\mathcal Q}\,\Phi(\mathcal Q+n/y_1)\bigr],
\]
where $\Phi(t)=\pr(T\le t)$. Let $\kappa=\frac12(1-1/y_1)$. For $\mathcal Q\le\kappa n$ we have $\Phi(\mathcal Q+n/y_1)\le\Phi((1-\kappa)n)\le e^{-cn}$, since $T$ is distributed as the sum of $n+1$ independent exponential variables of expectation one. The part with $\mathcal Q>\kappa n$ is at most $e^{-(y_1-1)\kappa n}\,\E e^{y_1\mathcal Q}$. Now the assertion follows from \eqref{expQ}.
\end{proof}

For the values $|y|\le y_1$ we expand $Z(y)$ in powers of $1/n$. Let
\[
 \Omega=\begin{pmatrix}0&U\\U^T&0\end{pmatrix},\qquad
 \Gamma=\Gamma_y=y\Omega(I+y\Omega)^{-1}=\sum_{j\ge1}(-1)^{j-1}y^j\Omega^j .
\]
These are matrices of order $2n$, and $\|\Omega\|_{\op}=\vartheta(M)$. By a \emph{diagram} $H$ we mean a multigraph with vertices $1,\dots,V$, in which loops and multiple edges are allowed and in which the $d_v$ half-edges at each vertex $v$ are distinguished. It is given by the numbers $d_1,\dots,d_V$ and a partition of the set of all half-edges into pairs. We consider only diagrams with $d_v\ge3$ for all $v$. If $H$ has $V$ vertices and $V+\kappa$ edges, then
\begin{equation}\label{kappa}
 3V\le2(V+\kappa),\qquad\text{so that}\qquad V\le2\kappa,\quad V+\kappa\le3\kappa .
\end{equation}
For given $\kappa\ge1$ there are only finitely many such diagrams. We put
\[
 w(H)=\frac1{V!}\prod_{v=1}^V\frac{(-1)^{d_v-1}}{d_v},\qquad
 \Gamma(H)=\sum_{a}\prod_{vv'}\Gamma_{a(v)a(v')},\qquad
 F_\kappa(y)=\sum_Hw(H)\,\Gamma(H) .
\]
Here $a$ runs over all maps from the vertices of $H$ to $\{1,\dots,2n\}$, the product is over all edges $vv'$ of $H$, and the last sum is over all diagrams $H$ whose number of edges exceeds the number of vertices by $\kappa$.

\begin{proposition}\label{expand}
For $0\le y\le y_1$ we have
\[
 Z(y)=\det\bigl(I-y^2UU^T\bigr)^{-1/2}\bigl(1+F_1(y)+F_2(y)+F_3(y)+F_4(y)+O(n^{-5})\bigr),
\]
and $F_\kappa(y)=O(n^{-\kappa})$ for $1\le\kappa\le4$.
\end{proposition}
\begin{proof}
We first prove an identity of formal power series. For a symmetric matrix $A$ of order $N$ let $L_A$ be the linear functional on the polynomials in $W_1,\dots,W_N$ which is given by Wick's formula. That is, $L_A$ assigns to a monomial $W_{a_1}\cdots W_{a_m}$ the sum of the products $\prod A_{a_ia_j}$ over all partitions of $\{1,\dots,m\}$ into pairs $\{i,j\}$. If the entries of $A$ are power series in $y$ without constant term, then $L_A$ is also defined for power series in $W_1,\dots,W_N$. Let $A$ be a symmetric matrix whose entries do not depend on $y$, and let $G$ be a power series in $W_1,\dots,W_N$. We claim that
\begin{equation}\label{shift}
 L_{yA}\bigl(e^{-\frac12\sum_aW_a^2}\,G\bigr)=\det(I+yA)^{-1/2}\,L_{A(y)}(G),\qquad A(y)=yA(I+yA)^{-1} .
\end{equation}
It is enough to prove this for polynomials $G$. The coefficients of the powers of $y$ on both sides are polynomials in the entries of $A$. So we may suppose that $A$ is positive definite. For small $y>0$ the right side is the expectation of $e^{-\frac12\sum W_a^2}G$ for a real Gaussian vector $W$ with covariance matrix $yA$. By Taylor's formula the left side is the asymptotic expansion of this expectation for $y\to0$. This proves \eqref{shift}.

By the definition of $Z(y)$ we have
\[
 Z(y)=L_{y\Omega}\Bigl(\prod_{a=1}^{2n}(1+W_a)\Bigr) .
\]
Since the row sums of $\Omega$ are zero, $L_{y\Omega}$ vanishes on all multiples of the linear form $\sum_aW_a$. Hence we may multiply the product by $\exp(-\sum_aW_a)$. We have
\[
 (1+w)e^{-w}=e^{-w^2/2}\,e^{\varphi(w)},\qquad \varphi(w)=\sum_{d\ge3}\frac{(-1)^{d-1}}d\,w^d .
\]
By \eqref{shift} with $A=\Omega$ we obtain
\begin{equation}\label{formal}
 Z(y)=\det(I+y\Omega)^{-1/2}\,L_{\Gamma_y}\Bigl(\exp\sum_a\varphi(W_a)\Bigr)=\det(I-y^2UU^T)^{-1/2}\Bigl(1+\sum_{\kappa\ge1}F_\kappa(y)\Bigr)
\end{equation}
as formal power series in $y$. Indeed the term $\frac1{V!}\bigl(\sum_a\varphi(W_a)\bigr)^V$ of the exponential series yields the diagrams with $V$ vertices. The entries of $\Gamma_y$ have no constant term, so that $F_\kappa(y)$ is divisible by $y^{\kappa+1}$ and each coefficient in the last sum is a finite sum.

Next we bound the coefficients. Let $B=1/(\e\vartheta_0^2)$. By \eqref{sizes} the entries of $\Omega$ are at most $1/(\e n)$ in absolute value, and its rows have norm at most $(\e n)^{-1/2}$. Hence the entries of $\Omega^j=\Omega\,\Omega^{j-2}\,\Omega$ are at most $\vartheta_0^{j-2}/(\e n)$ for $j\ge2$. The same is true for $j=1$. So the coefficients of the entries of $\Gamma_y$ are bounded in absolute value by the coefficients of
\[
 \frac Bn\,\gamma(y),\qquad \gamma(y)=\sum_{j\ge1}(\vartheta_0y)^j .
\]
Fix $\kappa$ and $V$. There are at most $2^{2(V+\kappa)}$ possible sequences $d_1,\dots,d_V$ with the sum $2(V+\kappa)$, and at most $2^{V+\kappa}(V+\kappa)!$ partitions of the half-edges into pairs. There are $(2n)^V$ maps $a$. By \eqref{kappa} the contribution of the diagrams with $V$ vertices to $F_\kappa$ has coefficients which are bounded by those of
\begin{equation}\label{major}
 \frac{2^{3(V+\kappa)}(V+\kappa)!}{V!}\,(2n)^V\Bigl(\frac Bn\Bigr)^{V+\kappa}\gamma(y)^{V+\kappa}\quad\text{and hence of}\quad \Bigl(\frac{C\kappa}n\Bigr)^\kappa\gamma(y)^{V+\kappa} .
\end{equation}
For $|y|\le y_1$ we have $|\gamma(y)|\le\gamma(y_1)=\rho/(1-\rho)$. In particular $F_\kappa(y)=O(n^{-\kappa})$ for $\kappa\le4$. The coefficient of $y^j$ in $\gamma(y)^{V+\kappa}$ is $\vartheta_0^j\binom{j-1}{V+\kappa-1}$. It is zero for $j<V+\kappa$, and otherwise the binomial coefficient is at most
\[
 \Bigl(\frac{ej}{V+\kappa-1}\Bigr)^{V+\kappa-1}\ \le\ \Bigl(\frac{ej}\kappa\Bigr)^{3\kappa} .
\]
We write $[y^j]$ for the coefficient of $y^j$. Summation over $V\le2\kappa$ gives a constant $C_1$ with
\begin{equation}\label{coeff}
 \bigl|[y^j]F_\kappa\bigr|\ \le\ 2\kappa\Bigl(\frac{C_1j^3}{\kappa^2n}\Bigr)^\kappa\vartheta_0^j\qquad(j>\kappa\ge1),
\end{equation}
and this coefficient vanishes for $j\le\kappa$.

Now let $F(y)=Z(y)\det(I-y^2UU^T)^{1/2}$. This function is holomorphic for $|y|<1/\vartheta_0$, and by \eqref{formal} its power series is $1+\sum_\kappa F_\kappa$. We choose a small number $c_1>0$ and first consider the coefficients with $j\le c_1n$. Let $\kappa\ge5$ and $\alpha=C_1j^3/n$. The maximum of $(\alpha/\kappa^2)^\kappa$ over all $\kappa>0$ is $\exp(2\sqrt\alpha/e)$. If $\alpha\le\kappa^2$, then $(\alpha/\kappa^2)^\kappa\le(\alpha/\kappa^2)^5\le\alpha^5$, and otherwise $\alpha>1$ and $(\alpha/\kappa^2)^\kappa\le\alpha^5e^{\sqrt\alpha}$. The last bound holds in both cases. Since $\sqrt\alpha\le j\sqrt{C_1c_1}$, we may choose $c_1$ such that $e^{\sqrt\alpha}\le\rho^{-j/2}$. By \eqref{coeff}
\[
 \sum_{j\le c_1n}\sum_{\kappa\ge5}\bigl|[y^j]F_\kappa\bigr|\,y_1^j\ \le\ \sum_{j\ge1}2j^2\Bigl(\frac{C_1j^3}n\Bigr)^5\rho^{j/2}=O(n^{-5}) .
\]
Let $j>c_1n$. On the circle $|y|=y_2$ we have $|Z(y)|\le e^{C\sqrt n}$ and
\[
 \bigl|\det(I-y^2UU^T)\bigr|\le\prod_l(1+y_2^2\sigma_l^2)\le e^{y_2^2\|U\|^2}\le C .
\]
Hence $|[y^j]F|\le Ce^{C\sqrt n}y_2^{-j}$, and the sum of $|[y^j]F|\,y_1^j$ over all $j>c_1n$ is exponentially small. By \eqref{coeff} the same is true for the sums of $|[y^j]F_\kappa|\,y_1^j$ over $j>c_1n$ with $\kappa\le4$. Altogether $F(y)=1+\sum_{\kappa\le4}F_\kappa(y)+O(n^{-5})$ for $|y|\le y_1$.
\end{proof}

\section{Comparison of two matrices}\label{comparison}
Let $\vartheta_0<1$ and $y_1$ be as in Section~\ref{expansion}, and let $M,M'\in\Lambda_n^k$ with $\vartheta(M),\vartheta(M')\le\vartheta_0$. We put $s=s(M)$, $s'=s(M')$ and $S=s+s'$. We compare the two factors in Proposition~\ref{expand} for $M$ and for $M'$. In the whole section $0\le y\le y_1$, and all bounds are uniform in $y$. We put
\[
 g=\frac1{1-\beta y^2},\qquad \zeta=gy^2,\qquad d_n(y)=\frac{n-1}2\log g .
\]
These numbers depend only on $n,k,y$. Since $\beta=O(1/n)$, we have $g=1+O(1/n)$, $\zeta=y^2+O(1/n)$ and $0\le d_n(y)\le C$.

\begin{lemma}\label{determinant}
We have
\[
 \log\det(I-y^2UU^T)^{-1/2}=d_n(y)+\frac{y^4s}{4k^4}+O\Bigl(\frac s{n^5}+\frac{s^{3/2}}{n^6}\Bigr)
\]
and
\[
 d_n(y)+\frac{y^4s}{6k^4}\ \le\ \log\det(I-y^2UU^T)^{-1/2}\ \le\ d_n(y)+\frac{Cs}{n^4} .
\]
\end{lemma}
\begin{proof}
Let $x_1,\dots,x_n$ be the eigenvalues of $k^{-2}E$. Then $\sum_ix_i=0$ and $\sum_ix_i^2=s/k^4$. In particular $|x_i|\le\sqrt s/k^2$. By \eqref{gram} the matrix $I-y^2UU^T$ is the identity on the constant vectors, and on the vectors with sum zero it is equal to $g^{-1}(I-\zeta k^{-2}E)$. Since the constant vectors belong to the kernel of $E$,
\[
 \log\det(I-y^2UU^T)^{-1/2}=d_n(y)+\frac12\sum_i\bigl(-\log(1-\zeta x_i)-\zeta x_i\bigr) .
\]
For the vectors with sum zero the eigenvalues of $UU^T$ are the numbers $\beta+x_i$ and lie between $0$ and $\vartheta_0^2$. It follows that $-\zeta\beta\le\zeta x_i\le\rho^2$, because $1-\zeta x_i=g(1-y^2(\beta+x_i))\ge1-\rho^2$. For large $n$ all numbers $t=\zeta x_i$ lie in the interval $[-\frac12,\rho^2]$. On this interval
\[
 \frac{t^2}3\le-\log(1-t)-t\le Ct^2,\qquad \Bigl|-\log(1-t)-t-\frac{t^2}2\Bigr|\le C|t|^3 .
\]
The first inequality gives the second assertion, since $\zeta\ge y^2$. The first assertion follows from $\zeta^2=y^4+O(1/n)$ and
\[
 \sum_i|x_i|^3\le\frac{\sqrt s}{k^2}\cdot\frac s{k^4}=O\Bigl(\frac{s^{3/2}}{n^6}\Bigr).\qedhere
\]
\end{proof}

We turn to the terms $F_\kappa$. First we describe the matrix $\Gamma$.
\begin{lemma}\label{propagator}
Let $G=(I-\zeta k^{-2}E)^{-1}-I$ and $G^*=(I-\zeta k^{-2}E^*)^{-1}-I$. Then $\Gamma=\Gamma^0+\Gamma^1$ with
\[
 \Gamma^0=\begin{pmatrix}-\beta\zeta P&gy\,U\\ gy\,U^T&-\beta\zeta P\end{pmatrix},\qquad
 \Gamma^1=\begin{pmatrix}-g\,G&gy\,GU\\ gy\,U^TG&-g\,G^*\end{pmatrix}.
\]
The row and column sums of the matrices $G,G^*,GU$ are zero. All entries of $\Gamma^0$ and $\Gamma^1$ are $O(1/n)$. The norms of $G$, $G^*$ and $GU$ are $O(\sqrt s/n^2)$. The diagonal entries of $G$ and $G^*$ are nonnegative, and the traces of $G$ and $G^*$ are $O(s/n^4)$.
\end{lemma}
\begin{proof}
Let $R=(I-y^2UU^T)^{-1}$ and $R^*=(I-y^2U^TU)^{-1}$. Then $UR^*=RU$, and
\[
 \Gamma=I-(I+y\Omega)^{-1}=\begin{pmatrix}I-R&yRU\\ yU^TR&I-R^*\end{pmatrix} .
\]
As in the preceding proof $R=\frac1nJ+gP(I-\zeta k^{-2}E)^{-1}=\frac1nJ+g(P+G)$, since $G$ vanishes on the constant vectors. Here $g-1=\beta\zeta$. Hence $I-R=-\beta\zeta P-gG$ and $RU=g(U+GU)$. The same computation applies to $R^*$. This proves the formula for $\Gamma$. The row and column sums in question are zero, because $E,E^*$ and $U$ have this property.

The entries of $\Gamma$ are $O(1/n)$, as we have seen in the proof of Proposition~\ref{expand}. The entries of $\Gamma^0$ are $O(1/n)$ by \eqref{sizes} and since $\beta=O(1/n)$. So the same holds for $\Gamma^1$. We have $1-\zeta x_i\ge1-\rho^2$ in the notation of the preceding proof. Therefore $\|G\|\le C\|E\|/k^2=O(\sqrt s/n^2)$, and $\|GU\|\le\|G\|$. The diagonal entries of the positive definite matrix $I-\zeta k^{-2}E$ are one, so that those of its inverse are at least one. Finally
\[
 \tr G=\sum_i\Bigl(\frac1{1-\zeta x_i}-1-\zeta x_i\Bigr)\le C\sum_ix_i^2=O\Bigl(\frac s{n^4}\Bigr) .
\]
By \eqref{both} the same arguments apply to $G^*$.
\end{proof}

\begin{lemma}\label{firstorder}
Let
\[
 f_{n,k}(y)=-\frac{3(n-1)^2}{2n}(\beta\zeta)^2-\frac{2(n-1)(n-2)}{3n}(\beta\zeta)^3+\frac{2(n-k)(n-2k)}{3nk^2}(gy)^3 .
\]
Then $F_1(y)=f_{n,k}(y)+O(s/n^5)$. In particular the difference of the values of $F_1(y)$ for $M$ and for $M'$ is $O(S/n^5)$. For $k\le n-2$ we have $f_{n,k+1}(y)-f_{n,k}(y)=O(n^{-2})$.
\end{lemma}
\begin{proof}
By \eqref{kappa} a diagram with $\kappa=1$ has at most two vertices. Either it has one vertex of degree four, or two vertices of degree three. There are three partitions of the half-edges in the first case. In the second case six partitions give a triple edge and nine give one edge between two loops. Hence
\begin{equation}\label{F1}
 F_1(y)=-\frac34\sum_a\Gamma_{aa}^2+\frac13\sum_{a,b}\Gamma_{ab}^3+\frac12\sum_{a,b}\Gamma_{aa}\Gamma_{ab}\Gamma_{bb} .
\end{equation}
We use Lemma~\ref{propagator}. The diagonal entries of $\Gamma$ are $-\alpha-g\,t_a$, where $\alpha=\beta\zeta(1-\frac1n)$, and where the $t_a$ are the diagonal entries of $G$ and $G^*$. We have $0\le t_a=O(1/n)$ and $\sum_at_a=O(s/n^4)$. So the first sum is $2n\alpha^2+O(s/n^5)$. The row sums of $\Gamma$ are zero. Hence the third sum is
\[
 g^2\sum_{a,b}t_a\Gamma_{ab}t_b=O\Bigl(\frac1n\Bigr)\Bigl(\sum_at_a\Bigr)^2=O\Bigl(\frac s{n^5}\Bigr),
\]
because $s\le n^4$.

In the second sum we consider first the pairs of rows $a=i$, $b=j$. We expand the third power of $\Gamma_{ij}=-(\beta\zeta P_{ij}+g\,G_{ij})$. The sum of $P_{ij}^3$ is $(n-1)(n-2)/n$. We have $P_{ij}^2=(1-\frac2n)[i=j]+\frac1{n^2}$, so that the sum of $P_{ij}^2G_{ij}$ is $(1-\frac2n)\tr G=O(s/n^4)$. Its coefficient is $O(\beta^2)$. The sum of $P_{ij}G_{ij}^2$ is at most $\|G\|^2=O(s/n^4)$, and its coefficient is $O(\beta)$. Finally the sum of $|G_{ij}|^3$ is $O(1/n)\|G\|^2=O(s/n^5)$. The pairs of columns are treated in the same way. Together the pairs of these two kinds contribute $-2(\beta\zeta)^3(n-1)(n-2)/n+O(s/n^5)$.

The pairs of a row and a column contribute $2(gy)^3\sum_{i,j}(U_{ij}+V_{ij})^3$ with $V=GU$. The entries of $U$ are $\frac1k-\frac1n$ and $-\frac1n$. Hence the sum of $U_{ij}^3$ is
\[
 nk\Bigl(\frac{n-k}{kn}\Bigr)^3-\frac{n(n-k)}{n^3}=\frac{(n-k)(n-2k)}{nk^2},
\]
and
\begin{equation}\label{square}
 U_{ij}^2=\Bigl(\frac1k-\frac2n\Bigr)U_{ij}+\frac{n-k}{kn^2} .
\end{equation}
Since the entries of $V$ have sum zero,
\[
 \sum_{i,j}U_{ij}^2V_{ij}=\Bigl(\frac1k-\frac2n\Bigr)\tr(GUU^T)=\Bigl(\frac1k-\frac2n\Bigr)\Bigl(\beta\tr G+\frac1{k^2}\tr(GE)\Bigr)=O\Bigl(\frac s{n^5}\Bigr),
\]
because $|\tr(GE)|\le\|G\|\,\|E\|$. For the entry bound on $V$, set $T_0=\zeta E/k^2$. Each row of $T_0$ has Euclidean norm $O(n^{-1/2})$ since $|E_{ij}|\le n$. The operator norm of $(I-T_0)^{-1}$ is bounded by $(1-\rho^2)^{-1}$, so each row of $G=T_0(I-T_0)^{-1}$ satisfies the same order bound. The column norms of $U$ are $O(n^{-1/2})$. This gives $V_{ij}=O(n^{-1})$ uniformly, including at $y=0$. The sums of $U_{ij}V_{ij}^2$ and of $V_{ij}^3$ are $O(1/n)\|V\|^2=O(s/n^5)$, since the entries of $U$ and $V$ are $O(1/n)$. This proves the formula for $F_1(y)$.

If $k$ is replaced by $k+1$, then $\beta$ decreases by $\frac n{(n-1)k(k+1)}=O(n^{-2})$. Hence $g$ and $\zeta$ change by $O(n^{-2})$, and $\beta\zeta$ is $O(n^{-1})$ and changes by $O(n^{-2})$. The number $(n-k)(n-2k)/(nk^2)$ is $O(n^{-1})$ and changes by $O(n^{-2})$. This proves the last assertion.
\end{proof}

For the terms with $\kappa\ge2$ we use a normalized count of homomorphisms. Let $N=M-\frac knJ=kU$. Its entries are $1-\frac kn$ and $-\frac kn$. Let $K$ be a bipartite multigraph whose vertices are divided into row vertices and column vertices such that every edge joins a row vertex to a column vertex. We put
\[
 t_M(K)=n^{-|V(K)|}\sum_a\prod_{vw}N_{a(v)a(w)},
\]
where $a$ runs over all maps from $V(K)$ to $\{1,\dots,n\}$, and the product is over all edges of $K$ with row vertex $v$ and column vertex $w$. We have $|t_M(K)|\le1$. The following facts are immediate.
\begin{enumerate}
\item[(i)] Isolated vertices can be deleted from $K$ without changing $t_M(K)$.
\item[(ii)] If $K$ has a vertex of degree one, then $t_M(K)=0$.
\item[(iii)] If $K$ has multiple edges, then $t_M(K)$ is a linear combination of the numbers $t_M(K')$ for simple subgraphs $K'$ of $K$. The coefficients depend only on $k/n$ and $K$, and they are bounded in terms of $K$.
\end{enumerate}
For (iii) we note that by \eqref{square} every power of $N_{ij}$ is a linear combination of $N_{ij}$ and~$1$. It follows that for every $K$ the number $t_M(K)$ is a linear combination of $1$ and of numbers $t_M(K')$, where $K'$ runs over the nonempty simple subgraphs of $K$ in which all degrees are at least two. The coefficients do not depend on $M$.

For a graph $K$ let $m(K)$ be the sum of the numbers $\max(|E(K_0)|-|V(K_0)|,0)$ over all components $K_0$ of $K$. This number does not increase if we delete an edge or an isolated vertex or if we contract an edge which is not a loop. This is clear except for the deletion of a bridge. In this case a component with $|E|-|V|=x$ is divided into two components for which these differences are at least $-1$ and have the sum $x-1$, and the assertion follows also here.

\begin{lemma}\label{densities}
Let $K$ be a nonempty simple bipartite graph with at most $12$ edges in which all degrees are at least two.

\textup{(a)} If $m(K)\le3$, then $|t_M(K)|\le C\bigl(\frac1n+\frac{\sqrt s}{n^2}+\frac s{n^4}\bigr)$.

\textup{(b)} If $m(K)\le2$, then $|t_M(K)-t_{M'}(K)|\le\frac C{n^2}\bigl(1+\sqrt S+\frac S{n^3}\bigr)$.
\end{lemma}
\begin{proof}
Suppose first that $K$ has a vertex $v$ of degree two. By symmetry we may assume that it is a column vertex. Let $w,w'$ be its neighbors. By \eqref{gram}
\[
 \sum_jN_{ij}N_{i'j}=\mu\Bigl([i=i']-\frac1n\Bigr)+E_{ii'} .
\]
We insert this for the sum over $a(v)$ in the definition of $t_M(K)$ and obtain
\begin{equation}\label{split}
 t_M(K)=\frac\mu{n^2}\bigl(t_M(K_1)-t_M(K_2)\bigr)+r,\qquad |r|\le\frac1{n^3}\sum_{i,i'}|E_{ii'}|\le\frac{\sqrt s}{n^2} .
\end{equation}
Here $K_2$ arises from $K$ if we delete $v$, and $K_1$ arises from $K$ if we contract the two edges at $v$. The powers of $n$ are as stated, since $K_1$ has two vertices less than $K$ and $K_2$ has one vertex less. Since $\mu\le n$, this proves (a) in the present case.

Suppose now that all degrees of $K$ are at least three and that $m(K)\le3$. Then $\frac12|V(K)|\le|E(K)|-|V(K)|=m(K)\le3$. Hence $K$ has at most six vertices. Since it is simple and bipartite, it is the complete bipartite graph $K_{3,3}$, and $m(K)=3$. For three rows $i,i',i''$ the sum of $N_{ij}N_{i'j}N_{i''j}$ over $j$ is at most $n$ in absolute value. Therefore
\[
 |t_M(K_{3,3})|\ \le\ \frac1{n^5}\sum_{i,i',i''}\Bigl(\sum_jN_{ij}N_{i'j}N_{i''j}\Bigr)^2=\frac1{n^5}\sum_{j,j'}\Bigl(\sum_iN_{ij}N_{ij'}\Bigr)^3 .
\]
The inner sum on the right is $\mu([j=j']-\frac1n)+E^*_{jj'}$. For $j=j'$ it is at most $n$. For $j\ne j'$ the absolute value of its third power is at most $4+4|E^*_{jj'}|^3\le4+4n(E^*_{jj'})^2$. Hence $|t_M(K_{3,3})|\le\frac1n+\frac4{n^3}+\frac{4s}{n^4}$. This completes the proof of (a).

If $m(K)\le2$, then $K$ is not the graph $K_{3,3}$, and it has a vertex of degree two. We use \eqref{split} for $M$ and for $M'$. We have $m(K_1),m(K_2)\le2$. By the facts above $t_M(K_1)-t_{M'}(K_1)$ is a linear combination of the differences $t_M(K')-t_{M'}(K')$ for certain graphs $K'$ to which we can apply (a), and similarly for $K_2$. Thus these differences are at most $C(\frac1n+\frac{\sqrt S}{n^2}+\frac S{n^4})$. Since $\mu/n^2\le1/n$, the assertion (b) follows from \eqref{split}.
\end{proof}

\begin{lemma}\label{higher}
Let $\kappa\in\{2,3,4\}$. The difference of the values of $F_\kappa(y)$ for $M$ and for $M'$ is at most $\frac C{n^4}\bigl(1+\sqrt S+\frac Sn\bigr)$ in absolute value.
\end{lemma}
\begin{proof}
It is enough to consider $\Gamma(H)$ for a single diagram $H$ with $V$ vertices and $V+\kappa$ edges. We insert $\Gamma=\Gamma^0+\Gamma^1$ in each factor and expand. First we consider a product for $M$ in which at least one factor belongs to $\Gamma^1$. If this factor corresponds to a loop, then it is one of the diagonal entries of $\Gamma^1$, and the sum of their absolute values is $O(s/n^4)$ by Lemma~\ref{propagator}. The other $V+\kappa-1$ factors are $O(1/n)$, and there are $(2n)^{V-1}$ possible values of $a$ at the other vertices. Hence the sum over all $a$ is $O(s/n^{4+\kappa})$. If the factor corresponds to an edge with two different ends, we use
\[
 \sum_{a,b}|\Gamma^1_{ab}|\le2n\|\Gamma^1\|=O(\sqrt s/n)
\]
and obtain in the same way the bound $O(\sqrt s/n^{\kappa+2})$. Since $\kappa\ge2$, both bounds are as required. The same holds for $M'$.

There remain the products in which all factors belong to $\Gamma^0$. We fix the set of the vertices of $H$ which $a$ maps to rows. The other vertices are mapped to columns. An edge which joins two vertices of the same kind has the factor $-\beta\zeta([a(v)=a(v')]-\frac1n)$, and an edge between vertices of different kinds has the factor $\frac{gy}kN_{a(v)a(v')}$ or $\frac{gy}kN_{a(v')a(v)}$. We expand the factors $[a(v)=a(v')]-\frac1n$ for all edges of the first kind which are not loops. For loops this factor is $1-\frac1n$. In this way the sum over $a$ becomes a linear combination of numbers $n^{|V(K)|}t_M(K)$. Here $K$ is a bipartite multigraph which arises from $H$ if we contract some of the edges of the first kind one after another and delete the others, together with the loops which occur. The coefficients do not depend on $M$ and are $O(n^{-(V+\kappa)})$. Since $|V(K)|\le V$, we obtain a linear combination of the numbers $t_M(K)$ with coefficients $O(n^{-\kappa})$ which do not depend on $M$.

All degrees of $H$ are at least three. Hence $|E|-|V|$ is positive for each component of $H$, and $m(H)=\kappa$. It follows that $m(K)\le\kappa$. By the facts (i)--(iii) we may replace $t_M(K)$ by $1$ and by numbers $t_M(K')$, where $K'$ is a nonempty simple graph in which all degrees are at least two, with $m(K')\le\kappa$ and with at most $V+\kappa\le12$ edges. For $\kappa=2$ we use Lemma~\ref{densities}(b), for $\kappa=3$ Lemma~\ref{densities}(a) for $M$ and $M'$, and for $\kappa=4$ the bound $|t_M(K')|\le1$. The differences are at most
\[
 \frac C{n^4}\Bigl(1+\sqrt S+\frac S{n^3}\Bigr),\qquad \frac C{n^3}\Bigl(\frac1n+\frac{\sqrt S}{n^2}+\frac S{n^4}\Bigr),\qquad \frac C{n^4}
\]
in the three cases.
\end{proof}

\begin{proposition}\label{quotient}
Let $M,M'\in\Lambda_n^k$ with $\vartheta(M),\vartheta(M')\le\vartheta_0$. For $0\le y\le y_1$ we have
\[
 \frac{Z_M(y)}{Z_{M'}(y)}=1+\frac{y^4(s-s')}{4k^4}+O(\tau),\qquad \tau=\frac1{n^4}\Bigl(1+\sqrt S+\frac Sn+\frac{S^{3/2}}{n^2}\Bigr).
\]
\end{proposition}
\begin{proof}
We use Proposition~\ref{expand}. By Lemma~\ref{determinant} the quotient of the determinants is
\[
 \exp\Bigl(\frac{y^4(s-s')}{4k^4}+O(\tau)\Bigr) .
\]
The exponent is bounded, since $S\le2n^4$. Its square is $O(S^2/n^8)+O(\tau)$, and $S^2/n^8\le2S^{3/2}/n^6\le2\tau$. Hence this quotient is equal to $1+\frac{y^4(s-s')}{4k^4}+O(\tau)$. By Lemmas~\ref{firstorder} and~\ref{higher} the quotient of the sums $1+F_1(y)+\dots+F_4(y)+O(n^{-5})$ for $M$ and $M'$ is $1+O(\tau)$.
\end{proof}

\section{The minimum at positive density}\label{proofs}
We first estimate $b(M)$ itself. For a number $\vartheta_0<1$ we use the notation of Sections~\ref{expansion} and~\ref{comparison}. We write
\[
 \hat y=n/T,\qquad \E_1[\,\cdot\,]=\E[\,\cdot\,;\,\hat y\le y_1],\qquad a_n=\E_1\bigl[e^{d_n(\hat y)}\bigr] .
\]
The number $a_n$ depends on $n,k$ and $\vartheta_0$ but not on $M$. For $0\le m\le n$ the expectation of $T^{-m}$ is $(n-m)!/n!$. Hence
\begin{equation}\label{moments}
 \E\hat y=1,\qquad \E(\hat y-1)^2=\frac1{n-1},\qquad \E\hat y^4=1+O(1/n) .
\end{equation}
The probability of the event $\hat y>y_1$ is $O(e^{-cn})$. By the Cauchy-Schwarz inequality the contribution of this event to the expectations in \eqref{moments} is also $O(e^{-cn})$, since the expectation of $\hat y^8$ is bounded.
\begin{lemma}\label{smooth}
Let $h$ be a function on $[0,y_1]$ with $|h|\le C$ and $|h'|\le C$. Then
\[
 \E_1\bigl[(\hat y^4-1)h(\hat y)\bigr]=O(1/n) .
\]
\end{lemma}
\begin{proof}
We replace $h(\hat y)$ by $h(1)$. The error is at most $C\,\E_1(\hat y-1)^2=O(1/n)$, and $\E_1[\hat y^4-1]=O(1/n)$ by \eqref{moments}.
\end{proof}

\begin{lemma}\label{size}
Let $\vartheta_0<1$, and let $M\in\Lambda_n^k$ with $\vartheta(M)\le\vartheta_0$ and $s=s(M)$. Then
\[
 \Bigl(1-\frac Cn\Bigr)\Bigl(1+\frac{cs}{n^4}\Bigr)a_n\ \le\ b(M)\ \le\ \Bigl(1+\frac Cn\Bigr)\Bigl(1+\frac{Cs}{n^4}\Bigr)a_n ,
\]
and $\frac12\le a_n\le C$. Moreover $a_n=\bigl(1+O(\frac1n)\bigr)e^{(n-k)/(2k)}$.
\end{lemma}
\begin{proof}
The bounds for $a_n$ follow from $0\le d_n\le C$. By Proposition~\ref{expand} we have $Z(y)=(1+O(\frac1n))\det(I-y^2UU^T)^{-1/2}$ for $0\le y\le y_1$. We insert the second assertion of Lemma~\ref{determinant}. Since $s\le n^4$, this gives
\[
 \Bigl(1-\frac Cn\Bigr)\Bigl(1+\frac{y^4s}{6n^4}\Bigr)e^{d_n(y)}\ \le\ Z(y)\ \le\ \Bigl(1+\frac Cn\Bigr)\Bigl(1+\frac{Cs}{n^4}\Bigr)e^{d_n(y)} .
\]
Now we put $y=\hat y$ and use Lemma~\ref{smallT}. The expectation $\E_1[\hat y^4e^{d_n(\hat y)}]$ is at least a positive constant multiple of $a_n$, because $\hat y\ge\frac12$ with probability at least $\frac12$. The exponentially small error is absorbed by the factors $1\pm\frac Cn$. This proves the first assertion.

The function $e^{d_n}$ has bounded first and second derivatives on $[0,y_1]$. By \eqref{moments} its expectation is $e^{d_n(1)}+O(\frac1n)$, and
\[
 d_n(1)=-\frac{n-1}2\log(1-\beta)=\frac{(n-1)\beta}2+O\Bigl(\frac1n\Bigr)=\frac{n-k}{2k}+O\Bigl(\frac1n\Bigr) .\qedhere
\]
\end{proof}

\begin{proof}[Proof of Theorem~\ref{variance}(a)]
Let $\vartheta_0=\frac12$. By \eqref{theta} we can choose $\eta>0$ such that $S\le\eta n^4$ implies $\vartheta(M),\vartheta(M')\le\frac12$ for all large $n$. We write $\delta=(s-s')/(4k^4)$ and let $\tau$ be as in Proposition~\ref{quotient}. By this proposition and Lemma~\ref{smallT}
\[
 b(M)-b(M')=\E_1\bigl[Z_M(\hat y)-Z_{M'}(\hat y)\bigr]+O(e^{-cn})=\delta\,\E_1\bigl[\hat y^4Z_{M'}(\hat y)\bigr]+O(\tau) .
\]
Let $h(y)=\det(I-y^2UU^T)^{-1/2}$ for the matrix $U$ which belongs to $M'$. On $[0,y_1]$ this function is bounded, and
\[
 \frac{h'(y)}{h(y)}=\sum_l\frac{y\,\sigma_l^2}{1-y^2\sigma_l^2}
\]
is bounded by \eqref{sizes}. Moreover $Z_{M'}(y)=h(y)+O(\frac1n)$. Hence Lemma~\ref{smooth} gives
\[
 \E_1\bigl[\hat y^4Z_{M'}(\hat y)\bigr]=\E_1\bigl[Z_{M'}(\hat y)\bigr]+O(1/n)=b(M')+O(1/n) .
\]
Since $|\delta|/n\le CS/n^5\le C\tau$, we obtain $b(M)-b(M')=\delta\,b(M')+O(\tau)$. We divide by $b(M')\ge1$.
\end{proof}

\begin{proof}[Proof of Theorem~\ref{variance}(b)]
We use Lemma~\ref{size} with $\vartheta_0=\frac12$. It gives a constant $B$ such that $b(M')\le B$ for all $M'\in\Lambda_n^k$ with $\vartheta(M')\le\frac12$. By Lemma~\ref{almost} there is a number $\vartheta_0$ with $\frac12\le\vartheta_0<1$, which depends only on $\e$, such that $b(M)\ge2B$ for all $M\in\Lambda_n^k$ with $\vartheta(M)\ge\vartheta_0$. We fix this number.

Let $s\ge C_0(1+s')$ with a constant $C_0$ which will be chosen sufficiently large. Then $s'\le n^4/C_0$, and $\vartheta(M')\le\frac12$ by \eqref{theta}. Let $\eta$ be as in part~(a), and let $0<\eta_1\le\frac12\eta$. We first suppose that $s\le\eta_1n^4$. Then $S\le2s\le\eta n^4$ and part~(a) applies. We have $s-s'\ge\frac12s$ and $1+\sqrt S\le1+\sqrt{2s}\le3s/\sqrt{C_0}$. Moreover $S^{3/2}/n^2\le3\sqrt{\eta_1}\,s$. Hence
\[
 \frac{\per M}{\per M'}\ \ge\ 1+\frac s{8n^4}-\frac{Cs}{n^4}\Bigl(\frac1{\sqrt{C_0}}+\frac1n+\sqrt{\eta_1}\Bigr) .
\]
If $\eta_1$ is sufficiently small and $C_0$ and $n$ are sufficiently large, this is at least $1+\frac s{16n^4}$.

We fix $\eta_1$ and suppose now that $s>\eta_1n^4$. If $\vartheta(M)\ge\vartheta_0$, then $b(M)\ge2b(M')\ge(1+\frac s{n^4})b(M')$. If $\vartheta(M)<\vartheta_0$, we apply Lemma~\ref{size} to $M$ and $M'$ with the given number $\vartheta_0$. Since $s'\le s/C_0$ and $1\le s/(\eta_1n^4)$, we obtain
\[
 \frac{b(M)}{b(M')}\ \ge\ \Bigl(1-\frac Cn\Bigr)\frac{1+cs/n^4}{1+Cs'/n^4}\ \ge\ 1+\frac s{n^4}\Bigl(c'-\frac C{C_0}-\frac C{\eta_1n}\Bigr)
\]
with a constant $c'>0$. The constants $C$ and $c'$ do not depend on $C_0$. If $C_0$ and $n$ are sufficiently large, the last bracket is at least $\frac12c'$.
\end{proof}

\begin{proof}[Proof of Theorem~\ref{main}]
If $k\ge v-1$, then every matrix in $\Lambda_v^k$ is the incidence matrix of a symmetric design. Let $k\le v-2$. Counting the ones in the columns which meet a row of $D$ gives $\lambda(v-1)=k(k-1)$. So $\lambda$ is the number in \eqref{sdef}, we have $s(D)=0$, and $s=s(M)>0$ since $M$ does not come from a design. By Lemma~\ref{gap} we have $s\ge\sqrt v$ for large $v$. This is larger than the constant $C$ in Theorem~\ref{variance}(b), and the assertion follows with $c(\e)=\eta$.
\end{proof}

\begin{proof}[Proof of Corollary~\ref{cases}]
The quotient $k/v$ is at least $\frac13$ in the case (a) and at least $\frac12$ in the case (b). In the case (c) it is at least $1/(q+1)$, and $v$ tends to infinity with $d$. Hence Theorem~\ref{main} applies. The complement of a symmetric $(v,k,\lambda)$ design is a symmetric $(v,v-k,v-2k+\lambda)$ design. The assertions follow since a symmetric $(q^2+q+1,q+1,1)$ design is a projective plane of order $q$.
\end{proof}

\begin{proof}[Proof of Corollary~\ref{allorders}]
Let $M'\in\Lambda_n^k$ with $s(M')=s_0$, and let $s=s(M)$. By Theorem~\ref{variance}(b) we have $s\le C(1+s_0)$, since the permanent of $M$ is not larger than that of $M'$. By Lemma~\ref{exist} $s_0\le3n^3$. Hence $S=s+s_0\le C(1+s_0)$ and $S\le\eta n^4$ for large $n$, and part~(a) of the theorem gives
\[
 s-s_0\ \le\ C\Bigl(1+\sqrt S+\frac Sn+\frac{S^{3/2}}{n^2}\Bigr)\ \le\ C\Bigl(1+\sqrt{s_0}+\frac{s_0}{\sqrt n}\Bigr) .\qedhere
\]
\end{proof}

\begin{proof}[Proof of Corollary~\ref{leastvalue}]
Let $M$ have the least permanent in $\Lambda_n^k$. By Lemma~\ref{exist} and Corollary~\ref{allorders} we have $s(M)=O(n^3)$, and $\vartheta(M)\le\frac12$ by \eqref{theta}. Put $a=(n-k)/k$. Uniformly on $[0,y_1]$,
\begin{align*}
 d_n(y)&=ay^2/2+a^2y^4/(4n)+O(n^{-2}),\\
 f_{n,k}(y)&=n^{-1}\left(-3a^2y^4/2+2a(a-1)y^3/3\right)+O(n^{-2}).
\end{align*}
Proposition~\ref{expand} and Lemmas~\ref{determinant} and
\ref{firstorder} now give
\[
 Z_M(y)=e^{ay^2/2}\left(1+\frac{-5a^2y^4/4+2a(a-1)y^3/3}{n}
              +\frac{y^4s(M)}{4k^4}+O(n^{-3/2})\right).
\]
The inverse moments in \eqref{moments} give
$\E(\hat y-1)^4=O(n^{-2})$ by expansion, and hence
$\E|\hat y-1|^3=O(n^{-3/2})$. Taylor expansion of $e^{ay^2/2}$
at one contributes $(a+a^2)/(2n)$ in relative terms, while
in the terms of order $n^{-1}$ we may set $y=1$ with expected
error $O(n^{-3/2})$. Use Lemma~\ref{smallT} and take logarithms.
The coefficient besides the variance is
\[
 (a+a^2)/2-5a^2/4+2a(a-1)/3
                 =-(2a+a^2)/12 .
\]
Finally $s(M)-s_0=O(n^{5/2})$ by Corollary~\ref{allorders}.
\end{proof}

\begin{proof}[Proof of Theorem~\ref{monotone}]
Since $b(A)=\frac{n^n}{n!}\per(\frac1kA)$ for $A\in\Lambda_n^k$, we have to compare the least values of $b$ on $\Lambda_n^k$ and on $\Lambda_n^{k+1}$. At $k=n-1$ the normalized value divided by $n!/n^n$ is
$(1-1/n)^{-n}\sum_{j=0}^n(-1)^j/j!$ by inclusion and exclusion.
Its logarithm is $1/(2n)+O(n^{-2})$. This gives both assertions
at the endpoint. Let $k\le n-2$, and let $M$ have the least permanent in $\Lambda_n^k$. As we have seen, $s=s(M)=O(n^3)$. The matrix $J-M$ belongs to $\Lambda_n^{n-k}$. By Hall's theorem there is a permutation matrix $\Pi$ such that $M'=M+\Pi$ is a binary matrix. Then $M'\in\Lambda_n^{k+1}$. We put $s'=s(M')$. For $i\ne j$ the inner product of the rows $i$ and $j$ of $M'$ exceeds that of the rows of $M$ by $(M\Pi^T)_{ij}+(\Pi M^T)_{ij}$, a number between $0$ and $2$. The number $\lambda$ increases by $\frac{2k}{n-1}\le2$. Hence $\sqrt{s'}\le\sqrt s+2n$ and
\begin{equation}\label{adding}
 s'\le s+4n\sqrt s+4n^2=s+O(n^{5/2}) .
\end{equation}
By \eqref{theta} we have $\vartheta(M),\vartheta(M')\le\frac12$ for large $n$. We use the results of Sections~\ref{expansion} and~\ref{comparison} with $\vartheta_0=\frac12$ for $M$ and, with $k+1$ in place of $k$, for $M'$. We write $d_{n,k}$ for the function $d_n$ which belongs to $k$. Since $s,s'=O(n^3)$, Proposition~\ref{expand}, Lemma~\ref{determinant} and Lemma~\ref{firstorder} give for $0\le y\le y_1$
\[
 \log Z_M(y)=d_{n,k}(y)+\frac{y^4s}{4k^4}+f_{n,k}(y)+O(n^{-3/2})
\]
and the corresponding formula for $M'$ with $k+1$ and $s'$. Let $\beta'$ be the number $\beta$ which belongs to $k+1$. Then $\beta-\beta'=\frac n{(n-1)k(k+1)}$ and
\[
 d_{n,k}(y)-d_{n,k+1}(y)=\frac{n-1}2\log\frac{1-\beta'y^2}{1-\beta y^2}
    =\frac{ny^2}{2k(k+1)}+O(n^{-2}).
\]
The norm estimate giving \eqref{adding} also holds with the roles
reversed. In fact $|\sqrt{s'}-\sqrt s|\le2n$, so if either
variance sum is $O(n^3)$ then both are, and
$|s'/(k+1)^4-s/k^4|=O(n^{-3/2})$. Lemma~\ref{firstorder}
now gives
\[
 Z_{M'}(y)=Z_M(y)\left(1-\frac{ny^2}{2k(k+1)}
                                   +O(n^{-3/2})\right).
\]
By \eqref{moments}, $\E_1|\hat y^2-1|=O(n^{-1/2})$.
Since $Z_M$ is bounded on this interval and $b(M)\ge1$,
Lemma~\ref{smallT} gives
\[
 \log\frac{b(M')}{b(M)}=-\frac{n}{2k(k+1)}+O(n^{-3/2}).
\]
Starting with a minimizer at $k$ gives the required upper bound.
For the reverse bound take a minimizer at $k+1$ and delete a
permutation matrix in its support. The same estimate applies
to this pair. Since the main term is at most $-1/(2n)$, the
decrease is strict for all sufficiently large $n$.
\end{proof}

\section{Comparing two symmetric designs}\label{small}
For a binary matrix $D$ write $b_{33}(D)$ for the number of
three by three all-one submatrices. Rows and columns in a
submatrix are unordered. We show that this number distinguishes
designs at the next relevant order.

\begin{theorem}\label{sameparameters}
Let $D,D'$ be symmetric designs of order $n$ with the same
parameters and $k\ge\e n$. Put $\delta_{33}=b_{33}(D)-b_{33}(D')$. Then
\[
 \frac{\per D}{\per D'}=
 1+\frac{64\delta_{33}}{k^9}
 +O_\e\left(\frac{|\delta_{33}|}{n^{10}}+\frac1{n^6}\right).
\]
In particular the error is $O_\e(n^{-5})$.
\end{theorem}

\begin{proof}
The case $k=n$ is immediate. We use Proposition~\ref{expand}
with $\vartheta_0=1/2$, which is possible by \eqref{theta}.
We shall also use the expansion with $F_5$ retained and error
$O(n^{-6})$. For this, in the proof following \eqref{coeff}
start the sum at $\kappa=6$, replacing the fifth powers of
$\alpha$ there by sixth powers, and keep the terms with
$\kappa\le5$ in the estimate for $j>c_1 n$.

For a design both $E$ and $E^*$ vanish. The determinant is
the same for the two matrices and $\Gamma=\Gamma^0$.
Consider the reduction to $t_D(K)$ in Lemma~\ref{higher}.
For a vertex of degree two we have the exact reduction
\eqref{split} with $r=0$. The same is true for a row vertex,
using $E^*=0$. Reducing multiple edges and removing isolated
vertices as before, we can therefore continue until the graph
is empty or is simple with minimum degree at least three.
All coefficients in these reductions are bounded in terms of
the initial diagram and the parameters $k/n,\e$. None depends
on the design. No operation increases $m(K)$ or the number of
edges. A nonempty reduced graph has at least six vertices and
$m(K)\ge |V(K)|/2\ge3$. Thus $F_1,F_2$ are independent of
the design.

We record a bound for any fixed simple bipartite $K$ with
minimum degree at least three. Put $B=D-(k/n)J$. Assign independent
uniform row indices to its row vertices. A column vertex of
degree $d$ gives the factor
\[
 Z_d(i_1,\ldots,i_d)=\frac1n\sum_j\prod_{l=1}^d B_{i_lj}.
\]
Its absolute value is at most one and
\[
 \E Z_d^2=\frac1{n^2}\sum_{j,j'}
 \left(\frac{\mu}{n}([j=j']-1/n)\right)^d=O(1/n).
\]
Using two column vertices and Cauchy--Schwarz, we obtain
$|t_D(K)|=O(1/n)$. Thus the differences at $\kappa=4,5$
are $O(n^{-5})$ and $O(n^{-6})$, respectively. We refine the first of these below.

For $\kappa=3$ the only possible nonempty reduced graph is
$K_{3,3}$. It has nine edges and six vertices. As these are
the two upper bounds in \eqref{kappa}, no edge or vertex
could have been lost. We must take three row and three column
vertices with all nine edges between them. There are
$\binom63$ choices of the row vertices and $(3!)^6$ choices
for the labeled half-edges. Hence the coefficient of
$n^6t_D(K_{3,3})$ in $F_3$ is
\[
       \frac{\binom63(3!)^6}{6!\,3^6}
              \left(\frac{gy}{k}\right)^9
       =\frac{16}{9}\left(\frac{gy}{k}\right)^9 .
\]
In the expansion of the product of the nine entries of $B$,
every proper subgraph gives a term independent of the design.
Indeed the same reduction applies to products of entries of
$D$ by writing $D=B+(k/n)J$. For the full graph a repeated
row or column index also gives a constant contribution after
summation. To see this, identify a prescribed pair of vertices
in the same part, collapse repeated edges by binarity and
use inclusion and exclusion. At most two vertices remain on
one side, so the reduction ends with the empty graph. Thus
\[
 n^6\bigl(t_D(K_{3,3})-t_{D'}(K_{3,3})\bigr)
            =36\bigl(b_{33}(D)-b_{33}(D')\bigr).
\]
In particular the difference on the right is $O(n^5)$.

For $\kappa=4$ a nonempty final graph has at most eight vertices,
minimum degree at least three and $m(K)\le4$. It is connected since
two such components require at least twelve vertices. A part of
size three forces the graph to be $K_{3,r}$ with $2r-3\le4$, hence
$r=3$. With both parts of size at least four, there must be exactly four
vertices on each side, each of degree three. This gives $K_{4,4}$
with a perfect matching removed.

For the latter graph the density is $O(n^{-2})$. Condition on four
independent row indices. The four column factors are the $Z_3$ on
the four triples. Any two share indices $i,j$. For a fresh uniform
index $l$, the identity $B^TB=\mu P$ gives
\[
 \E_l Z_3(i,j,l)^2
 \le\frac{\mu}{n^3}\sum_a B_{ia}^2B_{ja}^2=O(n^{-1}).
\]
Conditional independence of the two fresh indices makes the mean
of the product of the two squares $O(n^{-2})$. Pair the four factors
and apply Cauchy--Schwarz. Thus this graph contributes $O(n^{-6})$
to the difference of $F_4$ terms. The $K_{3,3}$ difference contributes
$O(n^{-4}|\delta_{33}|/n^6)$, since every reduced density at this order has
coefficient $O(n^{-4})$ by the reduction in Lemma~\ref{higher}.
All bounds are uniform in $y$.

On passing from $Z$ to the normalized permanent the multiplier of
the difference in $F_3$, apart from its constant coefficient,
is
\[
 \frac{\E_1[e^{d_n(\hat y)}(g(\hat y)\hat y)^9]}{b(D')}
                         =1+O(1/n).
\]
Indeed $g=1+O(1/n)$, $b(D')=a_n(1+O(1/n))$ and Taylor's
formula at one with \eqref{moments} applies to
$e^{d_n(y)}(y^9-1)$. The omitted part is exponentially small
by Lemma~\ref{smallT}. This proves the formula.
\end{proof}

\subsection{The two Hadamard parameters}
Let $N=2^d$, $n=N-1$, and let $H$ be a Hadamard matrix of
order $N$ whose first row and column consist of ones. Write
$H^\circ$ for the matrix left on deleting that row and column.
For $\sigma\in\{1,-1\}$ put
\[
 D_\sigma(H)=\tfrac12(J+\sigma H^\circ),\qquad
 k_\sigma=\tfrac12(n-\sigma).
\]
The two matrices are complementary symmetric designs. Conversely
every symmetric design of either of these orders and line sums
arises in this way. Indeed the row sums of
$\sigma(2D-J)$ are $-1$ and the inner products of distinct rows
are $-1$, by the design equation. Bordering with ones gives $H$.

Write $H_0=((-1)^{x\cdot y})_{x,y\in\mathbb F_2^d}$, with zero
first. For the rows $R_i$ of $H$ use normalized inner products
and coordinatewise multiplication. Put
\[
 T_{ijl}=\frac1N\sum_a H_{ia}H_{ja}H_{la},\qquad
 \Delta=1-\frac1{N^2}\sum_{i,j,l}T_{ijl}^{\,3}.
\]
Since $\sum_l T_{ijl}^2=1$, we have $\Delta\ge0$. For $H_0$,
each product of two rows is a row, so $\Delta=0$.

Let $\rho(H)$ be the least fraction of entries to be changed to obtain $H_0$, allowing arbitrary permutations of the rows and columns which fix the first row and column. We shall need that small $\Delta$ controls the total number of changes. For a pair of rows, closeness to a third row alone does not identify the group on which to use the characters.

\begin{lemma}\label{rigid}
For every normalized Hadamard matrix $H$ of order $N=2^d$,
\[
                 \rho(H)/1000\le \Delta\le30\rho(H).
\]
In particular, either $\rho(H)=0$ or $\Delta\ge1/(1000N)$.
\end{lemma}
\begin{proof}
Use normalized Hamming distance $d(A,B)$ on sign vectors. Write
\[
 e(i,j)=\min_l d(R_iR_j,R_l).
\]
Since $\sum_l T_{ijl}^3\le(\max_l T_{ijl})\sum_l T_{ijl}^2=\max_l T_{ijl}$, the average of $e(i,j)$ is at most $\Delta/2$. We first prove the upper bound on $\rho$. If $\Delta\ge1/2000$ it suffices that $\rho\le1/2$. Indeed, independently permute the noninitial rows and columns uniformly. The expected fraction of disagreements in the core is $(1-1/(N-1)^2)/2$, by the row sums. We may assume $N>1$.

Suppose $\Delta<1/2000$. Call an index $i$ good if $e(i,j)<1/64$ for at least $9N/10$ choices of $j$. The fraction of other indices is at most $320\Delta<0.16$. The first index is good. For a good $i$, map each such $j$ to the nearest row to $R_iR_j$. This is a partial injection, since distinct rows have distance $1/2$ and multiplication by a sign vector preserves distances.

A product $u$ of $m\le4$ good rows consequently maps at least $(1-m/10)N$ rows within distance $m/64$ of distinct rows, with strict inequality for $m>0$. To see this, compose the partial injections. At each step the domain loses at most $N/10$ indices and the errors add. Include the empty product, with error zero. Given two products of length at most four, the two domains intersect. Comparing their images on a common row shows that the products are either at distance less than $1/8$ or at distance greater than $3/8$.

On products of at most two good rows, distance less than $1/8$ is therefore an equivalence relation. Each product of at most four good rows is within $1/16$ of a product of at most two good rows. Indeed, take a good input row and a good output row for the partial injection. There are at least $(0.6-2\cdot0.16)N$ choices. The product of the two rows gives the assertion.

Multiply classes by multiplying representatives and taking the class of such an approximation. Changing both representatives and making the two approximations changes the result by less than $2/8+2/16=3/8$, so the class is unchanged. For a product of three classes each bracketing has error at most $2/16$ from the product of the same three representatives. The results have distance at most $1/4$ and are equivalent. Thus the classes form an abelian group of exponent at most two, with identity the constant row.

Each good row gives a different class. Conversely, choose one representative of length at most two from each class. Each takes at least $0.8N$ input rows within distance $1/32$ of an output row. For a fixed input row distinct representatives have distinct outputs, since equal outputs would make them equivalent. There are therefore at most $N/0.8$ classes and more than $0.84N$. The group order is a power of two, so it is $N$.

Identify the good rows with their classes and assign the remaining indices bijectively to the remaining classes. Denote the resulting group law by $*$. For uniformly chosen $i,j$ we have
\[
 \E_{i,j}\,d(R_iR_j,R_{i*j})
 \le \Delta/2+3\cdot320\Delta+32\Delta < 1000\Delta
\]
when $\Delta>0$, with equality to zero when $\Delta=0$. Indeed we charge one for either bad input or for $e(i,j)\ge1/64$. For good inputs with smaller error we also charge one if the nearest row is bad. For each fixed good $i$, injectivity bounds the number of these last exceptions by the number of bad rows. Otherwise the nearest row belongs to the product class.

For a column $f$, put $p_f=\Pr[f(i)f(j)\ne f(i*j)]$. Its normalized Fourier coefficients on this group satisfy
\[
  1-2p_f=\sum_{\chi}\widehat f(\chi)^3,\qquad
  d(f,\chi)=(1-\widehat f(\chi))/2.
\]
Both the columns and the characters are orthonormal bases in normalized inner product. Hence $(\widehat f(\chi)^2)_{f,\chi}$ is doubly stochastic. Its cost for the distances $d(f,\chi)$ is exactly $\sum_f p_f$. A permutation in a convex decomposition has at most this cost. The constant column is assigned to the trivial character with probability one. Thus we can change at most $N\sum_f p_f$ entries to obtain the character table, proving the required bound for $\rho$.

Conversely choose optimal permutations and index the rows by the binary group. Put $t=T_{i,j,i+j}$. Then
\[
 1-\sum_l T_{ijl}^3\le 1-t^3+1-t^2\le5(1-t).
\]
The average of $(1-t)/2$ is at most $3\rho(H)$, by counting disagreements in the three rows against the character table. This proves the other inequality.

Finally suppose $r>0$ rows differ from the chosen character table. The difference $w$ in each changed row is perpendicular to the unchanged rows. In the orthonormal basis of character-table rows it therefore has at most $r$ nonzero coefficients. If the support of $w$ has size $s$, each coefficient has absolute value at most $\sqrt{s/N}$ times the normalized Euclidean norm of $w$, by Cauchy--Schwarz. Parseval gives $rs\ge N$. Summing over the $r$ changed rows gives at least $N$ changed entries, as required.
\end{proof}

\begin{proposition}\label{signed}
For either sign, uniformly in $H$,
\[
 \frac{\per D_\sigma(H)}{\per D_\sigma(H_0)}
   =1-\sigma\,\frac{16\Delta}{9N^4}
         +O\left(\frac{\Delta}{N^5}+\frac1{N^6}\right).
\]
\end{proposition}
\begin{proof}
In this proof a difference means the value for $H$ minus the
value for $H_0$. We first evaluate the difference of the two
densities for $K_{3,3}$. For the full sign matrix the unnormalized
sum is $N^3\sum_{i,j,l}T_{ijl}^3$. In restricting the indices
to the core, all terms lost are independent of $H$. Indeed,
fixing any nonempty set of vertices to the first index deletes
those vertices and their incident factors, which are ones.
Expand the remaining sums by inclusion and exclusion, or
partition according to exactly which vertices have the first
index. Every remaining core graph has at most two vertices on
one side. Its sum is constant by the reductions in the proof
of Theorem~\ref{sameparameters}, since the core entries are
affine functions of the centered design entries. Moreover
$D_\sigma-(k_\sigma/n)J=\sigma(H^\circ+J/n)/2$. All proper
subgraphs of $K_{3,3}$ give constant sums. The difference in
$t_D(K_{3,3})$ is therefore exactly
\[
                  -\frac{\sigma N^5}{2^9 n^6}\Delta .
\]

Hence the difference in $b_{33}$ is $-\sigma N^5\Delta/(36\cdot2^9)$.
Theorem~\ref{sameparameters} gives a main term
$-\sigma(16/9) N^5\Delta/(2k_\sigma)^9$ and an error
$O(\Delta/N^5+N^{-6})$. Since $2k_\sigma=N+O(1)$, the assertion follows.
\end{proof}

\begin{proof}[Proof of Theorem~\ref{binary}]
For $\sigma=-1$ the main difference in Proposition~\ref{signed}
is positive unless $H$ is a permutation of $H_0$. By
Lemma~\ref{rigid} the error divided by that difference is
$O(N^{-1})$. Theorem~\ref{main} excludes every nondesign.
The opposite sign gives the assertion within the complementary
designs. In the equality case the first row and column are
preserved, so the core matrices differ only by independent
permutations of their rows and columns.
\end{proof}

\begin{corollary}\label{latinbinary}
Let $N=2^d$, $n=N-1$ and $d$ be sufficiently large. A Latin rectangle of order $n$ with $N/2-1$ rows has the fewest extensions by one more row if and only if its columns and symbols can be indexed by the nonzero vectors of $\mathbb F_2^d$ so that symbol $y$ occurs in column $x$ precisely when $x\cdot y=0$. The number of distinct labeled matrices of used positions which attain this minimum is
\[
 \frac{(n!)^2}{\prod_{i=0}^{d-1}(2^d-2^i)}.
\]
\end{corollary}
\begin{proof}
Use the correspondence of Corollary~\ref{latin} and Theorem~\ref{binary}. A pair of permutations $f,g$ preserving the allowed positions satisfies $f(x)\cdot g(y)=x\cdot y$. Extend both by zero. Since $g$ is onto, pairing with $g(y)$ for every $y$ gives $f(x+x')=f(x)+f(x')$. Thus $f$ is invertible and linear, and $g$ is its inverse transpose. Conversely all such pairs work. Counting the ordered bases gives the denominator by orbit and stabilizer. The count concerns position matrices, so no ordering of their decompositions into matchings enters the formula.
\end{proof}

\subsection{Distance from the minimum and the next values}
Write $\pi_1<\pi_2<\cdots$ for the distinct permanents in $\Lambda_{N-1}^{N/2}$. For a matrix $D$ of these parameters let $h(D)$ be the least number of entries in which it differs from $A_d$ after independent row and column permutations.

\begin{theorem}\label{newgap}
There are absolute constants $c,C>0$ such that for all sufficiently large $N=2^d$ and every $D\in\Lambda_{N-1}^{N/2}$,
\[
       \frac{\per D}{\pi_1}-1\ \ge\ c\,\frac{h(D)}{N^6}.
\]
For designs the reverse inequality holds with $C$ in place of $c$. For every fixed $j\ge2$,
\[
               \frac{\pi_j}{\pi_1}-1=\Theta_j(N^{-5}).
\]
In fact at least $cN$ distinct permanent values are attained by designs in the interval $[\pi_1,(1+CN^{-4})\pi_1]$.
\end{theorem}
\begin{proof}
For $D=D_{-1}(H)$ we have $h(D)=N^2\rho(H)$. For $\rho(H)>0$, Lemma~\ref{rigid} makes the error in Proposition~\ref{signed} at most $O(1/N)$ times the leading difference. This gives both comparisons. For a nondesign Theorem~\ref{main} gives a relative gap of at least a constant times $N^{-4}$, which suffices since $h(D)\le N^2$. A design other than the minimum has $h(D)\ge N$ by the last part of Lemma~\ref{rigid}. This proves the lower bound on all subsequent gaps from $\pi_1$.

For the upper bounds we use simultaneous switches of closed quadruples, as in Orrick~\cite{Orrick}. Let $L$ be a two-dimensional subspace of $\mathbb F_2^d$, let $Q=\mathbb F_2^d/L$ and fix a nonzero linear functional $\gamma$ on $L$. Take $S$ to be any $s$ elements of a nonzero coset of a hyperplane in $Q$. In each row indexed by $x$ with $x+L\in S$ negate the entries in columns $y$ satisfying
\[
                 z\cdot y=\gamma(z)\quad(z\in L).
\]
Write $H_s$ for the new matrix. It is normalized and orthogonal up to scale. Indeed, for a changed and an unchanged row the difference of the row indices lies outside $L$, so the original row product sums to zero on the indicated coset of $L^\perp$. Rows changed together retain their inner product.

We calculate $\Delta$ exactly. For fixed row indices $i,j$ the triple average $T_{ijl}$ vanishes unless $l\in i+j+L$, by summation on the cosets of $L^\perp$. For these four indices $l$ the parity of the number of changed rows among $i,j,l$ is constant. If it is even the four values are $1,0,0,0$. If it is odd, then, with $l=i+j+z$, the four values are
\[
                  [z=0]-\tfrac12(-1)^{\gamma(z)}\qquad(z\in L).
\]
The sum of their cubes is $1/4$. Put $p=4s/N$. The classes of $i,j,i+j$ are pairwise independent and cannot all belong to $S$. Exactly one belongs with probability $3p-6p^2$. Thus
\[
 \Delta(H_s)=\tfrac34(3p-6p^2)=\frac{9s}{N}\left(1-\frac{8s}{N}\right).
\]
Proposition~\ref{signed} gives, uniformly for $0\le s\le N/32$,
\[
 \frac{\per D_{-1}(H_s)}{\pi_1}
   =1+\frac{16s}{N^5}\left(1-\frac{8s}{N}\right)
       +O\left(\frac{s+1}{N^6}\right).
\]
For fixed $j$ the choices $s=0,\ldots,j-1$ give distinct values for large $N$. More generally the derivative of $s(1-8s/N)$ is at least $1/2$ on this interval. The error is uniformly bounded by $C_0/N^5$ for an absolute $C_0$. Taking $s$ in steps of a fixed integer greater than $C_0+1$ gives at least a constant times $N$ strictly increasing values. This proves all the assertions.
\end{proof}

\subsection{Projective spaces over a fixed finite field}\label{pg:sec}
Write $[a]_q=(q^a-1)/(q-1)$. Let $P_d$ denote the point--hyperplane
incidence matrix of $\mathrm{PG}(d,q)$ as in the introduction. Put
\[
 n=[d+1]_q,\quad k=[d]_q,\quad \lambda=[d-1]_q,\quad
 t=[d-2]_q,\quad B=\lambda-t=q^{d-2},\quad K=n-k=q^d.
\]
Thus $P_d\in\Lambda_n^k$ and $J-P_d\in\Lambda_n^K$. Throughout this
subsection $q$ is a fixed prime power and $d\ge3$.

\begin{theorem}\label{pg:main}
For all sufficiently large $d$ in terms of $q$, the minimum
in $\Lambda_n^K$ is attained only by matrices equivalent to $J-P_d$. Among
symmetric $(n,k,\lambda)$ designs the unique maximum is attained
by $P_d$, up to equivalence.

Write $\nu_1<\nu_2<\cdots$ for the distinct permanents in
$\Lambda_n^K$. Write $\omega_1>\omega_2>\cdots$ for the distinct permanents among
designs with the parameters of $P_d$. For each fixed $j\ge2$,
\[
 \nu_j/\nu_1-1=\Theta_{q,j}(n^{-5}),\qquad
 1-\omega_j/\omega_1=\Theta_{q,j}(n^{-5}).
\]
At least $c_q n$ distinct values in $[\nu_1,(1+C_q n^{-4})\nu_1]$
are attained by complements of designs, for some $c_q,C_q>0$.
\end{theorem}
For $q=2$ this recovers the extremal assertions of Theorem~\ref{binary}
with the dimension there equal to $d+1$. The distance estimate of
Theorem~\ref{newgap} uses the additional structure of the binary case.

\medskip
\noindent\textbf{Triple intersections.}
Let $D$ be a symmetric design of these parameters, with rows $u_i$
regarded as functions on the blocks. Products of rows in this
subsection are pointwise. For distinct points $i,j,l$ let
$x_{ijl}$ be the number of common blocks and put
\[
 a_{ijl}=\frac{x_{ijl}-t}{B},\qquad
 \mathcal D(D)=\sum_{i,j,l\ {\rm distinct}} a_{ijl}^2(1-a_{ijl}),
\]
where the sum is ordered. Every $a_{ijl}\le1$. With $\mathbf1$ the
constant row, we claim that for $i\ne j$
\begin{align}
 q u_i u_j+\mathbf1
 &=u_i+u_j+\sum_{l\ne i,j}a_{ijl}u_l,\label{pg:prod}\\
 \sum_{l\ne i,j}a_{ijl}&=\sum_{l\ne i,j}a_{ijl}^2=q-1.\label{pg:mom}
\end{align}
Indeed the $u_l$ form a basis over $\mathbb R$ since their Gram matrix
is $(k-\lambda)I+\lambda J$. Expand the left side of \eqref{pg:prod}
in this basis. Summing the coordinates gives coefficient sum
$(q\lambda+n)/k=q+1$. Taking inner products with the rows gives
coefficient $1$ at $i,j$, and
$(q x_{ijl}+k-(q+1)\lambda)/(k-\lambda)=a_{ijl}$ elsewhere.
This proves the first moment identity. Taking the inner product with
$u_i u_j$ gives $(q+1)\lambda=2\lambda+t(q-1)+B\sum_l a_{ijl}^2$,
which proves the second.

In the projective design $a_{ijl}$ is one for a collinear triple
and zero otherwise. Since all moments of order at most two agree,
expanding $36 b_{33}(D)=\sum_{i,j,l\ {\rm distinct}}x_{ijl}(x_{ijl}-1)(x_{ijl}-2)$ gives
\begin{equation}\label{pg:diff}
 36\bigl(b_{33}(P_d)-b_{33}(D)\bigr)
 =B^3\mathcal D(D)
 =36\bigl(b_{33}(J-D)-b_{33}(J-P_d)\bigr).
\end{equation}
The last sign follows since the complementary triple intersection is
$n-3k+3\lambda-x_{ijl}$.

\begin{lemma}\label{pg:gap}
If $D$ is inequivalent to $P_d$, then $\mathcal D(D)\ge n/(2q)$.
\end{lemma}
\begin{proof}
The line $L_{ij}$ is the intersection of the blocks containing $i,j$.
Its other points are precisely those with $a_{ijl}=1$.
A pair of distinct points on a line determines the same line,
since it lies in all its $\lambda$ defining blocks and in no others.
By \eqref{pg:mom} each line has at most $q+1$ points. Call a pair
full if its line has $q+1$ points. For such a pair all remaining
coefficients vanish and
\[
                q u_i u_j+\mathbf1=\sum_{z\in L_{ij}}u_z .
\]
Conversely, integral coefficients in \eqref{pg:prod} force fullness,
since $a^2-a\ge0$ for integers $a$, with equality only at zero and one.
If all pairs are full, the Dembowski--Wagner characterization
\cite{DembowskiWagner,KantorDW} applies since
$(n-\lambda)/(k-\lambda)=q+1$. The plane case is excluded by
$\lambda>1$, and the resulting point--hyperplane design is $P_d$.

Call a point bad if it belongs to a nonfull pair, and let $b$ be
the number of bad points. We show that $b>0$ implies $b\ge n/q$.
Suppose $0<b<n/q$ and take a nonfull pair $i,j$. Every good point
lies on a full line through $i$. Such lines having at least one
other bad point contain at most $(q-1)(b-1)$ good points in all,
which is less than $n-b$. Thus some full line $L$ through $i$ has
all its other points good. Choose two of them, $a,c$. We have
$j\notin L$ and $a\notin L_{cj}$, since otherwise $L=L_{cj}$.
By multiplying the full line identity for $a,c$ by $q u_j$ and
using the identities for $c,j$ and for $z,j$ with $z\in L\setminus\{i\}$, we obtain
\begin{align*}
 q u_i u_j+\mathbf1
 &=q^2 u_a u_c u_j+q u_j-\sum_{z\in L\setminus\{i\}}q u_z u_j+\mathbf1\\
 &=\sum_{w\in L_{cj}}\ \sum_{h\in L_{aw}}u_h
   -q u_a+q u_j-\sum_{z\in L\setminus\{i\}}\ \sum_{h\in L_{zj}}u_h .
\end{align*}
All pairs used are full because they include a good point. The
constant terms cancel since $-(q+1)+q+1=0$. This integral expansion
contradicts nonfullness of $i,j$.

For a bad $i$ let $r_i$ count its nonfull partners. Fix one such
partner $j$. If $i,l$ is full then $a_{ijl}=0$, since by symmetry
a nonzero coefficient would put $j$ on $L_{il}$ and make $i,j$
full. Round each $a_{ijl}$ to the nearer of zero and one, denoting
the result by $e_l$. The vector
\[
             \sum_{l\ne i,j}(a_{ijl}-e_l)u_l
\]
is integral by \eqref{pg:prod}, and is nonzero by independence of
the rows and nonfullness. At most $r_i$ terms occur. A coordinate
of absolute value at least one and Cauchy--Schwarz give
\[
  1\le r_i\sum_{l\ne i,j}(a_{ijl}-e_l)^2
    \le 2r_i\sum_{l\ne i,j}a_{ijl}^2(1-a_{ijl}).
\]
The last inequality follows by separating $a\le1/2$ from
$1/2\le a\le1$. Summing first over the $r_i$ partners and then over
bad $i$ gives $\mathcal D(D)\ge b/2\ge n/(2q)$.
\end{proof}

\begin{proof}[Proof of Theorem~\ref{pg:main}]
By Theorem~\ref{sameparameters} and \eqref{pg:diff},
\begin{align}
 \frac{\per(J-D)}{\per(J-P_d)}-1
 &=\frac{16B^3}{9K^9}\mathcal D(D)\bigl(1+O_q(n^{-1})\bigr)
                   +O_q(n^{-6}),\label{pg:asym}\\
 1-\frac{\per D}{\per P_d}
 &=\frac{16B^3}{9k^9}\mathcal D(D)\bigl(1+O_q(n^{-1})\bigr)
                   +O_q(n^{-6}).\nonumber
\end{align}
Both leading coefficients have order $n^{-6}$, and
Lemma~\ref{pg:gap} makes the leading differences at least a positive
constant times $n^{-5}$ for every inequivalent design.
Theorem~\ref{main} excludes nondesigns at line sum $K$ with relative
gap at least a positive constant times $n^{-4}$. This proves both
extremal assertions and the lower bound on the subsequent gaps.

\smallskip
\noindent\emph{A switch on a plane.}
Represent points by one-dimensional subspaces of
$V=\mathbb F_q^{d+1}$ and hyperplanes by nonzero linear forms
modulo scaling. In a three-dimensional vector subspace $U$ choose
two distinct projective lines. For each hyperplane which cuts the
plane of $U$ in one of these lines replace that intersection by the
other line. Leave all points outside $U$ unchanged. One may do this
simultaneously on vector subspaces with pairwise zero intersection.

Here is a counting convention that verifies the construction.
Choose a uniform linear form on $V$, including zero, which by
convention contains every point. If an incidence event for specified
points has probability $p$, its block count is
$(q^{d+1}p-1)/(q-1)$. Restrictions to subspaces in direct sum are
independent and uniform. On one plane the switch simply permutes
two equally frequent kernels of nonzero restrictions. Thus all
single and pair counts are unchanged, including pairs in different
planes and pairs with an unmodified point outside a plane. Each
column size is unchanged as well.

Write $u=q^2+q+1$. For one switched plane the resulting design $D_1$
satisfies
\begin{equation}\label{pg:one}
             \mathcal D(D_1)=\frac{18(q-1)^2}{q}(n-u).
\end{equation}
Only triples with one point $i$ in the plane and two outside can
contribute. Indeed counts within the plane are preserved, and two
points in it and one outside have joint probability $q^{-3}$.
Two outside points with independent images in $V/U$ also give
probability $q^{-3}$ together with $i$.

Otherwise fix the first outside point $y$ and a representative for
it. The second has a unique representative $y+w$ with $0\ne w\in U$.
Put $p=\langle w\rangle$. Let $S_i$ consist of the $q+1$ lines whose
kernels before the switch give incidence with $i$ after it, and let
$m_p$ count the lines of $S_i$ through $p$. The restriction to $U$
must be zero or have one of these $m_p$ kernels, and the form must
vanish on $y$. The joint probability is $(1+(q-1)m_p)/q^4$.
Hence $a_{i,y,y+w}=(m_p-1)/q$.

For an unchanged pencil this gives only zeros and ones. For each
of the $2q$ changed pencils, one line through $i$ is replaced by a
line missing $i$. The nonzero coefficients as $p$ varies are
$(q-1)/q$ at $i$, $-1/q$ at $q-1$ points of the removed line and
$1/q$ at $q$ points of the new line. The sum of $a^2(1-a)$ is
$3(q-1)/q^2$. There are $q-1$ choices of $w$ per $p$, $n-u$
choices of $y$ and three positions for $i$ in the ordered triple.
Multiplication proves \eqref{pg:one}.

\smallskip
\noindent\emph{Several planes.}
A maximal family of pairwise disjoint projective planes has at
least $n/u^2$ members. Indeed a uniform random plane meets their
union, and for a family of size $s$ the expected number of common
points with that union is $su^2/n$. Switch the planes of such a
family in order, writing $D_s$ for the result after $s$ switches,
with $D_0=P_d$. Uniformly over the choices,
\[
 \mathcal D(D_{s+1})-\mathcal D(D_s)
       =\frac{18(q-1)^2}{q}(n-u)+O_q(s).
\]
To see this, compare the increment for the new plane $U$ with its
increment in isolation. Only triples meeting both $U$ and a
previously switched plane $W$ can change the comparison. For fixed
$U,W$ there are $O_q(1)$ choices of two such points. A third point
in $U+W$ has $O_q(1)$ choices. Outside that space, an unmodified
point is independent of the restrictions to $U,W$. The same holds
for a point on a third switched plane $Z$ if
$Z\cap(U+W)=\{0\}$. In these cases all four triple counts equal $t$.
There are only $O_q(1)$ exceptional planes $Z$, since each contains
a different projective point of $U+W$. Each summand is bounded in
terms of $q$. This proves the increment estimate.

For some sufficiently small constant $\alpha_q>0$, every increment
through $\lfloor\alpha_q n\rfloor$ lies between $c n$ and $C n$
with $c,C>0$ depending only on $q$. In \eqref{pg:asym} the resulting
leading terms increase by at least $c' n^{-5}$ per step. The errors
are $O_q((s+1)n^{-6})$ at step $s$. For a fixed $j$ the first $j$
choices, including $s=0$, therefore give distinct values within
relative distance $O_{q,j}(n^{-5})$ of the minimum. Over the whole
range the errors are at most $C' n^{-5}$. Taking steps of any fixed
integer greater than $2C'/c'$ gives at least a constant times $n$
distinct values within relative distance $O_q(n^{-4})$. The second formula in
\eqref{pg:asym} gives the same argument for $\omega_j$, with
the order reversed.
\end{proof}

\subsection{The range of the permanents of designs}
We now estimate the least permanent outside the set of designs.
Sheng \cite[Part IV, Sections~1 and~4]{Sheng} gives the
leading bounds for this difference and the same interchange
of two rows, in a wider range of line sums. We include the
positive density calculation to give the error terms and to
compare this difference with the range \emph{within} the
designs.

\begin{theorem}\label{separation}
Suppose that $\e n\le h\le(1-\e)n$, that $\Lambda_n^h$ contains
a design, and that $n$ is sufficiently large in terms of $\e$.
Let $\mathcal S$ be the set of all such designs and $D\in\mathcal S$.
Put $\mu=h(n-h)/(n-1)$. Then
\begin{align*}
 \max_{D'\in\mathcal S}\left|\frac{\per D'}{\per D}-1\right|
     &=O_\e(n^{-4}),\\
 (1-O_\e(n^{-1/2}))\frac{\mu}{h^4}
 \ \le\ \min_{M\in\Lambda_n^h\setminus\mathcal S}
   \left(\frac{\per M}{\per D}-1\right)
     &\le (2+O_\e(n^{-1/2}))\frac{\mu}{h^4}.
\end{align*}
Thus the second quantity has order $n^{-3}$. For the parameters
of $P_d$ and $J-P_d$ with $q$ fixed, the first has order $n^{-4}$.
\end{theorem}
\begin{proof}
The proof of Theorem~\ref{sameparameters} gives
$|b_{33}(D')-b_{33}(D)|=O(n^5)$, whence the first estimate.
Take any two rows of $D$. They differ in $\mu$ positions of
each kind. Interchange a $2$ by $2$ identity submatrix in these
rows with the other permutation matrix, obtaining $M$. The inner
product between the two rows is unchanged. The two selected columns
differ on $2(\mu-1)$ other rows. On each such row one inner
product increases by one and one decreases by one. Counting both
orders in \eqref{sdef} gives
\[
         s(M)=8(\mu-1),\qquad
         \frac{\per M}{\per D}-1
            =\frac{2(\mu-1)}{h^4}+O_\e(n^{-7/2})
\]
by Theorem~\ref{variance}(a). In particular $M$ is not a design.

Now choose $M$ of least permanent outside $\mathcal S$.
Theorem~\ref{main} and the upper bound just obtained give
$s(M)=O_\e(n)$. By Lemma~\ref{gap},
$s(M)\ge4\mu-O_\e(\sqrt n)$. Applying Theorem~\ref{variance}(a)
once more gives the lower bound since $\mu$ has order $n$.
Finally the $\lfloor\alpha_q n\rfloor$ switches in the proof of
Theorem~\ref{pg:main} give a design with $\mathcal D$ of order
$n^2$. By \eqref{pg:asym} the two end examples differ by a
relative amount of order $n^{-4}$ on either side of complementation.
At least one of them differs from any prescribed $D$ by at least
half the absolute difference.
\end{proof}

\begin{corollary}\label{pg:latin}
Let $q=p^f$ be a fixed prime power, with $p$ prime, and use the
notation of Section~\ref{pg:sec}. For sufficiently large $d$, the
least number of extensions by one row of a Latin rectangle of
order $n$ with $k$ rows is attained precisely when the symbols
can be identified with the points of $\mathrm{PG}(d,q)$ and
the columns with its hyperplanes, each column containing exactly
the points on the corresponding hyperplane. The number of
distinct labeled matrices recording the sets of used symbols
in the columns at the minimum is
\[
          \frac{(n!)^2(q-1)}
          {f\prod_{i=0}^{d}(q^{d+1}-q^i)} .
\]
\end{corollary}
\begin{proof}
Apply Corollary~\ref{latin} and Theorem~\ref{pg:main}.
A permutation of the points preserving hyperplanes determines
the permutation of the hyperplanes uniquely. It preserves lines,
since they are intersections of hyperplanes. The group of such
permutations is the projective semilinear group.

We recall the argument for the last assertion. The images of a
projective frame form a frame, since its independence conditions
are expressed by hyperplanes. Compose with a projectivity so as
to fix the coordinate points and the point with all coordinates
one. Indeed representatives of the first $d+1$ images form a
basis, which can be scaled so that their sum represents the last
image. In the affine chart with first coordinate one, the origin
and all coordinate directions are now fixed. Lines parallel to
each axis remain parallel to that axis. Hence the map has the
form $(x_i)\mapsto(\sigma_i(x_i))$ with each $\sigma_i$ fixing
zero and one. In each coordinate plane the line $y=x$ is fixed,
so all functions are the same, say $\sigma$. The lines $y=ax$
and $y=x+b$ give respectively $\sigma(ax)=\sigma(a)\sigma(x)$
and $\sigma(x+b)=\sigma(x)+\sigma(b)$. Thus $\sigma$ is a field
automorphism. The affine action determines the points at infinity
by directions. Conversely each such semilinear map preserves
incidence. There are $f$ field automorphisms, and two invertible
linear maps give the same projectivity exactly when they differ
by a nonzero scalar. Counting ordered bases and applying orbit
and stabilizer proves the formula.
\end{proof}

\section{The girth of the zero pattern}\label{g:intro}
We now use $k$ for the number of zeros, so that the line sum is $n-k$. The questions of Ryser and Minc \cite{Ryser,Minc,Survey,CW} take a different form in this notation. Br\`egman's bound \cite{Bregman} for the maximum is $((n-k)!)^{n/(n-k)}$, with equality possible precisely when $n-k$ divides $n$.

For $A\in\Lambda_n^k$ we write $\overline A=J-A$, where $J$ is the all-one matrix of order $n$. Thus $\overline A$ has $k$ zeros in each row and column. We regard $A$ also as a $k$-regular bipartite graph. Its rows are the black vertices and its columns are the white vertices. If $k$ is fixed and $n$ is large, there are no symmetric designs in $\Lambda_n^k$ for $k\ge2$. The least permanents for two zeros in each line were found by Henderson \cite{Henderson}. For three or more zeros we obtain necessary conditions on the shortest cycles of extremal patterns. We denote by $c_g(A)$ the number of cycles of length $g$ in $A$.
\begin{theorem}\label{g:girth}
Let $k\ge3$, let $g\ge4$ be even and let
\[
 n\ \ge\ \frac{20k(k-1)^{g/2+2}}{g} .
\]
Let $A,A'\in\Lambda_n^k$ have girth at least $g$. If $c_g(A')<c_g(A)$, then $\per\overline{A'}<\per\overline A$.
\end{theorem}
\begin{corollary}\label{g:fixedk}
Let $k\ge3$.

\textup{(a)} Let $n\ge k^{10k^4}$. If $\overline A$ has the least permanent in $\Lambda_n^{n-k}$, then $A$ has the largest girth among the $k$-regular bipartite graphs with $n$ vertices in each part, and it has the fewest shortest cycles among the graphs of this girth.

\textup{(b)} For all $n\ge k$, if $\overline A$ has the least permanent in $\Lambda_n^{n-k}$, then the girth of $A$ is larger than $\log_{k-1}(n/20)-1$.

\textup{(c)} Let $n\ge5k(k-1)^4$. If $\overline A$ has the greatest permanent in $\Lambda_n^{n-k}$, then $A$ has the largest number of quadrilaterals among the $k$-regular bipartite graphs with $n$ vertices in each part.

\textup{(d)} Let $n\ge4k(k-1)^5$. The least permanent in $\Lambda_n^{n-k}$ is not attained at a translation matrix of an abelian group. The greatest permanent is attained at such a matrix if and only if $k$ divides $n$.
\end{corollary}
Here a translation matrix of an abelian group $H$ of order $n$ has the entries $[y-x\in S]$ for $x,y\in H$ and a fixed set $S\subseteq H$. For cyclic groups these are the circulants. Minc asked whether the extreme values of the permanent on $\Lambda_n^k$ are attained at circulants \cite[Problems~11 and~12]{Survey}. Part~(d) gives the answer for the line sums $n-k$ in the stated range. For further comparisons with circulants see \cite{Lavi}. Part~(c) with an unspecified bound on $n$ is contained in the work of Wanless \cite{W}. He showed that for large $n$ the zero patterns of greatest permanent are direct sums of bounded matrices, fewer than $k$ of which differ from $J_k$, and he conjectured their exact form. In particular, whenever the quadrilateral maximizer is unique up to independent row and column permutations, (c) identifies the permanent maximizer in the indicated range. For $k=3$ the minimum comparison with translation matrices and the maximum are treated for every order $n\ge4$ in Section~\ref{c:intro}.

The permanent of $\overline A$ is also the number of ways to extend a Latin rectangle with $k$ rows, whose columns contain the symbols described by $A$, by a further row. So the results describe the Latin rectangles with a given number of rows and large order which have the fewest and the most extensions.

Part~(a) shows that the location of the least permanent contains the problem of finding the largest girth of a regular bipartite graph of given order. On the other hand the value itself is described very precisely by the infinite regular tree. For $x>4(k-1)$ put
\begin{equation}\label{g:Fk}
 F_k(x)=\frac{(k-1)^{k-1}}{(u-1)(k-u)^{k-2}},\qquad
 u=\frac{2}{1+\sqrt{1-4(k-1)/x}},
\end{equation}
and
\[
 I(n,k)=\int_{4(k-1)}^\infty e^{-x}F_k(x)^n\,dx .
\]
\begin{theorem}\label{g:value}
Let $k\ge3$. There are constants $C_k$ and $n_k$ such that for $n\ge n_k$ the least permanent $m(n,n-k)$ in $\Lambda_n^{n-k}$ satisfies
\[
 I(n,k)\ <\ m(n,n-k)\ <\ I(n,k)\bigl(1+n^{C_k-\log_{k-1}n}\bigr).
\]
\end{theorem}
By Laplace's method $I(n,k)=n!\,e^{-k}\bigl(1-\frac{k(k-1)}{2n}+O(n^{-2})\bigr)$ for fixed $k$. Section~\ref{g:small} gives an explicit comparison at order ten.

The graphs of girth $2m$ with the least possible number of vertices are of special interest. A generalized $m$-gon of order $(q,q)$ is a bipartite graph in which every vertex has degree $q+1$, of diameter $m$ and girth $2m$. It has
\[
 n=1+q+\dots+q^{m-1}
\]
vertices in each part. By the theorem of Feit and Higman \cite{FH} the values of $m\ge3$ which are possible for $q\ge2$ are $3,4,6$. For $m=3$ these are the projective planes. For $m=4,6$ they are the generalized quadrangles and hexagons of order $(q,q)$, and there are examples for every prime power $q$ \cite{VM}.
\begin{theorem}\label{g:polygon}
There is $q_0$ such that the following holds for $q\ge q_0$ and $m\in\{4,6\}$. If there is a generalized $m$-gon of order $(q,q)$ and $n=1+q+\dots+q^{m-1}$, then every matrix of least permanent in $\Lambda_n^{n-q-1}$ is the complement of a generalized $m$-gon of order $(q,q)$.
\end{theorem}
The same is true for $m=3$. In this case the complements are symmetric designs with $q^2$ ones in each line, and the statement is a case of Ryser's conjecture. It is proved in Corollary~\ref{cases}(b).

We describe the method. The permanent of $\overline A$ is the integral of $e^{-x}P_A(x)$ over the positive half line, where $P_A$ is a matching polynomial with roots in $[0,4(k-1))$. For larger $x$ the logarithmic derivative of $P_A$ is a generating function for closed walks in the trees of simple paths of Godsil \cite{Godsil}, one for each row. Each of these is a subtree of the $k$-regular tree. Hence we have to count the closed walks in the regular tree which leave the tree of simple paths. They do so at the nodes at which a walk in $A$ meets itself for the first time. If $k$ is fixed and $n$ is large, the shortest cycles give the main term. This proves Theorem~\ref{g:girth}. In the case of Theorem~\ref{g:polygon} the degrees grow with $n$, and the number of zeros in each line is $n^{1/(m-1)}$ up to terms of smaller order. Then we also need a convexity argument for the next larger cycles.

Section~\ref{g:tree} contains the basic identities. Theorems~\ref{g:girth} and~\ref{g:value} and Corollary~\ref{g:fixedk} are proved in Section~\ref{g:short}, and Theorem~\ref{g:polygon} in Section~\ref{g:polysec}. Section~\ref{g:small} shows why a restriction on the order is needed.

\section{The matching polynomial and the regular tree}\label{g:tree}
In this section $k\ge3$, $q=k-1$ and $A\in\Lambda_n^k$. Let $m_i(A)$ be the number of matchings with $i$ edges in the graph $A$, and let
\[
 P_A(x)=\sum_{i=0}^n(-1)^im_i(A)x^{n-i} .
\]
Inclusion-exclusion gives
\begin{equation}\label{g:int}
 \per\overline A=\int_0^\infty e^{-x}P_A(x)\,dx .
\end{equation}

A walk in a graph is nonbacktracking if no edge is followed immediately by the same edge in the other direction. For a row $v$ the nonbacktracking walks in $A$ which start at $v$ are the nodes of a rooted tree. The root is the trivial walk, and the children of a walk are its extensions by one step. This is the $k$-regular tree, which we denote by $\T$. The simple paths starting at $v$ are the nodes of a subtree $T_A(v)$ with the same root, the path tree of Godsil \cite{Godsil}. A walk of length $j$ in $A$ is a node of level $j$. We give a closed walk of length $2l$ in one of these trees the weight $x^{-l}$, and all sums of weights below converge for the values of $x$ considered.

\begin{lemma}\label{g:basic}
The roots of $P_A$ are real and lie in $[0,4q)$. For $x>4q$ the sum of the weights of the closed walks from the root in the trees $T_A(v)$, over all rows $v$, is $xP_A'(x)/P_A(x)$.
\end{lemma}
\begin{proof}
For a graph $K$ let $\mu_K(t)=\sum_i(-1)^im_i(K)t^{|V(K)|-2i}$. Heilmann and Lieb \cite{HL} proved that the zeros of $\mu_K$ are real and less than $2\sqrt{\Delta-1}$ in absolute value if $\Delta\ge2$ is the maximum degree of $K$. Since $\mu_A(t)=P_A(t^2)$, this proves the first assertion. Godsil \cite{Godsil} proved that the ratio $t\mu_{A-v}(t)/\mu_A(t)$ does not change if $A$ is replaced by $T_A(v)$ and $v$ by the root. The matching polynomial of a tree is its characteristic polynomial. Hence this ratio is the generating function of the closed walks from the root in $T_A(v)$, with weight $t^{-2l}$ for the length $2l$. Finally, the sum of $t\mu_{A-v}(t)$ over the rows $v$ counts every matching with $i$ edges $n-i$ times, so that it equals $xP_A'(x)$ for $x=t^2$.
\end{proof}

For $x>4q$ let $u=u(x)$ be the smaller root of $u=1+qu^2/x$, as in \eqref{g:Fk}. We have $1<u<2$ and $u=(1-qu/x)^{-1}$. Thus $u$ is the total weight of the closed walks from the root in a tree in which each node has $q$ children. We put
\begin{equation}\label{g:param}
 z=u-1,\qquad \omega=\frac{u^2}x=\frac zq,\qquad R=\Bigl(1-\frac{ku}x\Bigr)^{-1}.
\end{equation}
Then $R$ is the total weight of the closed walks from the root in $\T$, and
\begin{equation}\label{g:xz}
 x=\frac{q(1+z)^2}{z},\qquad \frac1x\le\omega\le\frac4x,\qquad 1\le R\le4 .
\end{equation}
Indeed $ku/x=(k/q)\,z/(1+z)\le\frac34$. As $x$ increases from $4q$ to infinity, $z$ decreases from one to zero.

\begin{lemma}\label{g:weights}
Let $N$ be a set of $t\ge1$ nodes of $\T$ different from the root, none of which is an ancestor of another. Let $E$ be the number of edges of the smallest subtree $\tau$ which contains the root and $N$. The closed walks from the root which visit all nodes in $N$ have a total weight $W(N)\le t!\,R\,\omega^E$, with equality for $t=1$. This weight depends only on the isomorphism class of the rooted tree $\tau$.
\end{lemma}
\begin{proof}
Give each step the weight $x^{-1/2}$. Consider the walks which start at a node $y$ and stop at their first visit to a given neighbor of $y$. Before the last step they stay in the other $q$ branches at $y$. Their total weight is $ux^{-1/2}=\omega^{1/2}$. Hence the walks from $y$ to a node at distance $j$ which stop at the first visit have total weight $\omega^{j/2}$.

Fix an order of $N$, and consider the closed walks from the root which visit the nodes of $N$ in this order, with other visits allowed in between. We decompose such a walk at the first visit to the first node, the next visit to the second node, and so on, and at the next visit to the root after the last of these. The total weight is $\omega^{L/2}R$, where $L$ is the length of the shortest walk of this kind. This walk uses each edge of $\tau$ at least twice, and hence $L\ge2E$. For $t=1$ we have $L=2E$. This proves the bound. The last assertion holds since the automorphisms of $\T$ which fix the root act transitively on the subtrees of a given isomorphism class.
\end{proof}

We call a node of $\T$ a \emph{gate} of $A$ at $v$ if it does not belong to $T_A(v)$ but its parent does. Thus a gate of level $j$ is a nonbacktracking walk $(v_0,\dots,v_j)$ in $A$ with $v_0=v$ such that $v_0,\dots,v_{j-1}$ are distinct and $v_j=v_i$ for some $i<j$. The number $j-i$ is even and at least four, and $v_i,\dots,v_{j-1}$ are the vertices of a cycle in $A$. No gate is an ancestor of another gate at the same row. A closed walk from the root in $\T$ leaves $T_A(v)$ if and only if it visits a gate. By Lemma~\ref{g:basic} the function
\begin{equation}\label{g:defect}
 D_A(x)=nR-\frac{xP_A'(x)}{P_A(x)}\qquad(x>4q)
\end{equation}
is the sum, over all rows $v$, of the weights of the closed walks from the root in $\T$ which visit at least one gate at $v$. In a sum over pairs of gates only pairs based at the same row are counted. The inequalities are summed over the rows. For every collection $\mathcal S$ of gates,
\begin{equation}\label{g:bonf}
 \sum_{p\in\mathcal S}W(p)-\sum_{\{p,p'\}\subseteq\mathcal S}W(p,p')\ \le\ D_A\ \le\ \sum_{p}W(p),
\end{equation}
where the last sum is over all gates. Let $N_j=N_j(A)$ be the number of gates of level $j$ at all rows. A gate $p$ of level $j$ has weight $W(p)=R\omega^j$.

\begin{lemma}\label{g:gates}
Suppose that $A$ has girth at least $g$, where $g\ge4$ is even. Then $N_j=0$ for $j<g$ and
\[
 N_g=g\,c_g(A),\qquad N_{g+1}=(k-2)g\,c_g(A),\qquad
 N_j\le\Bigl(\Bigl\lfloor\frac{j-g}2\Bigr\rfloor+1\Bigr)nkq^{j-g/2}\quad(j\ge g).
\]
Consequently
\[
 \sum_{j\ge g}N_j\omega^j\le\frac{nkq^{g/2}\omega^g}{(1-z)^2},\qquad
 \sum_{j\ge g+2}N_j\omega^j\le\frac{2nkq^{g/2}\omega^gz^2}{(1-z)^2}.
\]
\end{lemma}
\begin{proof}
A gate of level $g$ is a cycle of length $g$ with a direction and a first vertex which is a row. In a gate $(v_0,\dots,v_{g+1})$ of level $g+1$ the vertices $v_1,\dots,v_g$ form a cycle of length $g$, and $v_0$ is a neighbor of $v_1$ different from $v_2$ and $v_g$. Such a neighbor does not lie on the cycle, since a chord would give a shorter cycle. This proves the two equations.

Let $j\ge g$ and let $(v_0,\dots,v_j)$ be a gate with $v_j=v_i$. Then $j-i$ is even and at least $g$, so that there are at most $\lfloor(j-g)/2\rfloor+1$ choices for $i$. There are at most $nkq^{j-g/2}$ nonbacktracking walks $(v_0,\dots,v_{j-g/2+1})$. For given $i$ the remaining part of the gate is a path of length $g/2-1$ from $v_{j-g/2+1}$ to $v_i$. It is unique since two such paths would give a cycle of length less than $g$. The last two bounds follow by summation, with $q\omega=z$ and with $\lfloor i/2\rfloor+1\le i+1$ and $\lfloor i/2\rfloor+2\le2(i+1)$ for $i\ge0$.
\end{proof}

\begin{lemma}\label{g:product}
Let $F_k$ be as in \eqref{g:Fk}. For $x>4q$ we have $F_k(x)\ge x-4q$ and
\[
 P_A(x)=F_k(x)^n\exp\Bigl(\int_x^\infty D_A(y)\,\frac{dy}y\Bigr).
\]
\end{lemma}
\begin{proof}
We have $\log F_k=q\log q-\log z-(q-1)\log(q-z)$. By \eqref{g:xz},
\[
 \frac{dx}x=\frac{z-1}{z(1+z)}\,dz,\qquad R=\frac{q(1+z)}{q-z},\qquad
 d\log F_k=\frac{q(z-1)}{z(q-z)}\,dz=R\,\frac{dx}x .
\]
Hence the logarithmic derivative of $P_A/F_k^n$ is $-D_A(x)/x$. Both $P_A(x)/x^n$ and $F_k(x)/x$ tend to one for $x\to\infty$, and $D_A(x)=O(x^{-4})$. This proves the formula. The number of closed walks of length $2l$ from the root in $\T$ is at most $(4q)^l$, since the adjacency operator of $\T$ has norm $2\sqrt q$ \cite{Kesten}. Thus $R\le x/(x-4q)$, and $\log F_k(x)-\log(x-4q)$ is nonincreasing with limit zero.
\end{proof}

In Sections~\ref{g:short} and~\ref{g:polysec} we compare two permanents by means of the following lemma.
\begin{lemma}\label{g:compare}
Let $A,A'\in\Lambda_n^k$ with $n\ge120q$, and let $a,b>0$. Suppose that
\[
 D_A(x)-D_{A'}(x)\ge ab\,x^{-b}\qquad(x\ge n/2)
\]
and that
\begin{equation}\label{g:cond}
 \bigl(\log2-\tfrac12\bigr)n\ >\ (b+1)\log(n+1)+1+\tfrac{30}{29}k-\log a .
\end{equation}
Then $\per\overline{A'}<\per\overline A$.
\end{lemma}
\begin{proof}
By Lemma~\ref{g:product} we have $\log P_A(x)-\log P_{A'}(x)\ge ax^{-b}$ for $x\ge n/2$. Hence $P_A-P_{A'}\ge ax^{-b}P_{A'}>0$ there. The polynomial $P_{A'}$ increases on $[n,n+1]$. The contribution of this interval to the difference of the integrals \eqref{g:int} is therefore at least $a(n+1)^{-b}e^{-n-1}P_{A'}(n)$. The roots $\lambda_i$ of $P_{A'}$ have the sum $m_1(A')=kn$ and satisfy $\lambda_i/n\le\frac1{30}$. Since $-\log(1-y)\le\frac{30}{29}y$ for $0\le y\le\frac1{30}$, we obtain $P_{A'}(n)\ge n^ne^{-30k/29}$.

On $[0,n/2]$ the absolute values of $P_A$ and $P_{A'}$ are at most $\max(x,4q)^n$, by Lemma~\ref{g:basic}. The function $e^{-x}x^n$ increases up to $x=n$, and $4q\le n/30<e^{-1/2}n/2$. Hence $e^{-x}\max(x,4q)^n\le e^{-n/2}(n/2)^n$ on this interval, and its contribution is at least $-n\,e^{-n/2}(n/2)^n$. By \eqref{g:cond} this is outweighed by the contribution of $[n,n+1]$.
\end{proof}

\section{The shortest cycles}\label{g:short}
We prove Theorem~\ref{g:girth} and its consequences. Let $k,g,n,A,A'$ be as in this theorem and let $x\ge n/2$. The quotient $q^{g/2}/g$ does not decrease if $g\ge4$ increases by two. Hence $n\ge5kq^4\ge120q$, and
\[
 \frac z{(1+z)^2}=\frac qx\le\frac2{5kq^3}\le\frac1{60}.
\]
Since $z/(1+z)^2$ increases on $(0,1)$ and exceeds $\frac1{60}$ at $z=\frac1{57}$, we obtain
\begin{equation}\label{g:small3}
 z<\tfrac1{57},\qquad n\omega=\frac{n(1+z)^2}x<2.08 .
\end{equation}

\begin{lemma}\label{g:pairs}
Let $\mathcal S$ be the set of all gates of $A$ of levels $g$ and $g+1$. Then
\[
 \sum_{\{p,p'\}\subseteq\mathcal S}W(p,p')\le\rho\sum_{p\in\mathcal S}W(p),\qquad
 \rho=\frac{3q\omega^{g/2}}{1-z}.
\]
\end{lemma}
\begin{proof}
Let $p=(v_0,\dots,v_j)$ and $p'$ be different gates at the row $v_0$ of levels $j\le j'$, where $j,j'\in\{g,g+1\}$. Suppose that $p$ and $p'$ have exactly the first $a$ steps in common, and put $b=j'-g/2+1-a$. The last $g/2-1$ steps of $p'$ are determined by its vertex at level $j'-g/2+1$ and by its last vertex. The latter is the first vertex of $p'$ if $j'=g$ and the second if $j'=g+1$.

We claim that $b\ge1$. Otherwise $p$ and $p'$ have the same vertex at level $j'-g/2+1$, and they have the same first and second vertices. If $j=j'$, then $p=p'$. If $j=g$ and $j'=g+1$, then the continuation of $p$ by the step from $v_g=v_0$ to $v_1$ also has the given last vertex. By uniqueness $p'$ passes through $v_0$ at level $g$. This is impossible, since the first $g+1$ vertices of $p'$ are distinct.

Thus for given $p$, $j'$ and $a$ the number of possible $p'$ is at most $q^b$. When $a=0$ the first step must differ from that of $p$, leaving $k-1=q$ choices. By Lemma~\ref{g:weights}, $W(p,p')\le2R\omega^{j+j'-a}=2W(p)\,\omega^{g/2-1+b}$. For given $p$ and $j'$ the sum of $W(p,p')$ over all $p'$ is therefore at most
\[
 2W(p)\,\omega^{g/2-1}\sum_{b\ge1}(q\omega)^b=\frac{2q\omega^{g/2}}{1-z}\,W(p) .
\]
We assign a pair to its member of smaller level. A pair with equal levels is counted twice. For $j=g$ the possible values $j'=g,g+1$ contribute at most $\frac12\cdot2+2=3$ units of $q\omega^{g/2}W(p)/(1-z)$. For $j=g+1$ there is only $j'=g+1$, which contributes one unit.
\end{proof}

\begin{proof}[Proof of Theorem~\ref{g:girth}]
By \eqref{g:bonf}, Lemma~\ref{g:pairs} and Lemma~\ref{g:gates},
\[
 D_A(x)\ge(1-\rho)R\omega^gg\bigl(1+(k-2)\omega\bigr)c_g(A).
\]
For $A'$ we use the upper bound in \eqref{g:bonf} and the last bound of Lemma~\ref{g:gates}. Since $c_g(A)-c_g(A')\ge1$, $(k-2)\omega\le z$ and $g\,c_g(A)\le nkq^{g/2}$, we get
\begin{equation}\label{g:brace}
 D_A(x)-D_{A'}(x)\ge R\omega^g\Bigl(g-(1+z)\rho\,nkq^{g/2}-\frac{2nkq^{g/2}z^2}{(1-z)^2}\Bigr).
\end{equation}
By \eqref{g:small3}, $z=q\omega<2.08q/n$ and hence $nz^2<4.33q^2/n$. The first term subtracted in \eqref{g:brace} is
\[
 3\,\frac{1+z}{1-z}\,nkq\,z^{g/2}\ \le\ 3\cdot\frac{58}{56}\cdot\frac{4.33kq^3}n\,z^{g/2-2}
 \ \le\ \frac{2.7}{q}\,57^{\,2-g/2},
\]
and the second is at most
\[
 2\Bigl(\frac{57}{56}\Bigr)^2\frac{4.33kq^{g/2+2}}n\ \le\ 0.45g .
\]
For $g=4$ the sum of the two is at most $1.35+1.8<3.2$, and for $g\ge6$ it is at most $0.03+0.45g$. Hence the bracket in \eqref{g:brace} is at least $g/5$. By \eqref{g:xz} we obtain $D_A(x)-D_{A'}(x)\ge(g/5)x^{-g}$ for all $x\ge n/2$.

We apply Lemma~\ref{g:compare} with $a=\frac15$ and $b=g$. The left side minus the right side of \eqref{g:cond} increases with $n$ once it is positive, since $\log(n+1)>n/(n+1)$. So it is enough to verify \eqref{g:cond} for the real number $n=20kq^{g/2+2}/g$. For $k=3$ and $g=4,6,8$ we have $n=240,320,480$. The left sides are larger than $46,61,92$ and the right sides are less than $34,47,62$. For $k=3$ and $g\ge8$, an increase of $g$ by two multiplies the left side by $2g/(g+2)\ge\frac85$. The right side is multiplied by at most
\[
 \frac{g+3}{g+1}\Bigl(1+\frac{\log2}{\log(n+1)}\Bigr)\le\frac{11}9\cdot\frac98<\frac85 .
\]
Finally, if $k$ increases by one, then $n$ is multiplied by a factor $f>1+\frac1k$. The right side increases by at most $(g+1)\log f+\frac{30}{29}$. This is less than $f-1$ times the right side, since the latter is larger than $(g+1)\log(n+1)+\frac{30}{29}k$. Hence \eqref{g:cond} holds in all cases, and the theorem follows.
\end{proof}

To apply the theorem we need graphs with fewer short cycles.
\begin{lemma}\label{g:switch}
Let $A\in\Lambda_n^k$ have girth $g$, and let $n\ge2q^g$. Then there is $A'\in\Lambda_n^k$ of girth at least $g$ with $c_g(A')<c_g(A)$.
\end{lemma}
\begin{proof}
Let $ab$ be an edge of a cycle of length $g$, where $a$ is a row. The number of columns at distance at most $g-1$ from $a$ is at most
\[
 k(1+q^2+\dots+q^{g-2})=\frac{q^g-1}{q-1},
\]
and the same bound holds for the rows at distance at most $g-1$ from $b$. There are $nk\ge2kq^g$ edges. Hence there is an edge $cd$, with a row $c$, such that $a$ and $d$ have distance at least $g+1$, and so have $b$ and $c$. Replace $ab,cd$ by $ad,cb$. A cycle of the new graph which contains exactly one of the new edges has length at least $g+2$. Suppose that a cycle contains both. If we delete $ad$ and $cb$ from it, two paths in $A$ remain. Either they join $d$ to $c$ and $b$ to $a$, or they join $d$ to $b$ and $c$ to $a$. In the first case each has length at least $g-1$, since it does not use the edges $cd,ab$ and closes to a cycle with one of them. In the second case each has length at least $g$. Thus there are no new cycles of length at most $g$, and at least one old cycle of length $g$ has disappeared.
\end{proof}

\begin{proof}[Proof of Corollary~\ref{g:fixedk}]
(a) Let $g^*$ be the largest girth of a $k$-regular bipartite graph with $n$ vertices in each part. We check that the hypothesis of Theorem~\ref{g:girth} holds for every even $g$ with $4\le g\le g^*$. In a graph of girth $g^*$ there are $kq^{g^*/2-2}$ vertices at distance $g^*/2-1$ from a given one, and they belong to the same part. Hence $q^{g/2-1}\le q^{g^*/2-1}\le n$ and
\[
 \frac{20kq^{g/2+2}}g\le\frac{20kq^3}g\,n .
\]
This is at most $n$ if $g\ge20kq^3$. For $g\le20kq^3$ the left side is at most its value for $g=20kq^3$, which is $q^{10kq^3-1}<k^{10k^4}\le n$. Now let $A'$ have girth $g^*$ and the least number of cycles of length $g^*$. If $A$ has smaller girth $g$, then $c_g(A')=0<c_g(A)$. If $A$ has girth $g^*$ and more cycles of this length than $A'$, the hypothesis on $c_{g^*}$ is satisfied. In both cases $\per\overline{A'}<\per\overline A$.

(b) Let $g$ be the girth of $A$ and suppose that $n\ge20q^{g+1}$. Then $n\ge2q^g$, and $n\ge20kq^{g/2+2}/g$ since $k/g\le q\le q^{g/2-1}$. Lemma~\ref{g:switch} and Theorem~\ref{g:girth} give a matrix in $\Lambda_n^{n-k}$ with smaller permanent. Hence $n<20q^{g+1}$ if $\overline A$ has the least permanent.

(c) Every bipartite graph has girth at least four. Hence Theorem~\ref{g:girth} with $g=4$ applies to any two matrices in $\Lambda_n^k$.

(d) Let $A$ be a translation matrix defined by $S$ with $|S|=k$. For distinct $a,b,c\in S$ the rows $0,a-b,c-b$ and the columns $a,\,a-b+c,\,c$ form the hexagon
\[
 0,\ a,\ a-b,\ a-b+c,\ c-b,\ c,\ 0 .
\]
So the girth $g$ of $A$ is four or six. The bound on $n$ implies $n\ge2q^6$ and the hypothesis of Theorem~\ref{g:girth} in both cases. By Lemma~\ref{g:switch} the least permanent is not attained at $\overline A$.

For the greatest permanent let $p_{ij}$ be the number of common neighbors of the rows $i,j$. For every row $i$ we have $\sum_{j\ne i}p_{ij}=kq$. Hence
\[
 4c_4(A)=\sum_{i\ne j}p_{ij}(p_{ij}-1)\le nkq^2,
\]
with equality exactly if all $p_{ij}$ with $i\neq j$ are $0$ or $k$, that is if all components of $A$ are complete. If $k$ divides $n$, then the direct sum of blocks $J_k$ is a circulant up to permutations, and it has the most quadrilaterals. By (c) it attains the greatest permanent.

Let $k$ not divide $n$. Suppose that the component of the row $i$ is not complete, and that there are exactly $t-1$ rows different from $i$ with the same neighbors as $i$. Then $t<k$, and the sum of the numbers $p_{ij}$ over the remaining $j$ is $k(k-t)\ge k$. For these $j$ we have $p_{ij}(k-p_{ij})\ge p_{ij}$. Therefore
\[
 \sum_{j\ne i}p_{ij}(p_{ij}-1)=kq^2-\sum_{j\ne i}p_{ij}(k-p_{ij})\le kq^2-k .
\]
If $A$ has no complete component, then $4c_4(A)\le nk(q^2-1)$. On the other hand there are graphs in which all but fewer than $2k$ rows belong to complete components, so that the maximum of $4c_4$ is at least $(n-2k)kq^2$. This is larger since $n>2kq^2$. Hence a graph with the largest number of quadrilaterals has a complete component. If it were a translation matrix, all components would be isomorphic and $k$ would divide $n$. The assertion now follows from (c).
\end{proof}

\begin{proof}[Proof of Theorem~\ref{g:value}]
Let $k$ be fixed. All constants in this proof depend only on $k$. Let $A\in\Lambda_n^k$. By Lemma~\ref{g:product}, $P_A\ge F_k^n$ on $(4q,\infty)$. The graph $A$ has a cycle of length $g$ with $q^{g/2-1}\le n$. Hence there is a gate of level $g$ and $D_A(x)\ge R\omega^g\ge x^{-g}$, so that $P_A(x)\ge F_k(x)^n(1+x^{-g}/g)$. Since $F_k(n)\ge n-4q$ we obtain for large $n$
\[
 \int_{4q}^\infty e^{-x}\bigl(P_A-F_k^n\bigr)\,dx\ \ge\ \frac{e^{-n-1}(n-4q)^n}{g(n+1)^{g}}\ >\ (4q)^{n+1}\ \ge\ \int_0^{4q}e^{-x}|P_A|\,dx .
\]
Indeed $g\le2\log_qn+2$. This proves $\per\overline A>I(n,k)$.

For the upper bound we apply Lemma~\ref{g:switch} repeatedly. We obtain $A\in\Lambda_n^k$ whose girth $g$ satisfies $2q^g>n$. For large $n$ and $y\ge n/2$ we have $z(y)\le\frac12$. Lemma~\ref{g:gates} and \eqref{g:xz} give
\[
 D_A(y)\ \le\ \frac{R\,nkq^{g/2}\omega^g}{(1-z)^2}\ \le\ 16\,nk\Bigl(\frac{4\sqrt q}y\Bigr)^g .
\]
Hence for $x\ge n/2$
\[
 \int_x^\infty D_A(y)\,\frac{dy}y\ \le\ 16\,nk\Bigl(\frac{8\sqrt q}n\Bigr)^g\ \le\ n^{C-\log_qn},
\]
because $g>\log_q(n/2)$. By Lemma~\ref{g:product}, $P_A(x)\le F_k(x)^n(1+2n^{C-\log_qn})$ for $x\ge n/2$. On $[0,n/2]$ we have $e^{-x}|P_A(x)|\le e^{-n/2}(n/2)^n$ as in Lemma~\ref{g:compare}. This is exponentially small compared to $I(n,k)\ge e^{-n-1}(n-4q)^n$. Hence $\per\overline A<I(n,k)(1+n^{C_k-\log_qn})$ for a suitable $C_k$ and all large $n$.
\end{proof}

\section{Generalized quadrangles and hexagons}\label{g:polysec}
In this section we prove Theorem~\ref{g:polygon}. Let $m\in\{4,6\}$, let $k=q+1$ and $n=1+q+\dots+q^{m-1}$. We fix the incidence graph $A_0$ of a generalized $m$-gon of order $(q,q)$, and let $A\in\Lambda_n^k$ be another graph which is not of this kind. A $k$-regular bipartite graph of girth at least $2m$ has at least $n$ vertices in each part. If it has exactly $n$, then it has diameter $m$ and it is a generalized $m$-gon. Hence the girth of $A$ is at most $2m-2$. We let $q$ be sufficiently large, and $C$ denotes absolute constants. For $x\ge n/2$ we have $n\omega\le3$ and $z=q\omega\le Cq^{2-m}\le\frac12$.

We first count closed paths. For an integer $l$ let $N^\circ_{l}(A)$ be the number of gates $(v_0,\dots,v_l)$ of level $l$ with $v_l=v_0$ which start at a row, and let $N^{\circ\prime}_{l}(A)$ be the corresponding number for the walks which start at a column. Each cycle of even length $l$ contributes $l$ to both numbers, so that they are equal.
\begin{lemma}\label{g:polycount}
Let $A$ have girth $2m-2$ and let $c=c_{2m-2}(A)$. Then
\[
 N^\circ_{2m}(A)\ \ge\ nkq^m-8(m-1)kc ,\qquad N^\circ_{2m}(A_0)=nkq^m .
\]
\end{lemma}
\begin{proof}
Let $y$ be a row, and let $c(y)$ be the number of cycles of length $2m-2$ through $y$. We use the same notation for columns. The sum of $c(y)$ over the vertices of one part is $(m-1)c$.

There is at most one path of length at most $m-2$ between two given vertices. Hence the number of vertices at distance $j\le m-2$ from $y$ is the same in $A$ and in $A_0$. It follows that the set $Z$ of vertices in the part specified by the parity of $m$ which cannot be reached from $y$ in fewer than $m$ steps has the same size in both graphs. In $A_0$ there are $kq^{m-1}$ paths of length $m$ from $y$, and each vertex at distance $m$ is the end of $k$ of them. Thus $|Z|=q^{m-1}$.

For $w\in Z$ let $a_w$ be the number of paths of length $m$ in $A$ from $y$ to $w$. A path of length $m$ from $y$ which does not end in $Z$ ends at distance $m-2$, and it forms a cycle of length $2m-2$ with the shortest path. Each cycle through $y$ arises from two such paths. Hence
\[
 \sum_{w\in Z}a_w=kq^{m-1}-2c(y),
\]
and by the Cauchy-Schwarz inequality
\[
 \sum_{w\in Z}a_w(a_w-1)\ \ge\ \frac{(kq^{m-1}-2c(y))^2}{q^{m-1}}-kq^{m-1}\ \ge\ kq^m-4kc(y).
\]
The left side counts ordered pairs of different length-$m$ paths from $y$ with the same end in $Z$. We go along the first path and return along the second. This gives a gate of level $2m$ which ends at its first vertex, unless the paths have a common vertex $b$ besides their ends.

In the latter case the parts of the two paths before $b$ form a closed walk through $y$ and $b$, and the parts after $b$ form a closed walk through $b$ and $w$. The sum of the lengths is $2m$. Each of the two closed walks either consists of two equal paths or contains a cycle, and then its length is at least $2m-2$. Since the paths are different and $2(2m-2)>2m$, exactly one of the closed walks contains a cycle. The other has length two. Hence the two paths have the same last step $bw$ or the same first step $yb$, and the rest is a cycle of length $2m-2$. In the first case the cycle contains $y$ and $b$ is the vertex opposite to $y$. This gives at most $2(k-2)c(y)$ ordered pairs. In the second case the cycle contains the neighbor $b$ of $y$, and there are at most $2c(b)$ ordered pairs for each $b$. We sum over all rows $y$ and obtain
\[
 N^\circ_{2m}(A)\ \ge\ nkq^m-4k(m-1)c-2(k-2)(m-1)c-2k(m-1)c ,
\]
which proves the first assertion. In $A_0$ we have $a_w=k$ for all $w\in Z$ and there are no cycles of length $2m-2$. This proves the second.
\end{proof}

\begin{lemma}\label{g:polypairs}
Let $A$ have girth $2h$ with $h\in\{3,5\}$. The sum of $W(p,p')$ over all pairs of gates of levels at most $2h+3$ is at most $CRnkq^{h+1}\omega^{3h}$ for $x\ge n/2$.
\end{lemma}
\begin{proof}
Let $p=(v_0,\dots,v_j)$ and $p'=(v'_0,\dots,v'_{j'})$ be two such gates with $v_j=v_i$ and $v'_{j'}=v'_{i'}$, which have exactly the first $a$ steps in common. Put $l=j-a$ and $l'=j'-a$. The subtree in Lemma~\ref{g:weights} has $E=a+l+l'$ edges. We claim that $E\ge3h$.

If $i>a$, then $l>j-i\ge2h$, and $E=l+j'\ge4h$ since every gate has level at least $2h$. The same holds if $i'>a$. Let $i,i'\le a$. Then $l+a-i=j-i\ge2h$ and $l'+a-i'\ge2h$. We also have
\begin{equation}\label{g:third}
 l+l'+|i-i'|\ge2h .
\end{equation}
To see this, start at $v_a$, follow $p$ to its end $v_i$, go along the common part of the two walks from $v_i$ to $v_{i'}$, and return along $p'$ to $v_a$. The first and the last edge of this closed walk are different. If $i\ne i'$, then it has no backtracking, since in each gate the vertices before the last one are distinct. If $i=i'$, we delete the longest common final part of $p$ and $p'$ from both. This part has fewer than $\min(l,l')$ steps, because otherwise $p=p'$ or one of the two walks would repeat the vertex $v_a$ before its end. In both cases there remains a closed walk of positive length without backtracking. It contains a cycle, and \eqref{g:third} follows. The sum of the three inequalities is $2E-2\min(i,i')\ge6h$. This proves the claim.

We now fix $a,i,j,i',j'$. The levels are at most $2h+3$, so that $i,i'\le3$. One of $l,l'$ is at least $h-1$. This is clear if $i>a$ or $i'>a$, and otherwise it follows from \eqref{g:third}. We may suppose that $l'\ge h-1$. As in Lemma~\ref{g:gates} there are at most $nkq^{j-h}$ possible $p$. For given $p$ the last $h-1$ steps of $p'$ are determined by the preceding ones, since their last vertex is one of the preceding vertices. Hence there are at most $q^{l'-h+1}$ possible $p'$, and at most $nkq^{E-2h+1}$ pairs. By Lemma~\ref{g:weights} each pair has weight at most $2R\omega^E$. Since $q\omega<1$ and $E\ge3h$, the sum over all pairs for fixed $a,i,j,i',j'$ is at most $2Rnkq^{h+1}\omega^{3h}$.
\end{proof}

\begin{proof}[Proof of Theorem~\ref{g:polygon}]
Let $x\ge n/2$. By Lemma~\ref{g:gates} with $g=2m$,
\begin{equation}\label{g:dzero}
 D_{A_0}(x)\ \le\ R\,N^\circ_{2m}(A_0)\,\omega^{2m}\bigl(1+(k-2)\omega\bigr)+8Rnkq^m\omega^{2m}z^2 .
\end{equation}
Indeed the gates of level $2m+1$ arise from those counted in $N^{\circ\prime}_{2m}(A_0)$ by adding a first step in one of $k-2$ ways. We use $n\le2q^{m-1}$ and $n\omega\le3$ to estimate orders of magnitude. In particular $D_{A_0}(x)\le CRnkq^m\omega^{2m}\le CRq^{4-2m}\omega^{2m-4}$.

Suppose first that the girth of $A$ is at most $2m-4$. Then there is a gate of level at most $2m-4$ and $D_A(x)\ge R\omega^{2m-4}$. For large $q$ we obtain $D_A(x)-D_{A_0}(x)\ge\frac12R\omega^{2m-2}$.

Suppose now that $A$ has girth $2m-2$, and let $c=c_{2m-2}(A)\ge1$. We apply \eqref{g:bonf} to the set $\mathcal S$ which consists of the gates of level $2m-2$, the gates counted in $N^\circ_{2m}(A)$, and the gates $(v_0,\dots,v_{2m+1})$ with $v_{2m+1}=v_1$. The number of the last is $(k-2)N^{\circ\prime}_{2m}(A)$. Indeed $v_0$ may be any neighbor of $v_1$ other than the two neighbors of $v_1$ on the cycle, because a chord of a cycle of length $2m$ would give two cycles whose lengths have the sum $2m+2<2(2m-2)$. By Lemmas~\ref{g:gates}, \ref{g:polycount} and~\ref{g:polypairs} with $h=m-1$,
\[
 D_A(x)\ge R\Bigl((2m-2)c\,\omega^{2m-2}+\bigl(nkq^m-8(m-1)kc\bigr)\omega^{2m}\bigl(1+(k-2)\omega\bigr)-Cnkq^m\omega^{3m-3}\Bigr).
\]
We subtract \eqref{g:dzero}. The difference $D_A(x)-D_{A_0}(x)$ is at least
\[
 R\omega^{2m-2}\Bigl((2m-2)c\bigl(1-8k\omega^2\bigr)-Cnkq^m\omega^{m-1}-8nkq^m\omega^2z^2\Bigr).
\]
Here $k\omega^2$ tends to zero, the second term is at most $Cq^{2m-(m-1)^2}\le Cq^{-1}$, and the third is at most $Cq^{6-2m}\le Cq^{-2}$. Hence $D_A(x)-D_{A_0}(x)\ge\frac12R\omega^{2m-2}$ for large $q$.

In both cases $D_A(x)-D_{A_0}(x)\ge\frac12x^{-(2m-2)}$ for $x\ge n/2$. Lemma~\ref{g:compare} applies with $b=2m-2$ and $ab=\frac12$, since $n\ge q^3$ while the right side of \eqref{g:cond} is $O(q)$. This shows that $\per\overline{A_0}<\per\overline A$.
\end{proof}

\section{An exception at order ten}\label{g:small}
The order condition in Theorem~\ref{g:girth} cannot simply
be dropped. Take two matrices in $\Lambda_{10}^3$ with the
following row supports. The columns are numbered from zero.
\[
\begin{array}{c|cccccccccc}
 A&012&034&056&135&147&268&279&389&469&578\\
 A'&012&034&056&135&178&247&269&389&468&579
\end{array}
\]
In either row of the display any two triples intersect in at
most one point. A hexagon corresponds to three triples which
meet pairwise but have empty common intersection. Thus the
girth in each case is six. The two comparisons are
\[
 \begin{array}{c|rr}
   &c_6&\text{permanent of the complement}\\ \hline
 A&18&126117\\
 A'&17&126118
 \end{array}
\]
For a direct count let $S_i$ be the $i$th triple, with
$i=1,\ldots,10$. Starting with $f(\varnothing)=1$, take
$f(U)=\sum_{j\in U\setminus S_{|U|}}f(U\setminus\{j\})$
for each nonempty set of columns. This counts the injections
of the first $|U|$ rows into $U$ avoiding the forbidden entries.
At the full set it gives the last column of the table.
Thus one fewer shortest cycle can correspond to one more
perfect matching in the complement.

\section{Circulants and maximum permanents}\label{c:intro}
Return to the convention that $k$ is the line sum. We keep the notation for bipartite complements from Section~\ref{g:intro}. Our aim is now to include every order in the two cubic problems. For brevity $J_n$ denotes the all-one matrix of order $n$.

Minc asked for the maximum of the permanent in $\Lambda_n^k$ when $k$ does not divide $n$ \cite[Problem~4]{Minc}. He also asked whether there is a matrix in $\Lambda_n^k$ whose permanent is smaller than that of every circulant in this class, and asked the corresponding question for the maximum \cite[Problems~11 and~12]{Survey}. We consider three ones and three zeros in each line. The maximum for three ones was found by Merriell \cite{Merriell}.

For a finite abelian group $H$ of order $n$ and $S\subseteq H$, the matrix with entries $[y-x\in S]$, $x,y\in H$, will be called a translation matrix. We denote the family of these matrices with $|S|=k$, allowing all such groups, by $\A_n^k$. Its cyclic subfamily is denoted by $\C_n^k$. Independent permutations of rows and columns play no role in the comparisons. Write $m(n,k)$ and $M(n,k)$ for the minimum and maximum of the permanent in $\Lambda_n^k$.

\begin{theorem}\label{c:minimum}
The following table gives all orders for which $m(n,k)$ is strictly smaller than the minimum over the indicated family.
\[
\begin{array}{ccll}
\toprule
k&\text{range}&\C_n^k&\A_n^k\\
\midrule
3&n\ge3&5,9,10,11,\ \ n\ge13&5,10,11,\ \ n\ge13\\
n-3&n\ge4&n\ge9&10,11,\ \ n\ge13\\
\bottomrule
\end{array}
\]
\end{theorem}

The last two columns differ only at orders $9$ and $12$. For instance, the minimum in $\Lambda_{12}^9$ is $17846856$. It is attained on $\Z_6\times\Z_2$, whereas the least permanent of a circulant is $17847113$.

Put $D_4=J_4-I_4$ and let $F_5$ have the following row supports, numbered from zero,
\[
 012,\quad 012,\quad 034,\quad 134,\quad 234.
\]
Equivalently $\overline{F_5}$ is a quadrilateral and a hexagon. Define $h$ to be $0,4,5$ as $n$ is $0,1,2$ modulo $3$, respectively. Put $E_n=J_3^{\oplus(n-h)/3}\oplus U_h$, where $U_0$ is empty, $U_4=D_4$ and $U_5=F_5$. We shall use the polynomials
\begin{align*}
 A&=x^3-9x^2+18x-6,\\
 B&=x^4-12x^3+42x^2-44x+9,\\
 C&=x^5-15x^4+75x^3-145x^2+96x-12.
\end{align*}
Let $H_0=1$, $H_4=B$, $H_5=C$ and put $\F_n=A^{(n-h)/3}H_h$. Define the linear functional $\mathcal I$ by $\mathcal I(x^i)=i!$.

\begin{theorem}\label{c:maximum}
For $n\ge10$,
\[
 M(n,n-3)=\per\overline{E_n}=\mathcal I(\F_n).
\]
Equality holds only for $\overline{E_n}$ up to permutations of rows and columns. For $n=4,5,\ldots,9$ the maxima in order are $1,4,36,148,1313,12108$.
\end{theorem}
\begin{corollary}\label{c:circmax}
For $n\ge7$, there exists a matrix in $\Lambda_n^{n-3}$ with larger permanent than every circulant in this class if and only if $n=7,9$ or $n\ge10$ and $3\nmid n$. An upper bound for the circulants is $M(n,n-3)-1$ in these cases and $M(n,n-3)$ otherwise. Both bounds are strictly less than $((n-3)!)^{n/(n-3)}$.
\end{corollary}
\begin{proof}
For $n\ge10$, a translation matrix has isomorphic connected components, and the same applies to its complement. For $h=4,5$ the graph $E_n$ has components of different orders. For $h=0$ take the subgroup of order three in $\Z_n$ as the three forbidden shifts. For $n=7,8,9$ the largest circulant values are $144,1313,12096$, respectively, by \cite[Table~1]{MW} or by the enumeration in Section~\ref{c:finite}. The strict bound follows from the equality case of Br\`egman's inequality \cite{Bregman}, since $n-3\nmid n$ for $n\ge7$.
\end{proof}

For a three-row Latin rectangle of order $n$ we take the columns, the symbols and the three rows to be labeled. The following count includes all such rectangles.

\begin{corollary}\label{c:latin}
Put $t=(n-h)/3$, with $h$ as above. For $n\ge10$ the greatest number of ways of adjoining a fourth row is $\mathcal I(\F_n)$. The number of three-row rectangles attaining this maximum is
\[
                        \frac{(n!)^2}{3^t t!}.
\]
\end{corollary}
\begin{proof}
Form the matrix of used column-symbol pairs. It belongs to $\Lambda_n^3$. Conversely each such matrix is the sum of three disjoint permutation matrices by Hall's theorem. The number of fourth rows is the permanent of its complement. Hence the first assertion follows from Theorem~\ref{c:maximum} and the matrices to be counted are precisely the row and column permutations of $E_n$.

For a block $U$ write $a(U)$ for the order of its group of part-preserving automorphisms and $b(U)$ for the number of ordered decompositions into three permutation matrices. We have
\[
\begin{array}{c|rrr}
 U&J_3&D_4&F_5\\\hline
 a(U)&36&24&24\\
 b(U)&12&24&24 .
\end{array}
\]
For the second and third entries of the first row take complements. The automorphisms of the perfect matching give $4!$, and those of the two circuits give $4\cdot6$. For the last row choose the first matching $M$. The number of choices for the second is $2^{c(M)}$, where $c(M)$ is the number of circuits left. In $D_4$ the three products of two transpositions leave two quadrilaterals and the six $4$-cycles leave one circuit. In $F_5$ the first two rows use two of the first three columns. The remaining column determines its row and the last two columns can be used in either order. Each of these twelve matchings leaves a single circuit. Indeed the remaining edges at the first two rows join them through the remaining one of the first three columns, and the last two columns join the other three rows in a path. For $J_3$ each of the six first matchings leaves a hexagon.

There are $(n!)^2/(36^t t!\,a(U_h))$ different matrices, since the $t$ equal components can be permuted. Each gives $12^t b(U_h)$ ordered rectangles, with $a(U_0)=b(U_0)=1$. Multiplication proves the formula.
\end{proof}

We now turn to large line sums. Write $d_j$ for the number of derangements of $j$ symbols. Merriell \cite{Merriell} conjectured that
\begin{equation}\label{c:merriell}
 M(mk+r,k)=(k!)^{m-r}\,d_{k+1}^{\,r}
\end{equation}
if $0\le r\le m<k-3$ or $0\le r\le k-3\le m$. See \cite[Conjecture~26]{CW}. The right side is the permanent of a direct sum of $m-r$ matrices $J_k$ and $r$ matrices $J_{k+1}-I$. We prove the conjecture for all large $k$ when the remainder $r$ is small. We put no upper bound on $m$. When $m<r$ the theorem reduces the determination of the maximum to blocks of two consecutive orders.

\begin{theorem}\label{c:large}
There is an absolute constant $k_0$ with the following property. Let $k\ge k_0$, $0\le r\le k^{1/8}$, $m\ge1$ and $n=mk+r$. Every matrix of greatest permanent in $\Lambda_n^k$ is up to permutations of rows and columns a direct sum of $m$ matrices $A_j\in\Lambda_{k+s_j}^k$ with $\per A_j=M(k+s_j,k)$, where $s_j\in\{\lfloor r/m\rfloor,\lceil r/m\rceil\}$ and $\sum_js_j=r$. In particular \eqref{c:merriell} holds for $m\ge r$, and
\[
 J_k^{\oplus(m-r)}\oplus(J_{k+1}-I)^{\oplus r}
\]
is then the only matrix of greatest permanent up to permutations of rows and columns.
\end{theorem}
If $r=2m$ or $r=3m$, each block has two or three zeros per line, respectively. In the former case the maximizing blocks were determined by McKay and Wanless \cite{MW}. For related results with a prescribed total number of zeros see Brualdi, Goldwasser and Michael \cite{BGM}. The latter case follows from Theorem~\ref{c:maximum}. By Hall's theorem $M(n,k)$ is also the greatest number of ways of adjoining a further row to a Latin rectangle with $n-k$ rows and order $n$.

Some restriction on $r$ is necessary in \eqref{c:merriell}. Wanless \cite{W03} proved that $M(mk+r,k)\ge(k!)^m\,r!$ for $0\le r<k$. If $r=k-3$, then by Stirling's formula the logarithm of the quotient of this bound and the right side of \eqref{c:merriell} is $\frac12\log(2\pi k)-4+o(1)$. Hence \eqref{c:merriell} is false for $r=k-3$, $m\ge k-3$ and all large $k$. This comparison first succeeds for $k=462$, as one sees by the integer comparison $(k!)^{k-3}(k-3)!>d_{k+1}^{\,k-3}$ using $d_0=1$, $d_j=jd_{j-1}+(-1)^j$ for $1\le j\le463$. A conflict between the conjecture and the results of \cite{W03} was noted in \cite{CW}.

\begin{corollary}\label{c:largecirc}
Let $k,m,r$ and $n$ be as in Theorem~\ref{c:large}. If $m$ does not divide $r$, then there is a matrix in $\Lambda_n^k$ with larger permanent than every translation matrix in this class. If $r=0$ or $r=m$, then the greatest permanent is attained by a circulant.
\end{corollary}
\begin{proof}
The connected components of a translation matrix are isomorphic. The matrices $A_j$ in Theorem~\ref{c:large} are connected since their orders are less than $2k$. If $m$ does not divide $r$, they do not all have the same order. For $r=0$ take the subgroup of order $k$ in $\Z_n$ as the set of shifts. For $r=m$ take the subgroup of order $k+1$ without its zero element.
\end{proof}
The theorem also gives the maximum for all regular graphs, bipartite or not.
\begin{corollary}\label{c:allgraphs}
Let $k_0$ be as in Theorem~\ref{c:large}. Let $k\ge k_0$, $0\le2r\le k^{1/8}$, $m\ge1$ and $n=mk+r$. A simple $k$-regular graph with $2n$ vertices has at most $M(n,k)$ perfect matchings. Equality holds precisely for the bipartite graphs whose biadjacency matrices are given in Theorem~\ref{c:large}. In particular for $m\ge r$ equality holds only for the disjoint union of $m-r$ graphs $K_{k,k}$ and $r$ graphs which arise from $K_{k+1,k+1}$ by deleting a perfect matching.
\end{corollary}
\begin{proof}
Let $T$ be the adjacency matrix of the graph. The ordered pairs of perfect matchings correspond to the permutations counted by $\per T$ all of whose cycles have even length. For this argument see Alon and Friedland \cite{AF}. A common edge gives a transposition, and the two orientations of a longer cycle of the union correspond to the two orders of its matchings. So the square of the number of perfect matchings is at most $\per T$. Since $T\in\Lambda_{2n}^k$ and $2n=2mk+2r$, Theorem~\ref{c:large} gives $\per T\le M(2n,k)=M(n,k)^2$. Here the numbers $s_j$ for $2m$ and $2r$ are those for $m$ and $r$, each taken twice. This proves the first assertion.

Suppose there is equality. The bipartite graph of $T$ is the
bipartite double cover of the given graph. By Theorem~\ref{c:large}
every component has between $k$ and $k+r$ vertices in each part.
A connected component $H$ of the given graph which is not bipartite
has connected double cover, since inserting an odd closed walk
changes the parity of a walk between any two vertices. Hence $H$
has $h\le k+r$ vertices. Two adjacent vertices have a common
neighbor since $2k>h$. Delete a triangle. The remaining graph has
minimum degree at least $k-3>(h-3)/2$, so its adjacency matrix has
positive permanent by Hall's theorem. Indeed a set of at most half
the rows has at least half the columns as neighbors, and any larger
set meets every column. Restoring the triangle as a directed cycle
gives a permutation with an odd cycle. Equality implies that the graph has a perfect matching. On all
other components use this matching as a product of transpositions. This makes
the first inequality strict, a contradiction. Conversely each
bipartite extremizer has exactly $M(n,k)$ perfect matchings.
\end{proof}
The proof of Theorem~\ref{c:large} is given in Section~\ref{c:maxproof}.
It is independent of the calculations for three zeros.

The small orders in these questions have been studied in detail. See Cheon and Wanless \cite[Table~1]{CW} for the minima through order eleven, and McKay and Wanless \cite[Table~1]{MW} for the maxima with three zeros through order fifteen. McKay and Wanless also proved the divisible case $n=3t$ for $t\ge5$. Wanless \cite{W} determined the eventual form of the maximizing cubic zero pattern. Lavi \cite{Lavi} reports the result for $n\ge69$, as well as minimum comparisons for cubic matrices through order fourteen, for their complements through order eighteen, and for sufficiently large orders. The interval between the two order bounds is $16\le n\le68$. The proof of Theorem~\ref{c:maximum} below works for every $n\ge16$. In particular, it treats the two nonzero residue classes without a bound on the size of a component.

For three ones and all sufficiently large $n$, the strict inequality in Theorem~\ref{c:minimum} also follows from known results. The graph of a translation matrix in $\A_n^3$ is vertex-transitive and contains a hexagon. By a theorem of Csikv\'ari \cite{Csikvari} the permanent is then at least $(4/3+c)^n$, where $c$ is a positive constant. On the other hand Wanless \cite{W06} proved that $m(n,3)^{1/n}$ tends to $4/3$. For a fixed number $k$ of zeros in each line and $n$ large in terms of $k$, the corresponding questions are treated in Corollary~\ref{g:fixedk}.

There are two different reasons for strictness in Theorem~\ref{c:minimum}. For three ones we compare the mean permanent with the geometric mean of the absolute values of a family of determinants. For three zeros we compare the numbers of ways of extending simple paths. The same path calculation, used in the other direction, gives the maximum.

\section{Three ones in each line}\label{c:sparse}
We first give the determinant calculation for the small orders. It is related to the formulas for circulants in \cite{Anwar,CR}. Translating the columns, take the shifts to be $0,s,t$. Each component is indexed by a coset of $\langle s,t\rangle$. Write $h$ for the order of $s$ in this section, $r$ for the order of $t$ modulo $\langle s\rangle$, and $rt=-js$, where $0\le j<h$. Put
\[
 d=hr,\qquad L=\langle(h,0),(j,r)\rangle\subseteq\Z^2.
\]
The component group is $\Z^2/L$. It is cyclic if and only if $\gcd(h,j,r)=1$, by the elementary divisor theorem. Conversely every such group of order $d\mid n$ occurs by taking its direct product with a group of order $n/d$. In the cyclic case we use the subgroup of order $d$ in $\Z_n$. We always take $h\ge2$ and exclude $j=0,h-1$ when $r=1$, exactly the degeneracies among the shifts.

\begin{lemma}\label{c:coef}
Put $c_{00}=1$. For $(a,b)\in L$ with $a,b\ge0$ and $0<a+b\le d$, put
\[
 (a+b)c_{ab}=-d\!\!\!\sum_{\substack{(v,w)\in L,\ 0\le v\le a,\ 0\le w\le b\\v+w<a+b}}\!\!\!
 \binom{a+b-v-w}{a-v}c_{vw}.
\]
The permanent of the translation matrix of order $n$ is
$\bigl(\sum |c_{ab}|\bigr)^{n/d}$, where the sum includes $c_{00}$.
\end{lemma}
\begin{proof}
On one component let $P_s,P_t$ be the shift matrices. The $c_{ab}$ are the coefficients of $D=\det(I-XP_s-YP_t)$. Indeed, the formal expansion of $\log D$ in traces gives
\[
 \log D=-d\sum_{\substack{(a,b)\in L,\ a,b\ge0\\a+b>0}}
 \frac{1}{a+b}\binom{a+b}{a}X^aY^b.
\]
A translation has trace zero unless it is the identity. Apply $X\partial_X+Y\partial_Y$ and multiply by $D$ to obtain the recurrence.

For completeness, regard a term of the determinant as a permutation of $\Z^2/L$. Its nontrivial cycles follow east and north edges of the grid on the torus $\mathbb R^2/L$. They are disjoint simple curves with nonzero displacement. Each displacement is primitive in $L$, since cutting along the curve gives an annulus and a transverse return curve of intersection number one. The intersection number of two disjoint curves is zero. Their primitive displacements therefore agree up to sign, and the directions of the steps fix the sign. For total displacement $(a,b)\ne(0,0)$, the number of cycles is consequently the greatest common divisor of its two coordinates in a basis of $L$. Each cycle contributes one minus sign after the signs of its entries are included. Hence all terms contributing to $c_{ab}$ have the same sign. This proves the formula on a component, and the product over the cosets proves the assertion.
\end{proof}

\begin{lemma}\label{c:geom}
Every $T\in\A_n^3$ satisfies $\per T>(69/50)^n$.
\end{lemma}
\begin{proof}
Use the determinant of the preceding proof on the whole group. For $|X|=|Y|=1$ its absolute value is at most $\per T$. The commuting shifts are diagonal in the character basis. Each eigenvalue of $I-XP_s-YP_t$ is $1-\alpha X-\beta Y$ with $|\alpha|=|\beta|=1$. Averaging the logarithm of the absolute value over the two circles and integrating first in $Y$ gives
\[
 \frac{\log\per T}{n}\ \ge\
 \int_{-1/3}^{1/3}\log(2\cos\pi u)\,du
 =\frac1\pi\sum_{l\ge1}\frac{\sin(l\pi/3)}{l^2}.
\]
Here the circle mean of $\log|z-Y|$ is $\log\max(1,|z|)$. The displayed series follows by integrating the real part of the series for $\log(1+\rho e^{2\pi i u})$ and letting $\rho$ increase to one. Every consecutive block starting at $6i+1$ and ending at $6i+6$ has positive sum. Keeping the first ten blocks, using $\sqrt3>433/250$ and $\pi<22/7$, gives a lower bound greater than $3228/10000$. The first nine terms of the alternating series for $\log(1+19/50)$ give an upper bound less than $3221/10000$.
\end{proof}

\begin{lemma}\label{c:avg}
For $31\le n\le67$ the mean permanent over $\Lambda_n^3$ is strictly smaller than $\min_{T\in\A_n^3}\per T$. For $68\le n\le135$ it is strictly smaller than $(69/50)^n$.
\end{lemma}
\begin{proof}
Let $T(a,b,c)$ count completions of a matrix having $a,b,c$ labeled columns still requiring one, two and three entries, respectively. The number of remaining rows is $(a+2b+3c)/3$. With $T(0,0,0)=1$, filling the next row gives
\[
 T(a,b,c)=\sum_{i+j+k=3}\binom ai\binom bj\binom ck
 T(a-i+j,b-j+k,c-k).
\]
Only feasible triples occur. Thus $t_n=T(0,0,n)$ is the number of matrices.

To sum their permanents, mark one perfect matching and remove it. The remaining matrix has line sum two. Conversely, for each such matrix we must count the permutations avoiding it. Let $V_n(z)$ be the sum, over all labeled matrices of line sum two, of the generating polynomials for their matchings, by size. Put $V_0=1$, $V_1=0$. The component containing the first row is an even cycle. Hence
\begin{align*}
 V_n(z)&=\sum_{l=2}^n\binom{n-1}{l-1}\binom nl
 \frac{l!(l-1)!}{2}\,V_{n-l}(z)\\[-2pt]
 &\hspace{31mm}\cdot\sum_{i=0}^l\frac{2l}{2l-i}\binom{2l-i}{i}z^i .
\end{align*}
The first factor chooses the labels. There are $l!(l-1)!/2$ undirected alternating cycles on the chosen sets. The last coefficient counts the choices of $i$ nonconsecutive edges around a cycle of length $2l$, by separating the cases in which a fixed edge is used or avoided. Inclusion-exclusion now gives the mean
\[
 \mu_n=\frac{\sum_{i=0}^n(-1)^i(n-i)!\,[z^i]V_n(z)}{t_n}.
\]
For example $t_5=2040$ and the sum in the numerator is $25920$.

For clarity we give the integer comparisons. Let $b_n$ be the least value in Lemma~\ref{c:coef} for $2\le h\le n$, $hr\mid n$, $0\le j<h$ with the exclusions above, for $n\le67$. For $n\ge68$ take $b_n=(69/50)^n$. In each half of the table the last column is $1+\lfloor 10^4\mu_i/b_i\rfloor$ at an index $i$ of largest ratio in the interval.
\[
\begin{array}{crr@{\qquad}crr}
\toprule
n&i&\text{bound}&n&i&\text{bound}\\
\midrule
31\text{--}39&31&9760&68\text{--}79&68&9927\\
40\text{--}49&40&8046&80\text{--}99&80&7119\\
50\text{--}59&50&6364&100\text{--}119&100&3996\\
60\text{--}67&60&4856&120\text{--}135&120&2199\\
\bottomrule
\end{array}
\]
These entries follow by forming $V_n$ in increasing order of $n$ and $T$ in increasing order of $a+2b+3c$. For each $d=hr$ form the coefficients of Lemma~\ref{c:coef} in the order $b=0,r,\ldots,d$, $a\equiv jb/r\pmod h$ increasing from its least nonnegative residue to $d-b$. All comparisons are obtained by cross multiplication.
\end{proof}

For $31\le n\le135$ the first assertion of Theorem~\ref{c:minimum} in these orders follows from Lemmas~\ref{c:geom} and~\ref{c:avg}. Every $n\ge68$ has the form $68q+l$ with $68\le l\le135$, $q\ge0$. Take a direct sum of $q$ matrices of order $68$ and one of order $l$, each with permanent at most its mean. The product is less than $(69/50)^n$. This proves the assertion at all larger orders. We give the small comparisons for both line sums in Section~\ref{c:finite}.

\section{A comparison by simple paths}\label{c:paths}
For a bipartite graph $G$ with $n$ vertices in each part, let $m_i(G)$ be its number of matchings with $i$ edges. Write
\[
 P_G(x)=\sum_{i=0}^n(-1)^i m_i(G)x^{n-i}.
\]
The polynomial is multiplicative on disjoint unions. Inclusion-exclusion gives
\begin{equation}\label{c:int}
 \per\overline G=\int_0^\infty e^{-x}P_G(x)\,dx=\mathcal I(P_G).
\end{equation}
For example the three polynomials $A,B,C$ are $P_{J_3},P_{D_4},P_{F_5}$, respectively. Thus $P_{E_n}=\F_n$. One way to compute these polynomials is to group identical rows and columns as in the block expansion of Rodtes and Anwar \cite{RA}. If the class sizes are $p_i,q_j$ and the allowed blocks are all-one blocks, the coefficient $m_l$ is
\[
 \sum_{\sum t_{ij}=l}
 \frac{\prod_i(p_i)_{\sum_j t_{ij}}\prod_j(q_j)_{\sum_i t_{ij}}}
 {\prod_{i,j}t_{ij}!}.
\]
Here $(a)_b$ is the falling factorial, taken as zero for $b>a$, and $t_{ij}$ vanishes on forbidden blocks. Choose the vertices used in each block and pair them within that block. For $F_5$ the row class sizes are $2,1,1,1$ and the column class sizes are $1,1,1,2$. The successive coefficients are $1,15,75,145,96,12$.

We recall the path tree identity of Godsil \cite{Godsil} and the root bound of Heilmann and Lieb \cite{HL} in the form needed here. Start a simple path at $v$. The children of a path are its extensions by one edge to a vertex not on the path. The trivial path is the root. For $x\ge8$ assign to each node $p$ the value
\begin{equation}\label{c:recur}
 R_p=\left(1-\frac1x\sum_{q\text{ child of }p} R_q\right)^{-1}.
\end{equation}
A leaf has value one. Write $R_v$ for the value at the root.
\begin{lemma}\label{c:tree}
The roots $\lambda_i$ of $P_G$ belong to $[0,8)$. They have mean $3$ and mean square $15$. For $x\ge8$,
\begin{equation}\label{c:trace}
 M_G(x):=\frac{xP'_G(x)}{P_G(x)}=\sum_{v\ {\rm black}}R_v.
\end{equation}
Every nonroot value is at most $u=(x-\sqrt{x^2-8x})/4$.
\end{lemma}
\begin{proof}
For a graph $K$ let $\mu_K(t)=\sum_i(-1)^i m_i(K)t^{|V(K)|-2i}$. Separating the matchings which miss $v$ from those which use an edge $vw$ gives
\[
 \mu_K=t\mu_{K-v}-\sum_{w\sim v}\mu_{K-v-w}.
\]
Consequently $t\mu_{K-v}/\mu_K$ obeys \eqref{c:recur} for $x=t^2$. The same ratio on the path tree is identical, by induction. On a tree the matching polynomial is the characteristic polynomial, as follows by expanding its determinant. Hence the ratio has only real poles. Inducting on $|V(K)|$ gives real-rootedness of $\mu_K$.

For $x\ge8$ the smaller positive solution of $u=(1-2u/x)^{-1}$ satisfies $1\le u\le2$. Each nonroot node has at most two children, so induction gives the stated upper bound. At the root $1-3u/x>0$. Applying the deletion identity inductively shows that $\mu_K(t)$ has no zero for $t\ge\sqrt8$ when the maximum degree is at most three. Now $\mu_G(t)=P_G(t^2)$. Summing the numerators $t\mu_{G-v}$ over the black vertices counts every $i$-matching $n-i$ times, which proves \eqref{c:trace}. Finally $m_1=3n$ and $m_2=\binom{3n}2-6n$, giving the asserted moments.
\end{proof}

We first use this identity to compare two families without enumerating any of their members.
\begin{theorem}\label{c:g8}
Let $G$ be a cubic bipartite graph of girth at least eight, with $n\ge29$ vertices in each part. For every $T\in\A_n^3$,
\[
                  \per\overline G<\per\overline T .
\]
\end{theorem}
\begin{proof}
Write $f_i(w)=(1-iw/x)^{-1}$ and use superscripts in parentheses for iteration. At every black vertex of $G$ the path tree branches fully through level seven. A path of length $l$ with $7\le l\le10$ has at least one child. Indeed, apart from its predecessor, any earlier neighbor of its last vertex must be at distance at least seven along the path, and at odd distance. Two such neighbors would be at distance two from each other along the path and would give a quadrilateral. Truncating at level eleven therefore gives
\[
 Y=f_3\bigl(f_2^{(6)}(f_1^{(4)}(1))\bigr)\ \le\ M_G(x)/n .
\]

Let $a,b,c$ be the three shifts of $T$, in any order. From a black vertex labeled $0$ the walk with successive labels
\[
 0,\quad a,\quad a-b,\quad a-b+c,\quad c-b,\quad c,\quad 0
\]
is a simple hexagon. The labels within either part before the return are distinct. There are six different two-edge prefixes, one for each ordered pair of distinct shifts. In the full tree of nonbacktracking walks, one descendant at level six below each of these six prefixes is therefore absent from the path tree. Allow all other continuations in the full tree. At level five the parent of a deleted node has value at most $w_0=f_1(u)$. At levels four, three and two the corresponding upper bounds are
\[
 w_{i+1}=(1-(u+w_i)/x)^{-1},\qquad 0\le i\le2.
\]
Hence $M_T(x)/n\le W=f_3(f_2(w_3))$. Extra missing nodes can only decrease this upper bound.

For $x\ge11$ we have
\begin{equation}\label{c:yw}
                         Y-W\ge 6/x^6 .
\end{equation}
We give details of the polynomial comparison. Put $z=u-1$, so that $x=2(1+z)^2/z$ and $0<z\le1/3$. Write $Y-W-6/x^6=N(z)/D(z)$ in relatively prime integral polynomials with positive leading denominator coefficient and common content one. For $P=N,D$ the degrees and least coefficients after the indicated substitution are
\[
\begin{array}{c|rrr}
 P&d=\deg P&\deg ((t+3)^dP(1/(t+3)))&\text{least coefficient}\\
 \hline
 N&28&21&10368\\
 D&30&30&8192
\end{array}
\]
For instance, to obtain the entries, put $X=2(1+z)^2$ and start with the fraction $1/1$ for $Y$. Replace $p/q$ by $Xq/(Xq-izp)$ successively for $i=1,1,1,1,2,2,2,2,2,2,3$. For $W$ start with $(1+z)/1$ and use $i=1$, then three times $Xq/(Xq-z((1+z)q+p))$, then $i=2,3$. Subtract and use the binomial theorem on the reversed polynomials. Since $t=1/z-3\ge0$, this proves \eqref{c:yw}.

The polynomials $P_G$ and $P_T$ are monic of the same degree. Integrating their logarithmic derivatives from $x$ to infinity gives
\begin{equation}\label{c:gain}
 \log(P_T/P_G)\ge n/x^6,\qquad P_T-P_G\ge n P_G/x^6\qquad(x\ge11).
\end{equation}
For $x\ge16$ concavity of $\log(x-y)$ on $0\le y\le8$, applied to the chord joining the endpoints, gives
\[
 P_G(x)^{1/n}\ge x(1-8/x)^{3/8}\ge x-4 .
\]
For the second inequality use the chord of $(1-s)^{3/8}$ on $[0,1/2]$, which lies above $1-s/2$.

We now check the effect of $0\le x<11$ in \eqref{c:int}. For $x\in[0,8]$ the mean of $|x-\lambda_i|$ is at most five by convexity in $x$ and the endpoint means. Thus each polynomial has absolute value at most $5^n$. On $[8,11]$ the possible loss is at most $P_G(x)\le(x-3)^n$. At $n=29$ the total loss is therefore at most
\[
 2\cdot5^{29}+\frac{8^{29} e^{-11}}{29/8-1}<1.4\cdot10^{21}.
\]
Here the logarithmic derivative of $e^{-x}(x-3)^{29}$ is at least $29/8-1$. On $[16,\infty)$ put $t=x-4$. By \eqref{c:gain} the contribution is at least
\[
 29e^{-4}(3/4)^6\left(23!-\frac{12^{23}e^{-12}}{23/12-1}\right)>2.4\cdot10^{21}.
\]
Indeed $t/(t+4)\ge3/4$, and the term subtracted bounds the integral of $e^{-t}t^{23}$ up to $12$ by the same logarithmic derivative argument. The numerical inequalities follow already from $2.718<e<2.719$. Each increase of $n$ by one multiplies the lower bound on the integrand over $[16,\infty)$ by at least twelve and the two upper bounds for the loss by at most eight. This proves the theorem.
\end{proof}

A graph as in Theorem~\ref{c:g8} exists for every $n\ge29$. Explicit graphs are given in Table~\ref{c:zeroexamples} for $n=15$ and $17\le n\le31$. For $n\ge32$ one can add a component of half-order fifteen to the graph of half-order $n-15$. Here and below the half-order of a bipartite regular graph is the number of vertices in one part.

\section{Maximum permanents}\label{c:maxproof}
\subsection{Three zeros in each line}
We now use the path tree with a different comparison. Write $c_4(K)$ for the number of quadrilaterals of $K$. We first record a bound that takes account of repeated rows.
\begin{lemma}\label{c:twins}
Let $K$ be cubic bipartite of half-order $s$, without a $K_{3,3}$ component, and put $D=3s-c_4(K)$. Then $D\ge4s/3$. If $s=8$ then $D\ge12$.
\end{lemma}
\begin{proof}
Let $p_{ij}$ count the common neighbors of rows $i,j$. We have $\sum_{i<j}p_{ij}=3s$ and $c_4(K)=\sum_{i<j}\binom{p_{ij}}2$. Thus $D$ counts the unordered pairs meeting in one or two columns.

There are no three identical rows. Let there be $a$ pairs of identical rows and $b=s-2a$ other rows, called single rows. Distinct pairs use disjoint triples of columns, so $3a\le s$. The third entries of the three columns of a pair belong to at least two single rows. Each row in a pair thus contributes at least two to the sum of degrees in the graph whose edges are the $D$ pairs. A single row meeting $e_i$ other rows in exactly one column contributes $3+e_i/2$, since its total overlap is six. Each identical pair contributes at least two to $\sum e_i$ over single rows, by the distribution $2+1$ or $1+1+1$ of its third entries. Hence
\[
 2D\ge4a+3b+a=3s-a\ge8s/3 .
\]

If $s=8$ and $D=11$, equality forces $a=2$, with distribution $2+1$ for both pairs and no two single rows meeting in just one column. The two columns outside the two triples each contain three single rows. Any two of these three in the same column must also occur together in the other, as no column of either triple contains two single rows. Thus the two columns have the same three rows. Each of those rows has only one available entry left. The fourth single row would have to receive two entries from each triple, which is impossible.
\end{proof}

\begin{lemma}\label{c:jensen}
Let $K$ be as in Lemma~\ref{c:twins}. If $4/3\le d\le D/s$, put
\[
 (a_0,\ldots,a_6)=(1,3,6,12,12+4d,12+12d,20d-12).
\]
Define $R_6=1$ and $R_{i-1}=(1-a_i R_i/(xa_{i-1}))^{-1}$ for $i=6,\ldots,1$. For $x\ge8$ we have $M_K(x)\ge sR_0$.
\end{lemma}
\begin{proof}
Let $b_i$ count all simple paths of length $i$ starting at black vertices, divided by $s$. We have $b_i=a_i$ for $i\le3$. Of the two possible nonbacktracking extensions of each path of length three, the forbidden extensions close a quadrilateral, with four choices of an oriented black start per quadrilateral. For a path of length four, the only forbidden extension returns to its second vertex. Each oriented quadrilateral starting at a white vertex has just one choice of preceding edge outside it. With $\delta=D/s$ we obtain
\[
 b_4=24-4c_4(K)/s=12+4\delta,\qquad
 b_5=2b_4-4c_4(K)/s=12+12\delta .
\]
For length five a forbidden extension returns to the first or third vertex. There is at most one of the former per path. For the latter choose a directed quadrilateral starting at a black vertex and attach a preceding path of length two. Its last edge is forced and its first edge has at most two choices. Consequently
\[
 b_6\ge 2b_5-b_5-8c_4(K)/s=20\delta-12 .
\]
The three ratios $a_i/a_{i-1}$ for $4\le i\le6$ are increasing in $d$. Thus $b_i/b_{i-1}\ge a_i/a_{i-1}$ throughout.

Truncate the path trees at depth six. At a fixed level the average of the sums of the child values equals the average child value multiplied by the ratio of successive level sizes. Apply Jensen's inequality to the increasing convex function $t\mapsto(1-t/x)^{-1}$ and proceed upwards to the roots. Restoring the discarded descendants can only increase every root value.
\end{proof}

\begin{proof}[Proof of Theorem~\ref{c:maximum}]
The values through $n=6$ are immediate from line sums one, two and three, using Br\`egman's bound at $n=6$. For $7\le n\le15$ the result, including uniqueness for $10\le n\le15$, is given in \cite[Table~1]{MW}. Take $n\ge16$. Delete all $K_{3,3}$ components of the zero pattern $G$ and let $K$ have the remaining $s$ vertices in each part. We have
\[
 P_G=A^{(n-s)/3}P_K,\qquad s\equiv n\pmod3 .
\]
For $s=0,4$ there is only the stated possibility. For $s=5$ the complement within this block is either a quadrilateral and a hexagon, or a cycle of length ten. In the latter case the polynomial is $C-x-1$, by counting the matchings. The difference of the two integrands before multiplication by $e^{-x}$ is $A^{(n-5)/3}(x+1)$. It has positive integral against $e^{-x}$. Indeed for exponent four the absolute contribution up to eight is at most
\[
 2\cdot22^4+9e^{-7}74^4
\]
since $|A|\le22$ up to seven and $|A|\le74$ up to eight, by differentiation. The contribution of $[15,16]$ alone is at least $16e^{-16}1614^4$, which is larger. Above eight the integrand is positive. Each further power of $A$ preserves the strict comparison.

Suppose now that $s\ge6$. Write $\alpha=xA'/(3A)$. We shall bound the logarithmic derivative of $P_G/\F_n$ from below. In each row of the following table use the indicated $d$ in Lemma~\ref{c:jensen} and denote $R_0$ by $R$. Put
\[
 D_m=m(R-\alpha)+h\alpha-xH_h'/H_h .
\]
The parameter $m$ is a lower bound for $s$ within the row. The last two entries in each row are pairs of degrees and least coefficients, explained below.
\begin{equation}\label{c:polytable}
\begin{array}{c|rrrrrr|rr}
 s&m&h&d&e_0&c&b&\deg&\min\\
 \hline
 s\equiv0&6&0&4/3&8&6&120&(7,6)&(19656,2457)\\
 7&7&4&4/3&8&3&60&(11,10)&(3276,2457)\\
 8&8&5&3/2&9&2&75&(12,11)&(120,30)\\
 s\equiv1,\ s\ge10&10&4&4/3&8&7&120&(11,10)&(3276,2457)\\
 s\equiv2,\ s\ge11&11&5&4/3&8&5&110&(12,11)&(6552,2457)
\end{array}
\end{equation}
The congruences are modulo three. The following inequalities hold for $x\ge e_0$,
\begin{equation}\label{c:dm}
 x\frac{d}{dx}\log(P_G/\F_n)\ \ge\ D_m\ \ge\
 4c/x^4+5b/x^5.
\end{equation}
We describe the arithmetic for the second inequality first. In lowest terms with integral coefficients, common content one and positive leading denominator coefficient, form the numerator and denominator of
\[
                        x^5D_m-4cx-5b .
\]
The last two columns of \eqref{c:polytable} give their degrees and their least coefficients after replacing $x$ by $t+e_0$, in numerator, denominator order. To reproduce the expansion start with $(p,q)=(1,1)$ and replace it successively by
\[
              (xa_{i-1}q,\ xa_{i-1}q-a_i p),\qquad i=6,\ldots,1 .
\]
Then $R=p/q$. Substitute in $D_m$, cancel and shift by the binomial theorem. In particular the first row gives $R-\alpha>0$ for $d=4/3$ and $x\ge8$. It remains positive when $d$ increases. By multiplicativity and Lemmas~\ref{c:twins} and~\ref{c:jensen} the left side of \eqref{c:dm} is at least $s(R-\alpha)+h\alpha-xH'_h/H_h$. This proves the first inequality.

Integrating \eqref{c:dm} towards infinity gives $P_G/\F_n\le e^{-L(x)}$ where $L(x)=c/x^4+b/x^5$. In particular $\F_n-P_G\ge0$ for $x\ge e_0$. For $x\ge9$ we have $L<1/100$, and hence
\begin{equation}\label{c:pos}
 \F_n-P_G\ge(99/100)\F_n L .
\end{equation}
We give the remaining estimates in detail since it is important that the comparison hold already for $n=16$.

For any cubic bipartite graph of half-order $l$, $|P(x)|\le Q(x)^l$ on $[0,9]$, where one can take
\[
 Q(x)=
 \begin{cases}
 3-x/5&0\le x\le 5/2,\\
 31/10&5/2<x\le49/10,\\
 5-19(8-x)/31&49/10<x\le8,\\
 x-3&8<x\le9 .
 \end{cases}
\]
Indeed it suffices to bound the mean of $|x-\lambda|$ by the arithmetic-geometric mean inequality. On the first interval use
$(x-\lambda)_+\le x(1-\lambda/5)^2$, with mean at most $2x/5$ by Lemma~\ref{c:tree}. On the second use $\sqrt{6+(x-3)^2}$. On the third apply the first argument with $y=8-\lambda$ and $z=8-x$. Here $y$ has mean five and mean square $31$, and
$(z-y)_+\le z(1-5y/31)^2$ since $z\le31/10$. The last interval follows directly from the root bound.

Let $n_0$ be the least $n\ge16$ in the given residue class. Set $p=m$ for $m=7,8$ and $p=n_0$ otherwise. Define
\begin{align*}
 T&=\int_0^{e_0}e^{-x}\left(|A|^{(n_0-p)/3}Q^p+|\F_{n_0}|\right)\,dx,\\
 U&=\frac{99}{100}\int_9^{45} e^{-x}\F_{n_0}(x)L(x)\,dx .
\end{align*}
The following strict bounds, in units of $10^6$, suffice.
\begin{equation}\label{c:integrals}
\begin{array}{cc|rr}
n_0&m&T/10^6\ \text{below}&U/10^6\ \text{above}\\
\hline
16&7&6&44\\
16&10&75&95\\
17&8&472&598\\
17&11&298&1074\\
18&6&1239&17993
\end{array}
\end{equation}

Here are rational sums for checking all the bounds. On a cell $[l,r]=[i/20,(i+1)/20]$, let
\[
 V(P)=\max(|P(l)|,|P(r)|)+\frac{(r-l)^2}{8}
 \sum_{j\ge2} j(j-1)|[x^j]P|r^{j-2}.
\]
Linear interpolation with the bound on the second derivative gives $|P|\le V(P)$. Let $Q_i$ be the larger of the endpoint limits of $Q$ taken from inside the cell. Put $\eta=951229/10^6$, $\theta=951230/10^6$. The alternating exponential series gives $\eta<e^{-1/20}<\theta$. The upper and lower sums used in \eqref{c:integrals} are, respectively,
\begin{align*}
 &\frac1{20}\sum_{i=0}^{20e_0-1}\theta^i
 \left(V(A)^{(n_0-p)/3}Q_i^p+V(A)^{(n_0-h)/3}V(H_h)\right),\\
 &\frac{99}{2000}\sum_{i=180}^{899}\eta^{i+1}
 A(l)^{(n_0-h)/3}H_h(l)\left(c/r^4+b/r^5\right).
\end{align*}
For the second sum all the polynomial factors are positive and increasing on $[9,45]$, by their roots.

Finally put $n=n_0+3j$. For $m=7,8$ we have $s=m$, so the first summand in $T$ bounds the contribution from $P_G$ with the extra factor $|A|^j$. For the other rows use $Q^n$ for $|P_G|$. On $[0,8]$, $Q^3\le125$ and $|A|\le125$. In the row extending to nine, $|A|\le156$ throughout. The possible loss is therefore at most $156^j T$. On $[9,45]$ we have $A(x)\ge A(9)=156$, so the gain is at least $156^j U$ by \eqref{c:pos}. The comparison is strict in all five rows, proving uniqueness and the formula.
\end{proof}

\subsection{Large line sums}
We prove Theorem~\ref{c:large}. For $r=0$ it is the theorem of Br\`egman \cite{Bregman}, so let $r\ge1$. In this part $A$ is a matrix of greatest permanent in $\Lambda_n^k$, and $C$ denotes positive absolute constants which may change from line to line. They should not be confused with the polynomials of Section~\ref{c:intro}. We always suppose that $k$ is sufficiently large. Put $L=\log k$ and $\tau=rL$, so that $\tau\le k^{1/8}L$. By $o(1)$ we mean a quantity which is bounded in terms of $k$ alone and tends to zero for $k\to\infty$.

We compare all permanents with Br\`egman's bound $(k!)^{n/k}$. For the matrices in the theorem the loss in this bound is a factor $1+O(\tau/k)$. An entropy formula for the loss shows that $A$ is close to a direct sum of $m$ matrices, and then that at most $2\tau$ ones lie outside the summands. An expansion of the permanents of the summands excludes these ones and determines the orders.

Let $Z$ be a binary matrix of order $N$. Let $m_i(Z)$ be the number of sets of $i$ ones of $Z$, no two of them in a line, and put $P_Z(x)=\sum_i(-1)^im_i(Z)x^{N-i}$. As in \eqref{c:int} we have $\per(J_N-Z)=\mathcal I(P_Z)$. If every line of $Z$ has at most $D$ ones, then the roots $\lambda_1,\dots,\lambda_N$ of $P_Z$ belong to $[0,4D]$ by \cite{HL}. Let $|Z|$ be the number of ones of $Z$ and let $w(Z)$ be the number of ordered pairs of ones in a common line, where the two ones may coincide. Then $2m_2(Z)=|Z|^2-w(Z)$, and
\begin{equation}\label{c:newton}
 \sum_i\lambda_i=|Z|,\qquad \sum_i\lambda_i^2=w(Z).
\end{equation}
Let $\xi$ be a random variable with the density $x^Ne^{-x}/N!$ for $x>0$. We obtain
\begin{equation}\label{c:gamma}
 \per(J_N-Z)=N!\;\E\prod_i\Bigl(1-\frac{\lambda_i}\xi\Bigr).
\end{equation}
If $D\le k^{1/4}$ and $k\le N\le2k$, then the part of this expectation with $\xi<N/2$ has absolute value at most $e^{-N/10}$. Indeed $|x-\lambda_i|\le x+4D$, and $(x+4D)^Ne^{-x}$ increases for $x\le N/2$. Since $N!\ge(N/e)^N$, the part is at most $\frac N2e^{8D}(\sqrt e/2)^N$.

\begin{lemma}\label{c:expand}
Let $0\le s\le k^{1/8}$, $N=k+s$ and $Z\in\Lambda_N^s$. Then
\[
 \log\per(J_N-Z)=\log k!+s\log k-s+\frac sk-\frac{s(s+1)}{4k^2}+O(k^{-9/4}).
\]
\end{lemma}
\begin{proof}
Let $s\ge1$. We have $w(Z)=s(2s-1)N$. For clarity, the third power sum counts closed walks of length six
in the path trees, summed over all rows as in Lemma~\ref{g:basic}.
The identity for walks also holds for degrees one and two by the same
deletion recurrence. Only the first three levels are needed, and these
are complete by bipartiteness and simplicity. The five possible patterns
of outward and inward steps give
$s^3+2s^2(s-1)+2s(s-1)^2$ walks per root. Thus $\sum_i\lambda_i^3=s(5s^2-6s+2)N$, and hence $\sum_i\lambda_i^4\le20s^4N$. For $\xi\ge N/2$ the product in \eqref{c:gamma} is therefore
\[
 \exp\Bigl(-\frac{sN}\xi-\frac{s(2s-1)N}{2\xi^2}-\frac{s(5s^2-6s+2)N}{3\xi^3}+O\Bigl(\frac{s^4}{N^3}\Bigr)\Bigr).
\]
Put $\xi=N(1+\zeta)$. The moment generating function $\E\exp(t\xi)=(1-t)^{-N-1}$ at $t=\pm N^{-2/5}/2$ gives
$\pr(|\zeta|>N^{-2/5})\le 2\exp(-cN^{1/5})\le e^{-N^{1/6}}$
for all large $N$. The product belongs to $[0,1]$ for $\xi\ge N/2$, so this event can be omitted. Otherwise the exponent is $-s+\psi+R$, where
\[
 \psi=s(\zeta-\zeta^2+\zeta^3-\zeta^4)-\frac{s(2s-1)}{2N}(1-2\zeta+3\zeta^2)-\frac{s(5s^2-6s+2)}{3N^2}(1-3\zeta)
\]
and
\[
 |R|\le C\Bigl(s|\zeta|^5+\frac{s^2|\zeta|^3}N+\frac{s^3\zeta^2}{N^2}+\frac{s^4}{N^3}\Bigr).
\]
For each fixed $j$ we have $\E|\zeta|^j=O_j(N^{-j/2})$.
For even $j$ this follows by expanding the moment of the centered
sum of $N+1$ independent exponential variables, since each surviving
index appears at least twice. The shift by $1/N$ is harmless, and
odd absolute moments follow by Cauchy--Schwarz. The same expansion
for signed moments gives $\E\zeta^j=O_j(N^{-\lceil j/2\rceil})$.
On the retained event $|\psi|+|R|=o(1)$ and the expectations there
of $|R|$ and $|\psi|^6$ are $O(k^{-9/4})$. We can extend the polynomial
moments back to the full law by Cauchy--Schwarz and the tail estimate.
Even after division by $\exp(-s)$ the omitted product contributes less
than any fixed inverse power of $N$, since $s\le N^{1/8}$. We may therefore replace $e^{\psi+R}$ by $\sum_{j\le5}\psi^j/j!$. This is a sum of terms $s^a\zeta^bN^{-c}$ with $a\le b+2c$. Here $\E\zeta^b=O(N^{-\lceil b/2\rceil})$, and the terms with $\lceil b/2\rceil+c\ge3$ contribute $O(s^6/N^3)$. For the others we use
\[
 \E\zeta=\frac1N,\qquad \E\zeta^2=\frac1N+\frac2{N^2},\qquad
 \E\zeta^3=\frac5{N^2}+O(N^{-3}),\qquad \E\zeta^4=\frac3{N^2}+O(N^{-3}).
\]
The result is
\[
 \frac{\per(J_N-Z)}{N!\,e^{-s}}=1-\frac{s(s-1)}{2N}+\frac{s(s-1)(3s^2-11s+4)}{24N^2}+O(k^{-9/4}).
\]
We take logarithms and add
\[
 \log\frac{N!}{k!}=s\log k+\frac{s(s+1)}{2k}-\frac{s(s+1)(2s+1)}{12k^2}+O\Bigl(\frac{s^4}{k^3}\Bigr).
\]
This proves the lemma.
\end{proof}

We also need an upper bound for zero patterns which are not regular.
\begin{lemma}\label{c:irreg}
Let $0\le e\le k^{1/8}$ and $N=k+e$. Let $Z$ be a binary matrix of order $N$ whose lines contain at least $e$ and at most $k^{1/4}$ ones, and suppose that $|Z|=eN+y$ with $y\ge1$. Then
\[
 \per(J_N-Z)\le\Bigl(1+\frac{Ce^3}{k^2}+\exp\bigl(-k/20\bigr)\Bigr)\exp\bigl(-y/(3k)\bigr)M(N,k).
\]
\end{lemma}
\begin{proof}
Let $e+x_i$ and $e+x_i'$ be the row and column sums of $Z$. Then
\[
 w(Z)=\sum_i(e+x_i)^2+\sum_i(e+x_i')^2-|Z|\ge e(2e-1)N,
\]
since $\sum x_i=\sum x_i'=y$ and $x_i^2\ge x_i$. For $x>0$ put
\[
 F(x)=\exp\Bigl(-\frac{eN}x-\frac{e(2e-1)N}{2x^2}\Bigr).
\]
From $\log(1-t)\le-t-t^2/2$ for $0\le t<1$ and \eqref{c:newton} we see that the product in \eqref{c:gamma} is at most $\exp\bigl(-y/\xi\bigr)F(\xi)$ for $\xi\ge N/2$. The probability of $\xi>2N$ is at most $2^{N+1}\exp\bigl(-N\bigr)$. It follows that
\[
 \frac{\per(J_N-Z)}{N!}\le \exp\bigl(-y/(2N)\bigr)\,\E[F(\xi);\xi\ge N/2]+3\exp\bigl(-N/10\bigr).
\]
Let $Z'\in\Lambda_N^e$. We use $\log(1-t)\ge-t-t^2/2-t^3/2$ for $0\le t\le\frac14$. The sum of the cubes of the roots of $P_{Z'}$ is at most $5e^3N$. Hence
\[
 \frac{\per(J_N-Z')}{N!}\ge \exp\bigl(-20e^3/N^2\bigr)\,\E[F(\xi);\xi\ge N/2]-\exp\bigl(-N/10\bigr).
\]
The expectation on the right is at least $\exp(-3k^{1/8})$, and $y\le Nk^{1/4}$. So the terms $\exp\bigl(-N/10\bigr)$ can be included in the factor $1+Ce^3/k^2+\exp\bigl(-k/20\bigr)$. Finally $2N\le3k$ and $\per(J_N-Z')\le M(N,k)$.
\end{proof}

\subsection{The loss in Br\`egman's inequality}
We use the following entropy formula. Let $G$ be a binary matrix with positive permanent and row sums $r_1,\dots,r_N$. By Br\`egman's inequality
\[
 \Delta(G)=\sum_{i=1}^N\frac{\log r_i!}{r_i}-\log\per G
\]
is nonnegative. Radhakrishnan \cite{Radhakrishnan} proved the inequality by means of entropy, and we use his argument in the following form. A perfect matching $\sigma$ of $G$ takes the row $i$ to the column $\sigma(i)$. Let $\sigma$ be uniformly distributed on the perfect matchings and visit the rows in a uniformly distributed order, which is independent of $\sigma$. When the row $i$ is visited, let $R_i$ be the set of columns $c$ with $G_{ic}=1$ which are not images of rows visited earlier. Let $p_i$ be the conditional distribution of $\sigma(i)$, given the order and the images of the rows visited earlier. For fixed $\sigma$ the number $|R_i|$ is uniformly distributed on $1,\dots,r_i$. The chain rule for the entropy of $\sigma$ therefore gives
\begin{equation}\label{c:kl}
 \Delta(G)=\E\sum_i\ \sum_{c\in R_i}p_i(c)\log\bigl(p_i(c)\,|R_i|\bigr).
\end{equation}
The inner sum is the relative entropy of $p_i$ and the uniform distribution on $R_i$, so that it is nonnegative.

We use \eqref{c:kl} in two ways. First let the rows have independent uniform times in $[0,1]$ and visit them in increasing order of time. Let $S$ be the set of rows whose time exceeds $1-u$. Given $S$ and the images of the other rows, the restriction of $\sigma$ to $S$ is uniformly distributed on the perfect matchings of the submatrix $G[S|\sigma(S)]$ with rows $S$ and columns $\sigma(S)$. If we omit the other rows in \eqref{c:kl}, we obtain
\begin{equation}\label{c:restrict}
 \Delta(G)\ge\E\,\Delta\bigl(G[S|\sigma(S)]\bigr).
\end{equation}
Secondly let $Y$ be a set of ones of $G$ and let $Y_i$ be the set of its columns in the row $i$. Put
\[
 \phi(p,q)=p\log\frac pq-p+q .
\]
Since $t\log(t/t')\ge t-t'$, the inner sum in \eqref{c:kl} is at least $\phi(p_i(Y_i),|R_i\cap Y_i|/|R_i|)$. Use $\phi(0,q)=q$ for $q\ge0$ and $\phi(p,0)=+\infty$ for $p>0$. The function $\phi$ is convex and homogeneous of degree one. Suppose that some of the visits are selected, where the selection depends only on what happened before the visit. Let $p$ be the expected number of selected rows with $\sigma(i)\in Y_i$ and let $q$ be the expectation of the sum of $|R_i\cap Y_i|/|R_i|$ over the selected rows. Then
\begin{equation}\label{c:phi}
 \Delta(G)\ge\phi(p,q).
\end{equation}
For fixed $\sigma$ let $(i,c)$ be a one of $G$ and $l=r_i$. Write $H_l=\sum_{j\le l}1/j$. The expectation over the order of the function which is $1/|R_i|$ if $c\in R_i$ and zero otherwise is
\begin{equation}\label{c:avail}
 \frac{H_l}l\quad\text{if }c=\sigma(i),\qquad
 \frac1l\Bigl(1-\frac{H_l-1}{l-1}\Bigr)\quad\text{if }c\ne\sigma(i).
\end{equation}
Both are at most $(1+\log l)/l$. For $G=A$ it follows from \eqref{c:phi} that
\begin{equation}\label{c:used}
 \E|\sigma\cap Y|\le\frac{9(1+L)}k\,|Y|+\Delta(A),
\end{equation}
because $\phi(p,q)\ge p$ for $p\ge9q$.

\begin{lemma}\label{c:cross}
There is an absolute constant $\delta_0$ with $0<\delta_0<1$ and the following property. Let $Y$ be a set of ones of $G$. Suppose that no perfect matching contains exactly one element of $Y$, or that every perfect matching contains an element of $Y$. Let $l\ge2$ be a lower bound for the sums of the rows which meet $Y$, and put
\[
 q=\sum_{(i,c)\in Y}\frac1{r_i},\qquad h=\frac{1+\log l}l .
\]
If $q+h\le\delta_0$, then $\Delta(G)\ge q/2$.
\end{lemma}
\begin{proof}
Put $\delta=q+h$ and $\nu=|\sigma\cap Y|$. We may suppose that $\Delta(G)<q$. Let $p=\E\nu$ and let $q_1$ be the expectation of the sum of $|R_i\cap Y_i|/|R_i|$ over all rows. For every $\sigma$ the expectation of this sum over the order lies between $(1-2h)q$ and $q+h\nu$ by \eqref{c:avail}. If every perfect matching contains an element of $Y$, then $p\ge1$ and $q_1\le\delta p$. Hence $\Delta(G)\ge\phi(p,\delta p)\ge\log(1/\delta)-1$. This is larger than $q$ if $\delta_0$ is small, a contradiction.

So let $\nu\ne1$ for all $\sigma$. We select the visits which take place after the first visit of a row with $\sigma(i)\in Y_i$. Let $\pi$ be the probability of $\nu>0$. The expected number of selected rows with $\sigma(i)\in Y_i$ is $p-\pi\ge p/2$. The corresponding expectation of the sum of $|R_i\cap Y_i|/|R_i|$ is at most $\pi q+hp\le\delta p$. By \eqref{c:phi}
\[
 q>\Delta(G)\ge\phi(p-\pi,\delta p)\ge\frac p2\Bigl(\log\frac1{2\delta}-1\Bigr).
\]
Hence $p\le\kappa q$, where $\kappa$ is small with $\delta_0$. We apply \eqref{c:phi} once more, now to all visits. Since $\phi(p,\cdot)$ increases on $[p,\infty)$ and $q_1\ge(1-2\delta)q\ge p$,
\[
 \Delta(G)\ge(1-2\delta)q-p-p\log\frac qp\ge\bigl(1-2\delta-\kappa-\kappa\log(1/\kappa)\bigr)q .
\]
The factor of $q$ is at least $\frac12$ if $\delta_0$ is sufficiently small.
\end{proof}

We return to $A$. By Lemma~\ref{c:expand} the direct sum of matrices $J_{k+s_j}-Z_j$, $Z_j\in\Lambda_{k+s_j}^{s_j}$, with $s_j$ as in the theorem gives
\begin{equation}\label{c:loss}
 \Delta(A)=\frac nk\log k!-\log\per A\le\sum_{s_j>0}\Bigl(\frac{s_j}{2k}\log(2\pi k)-\frac{s_j}k+\frac{Cs_j^2}{k^2}\Bigr)\le\frac\tau k .
\end{equation}

\begin{lemma}\label{c:blocks}
Let $0<\eta<\frac1{10}$ be an absolute constant. There are partitions of the rows of $A$ into nonempty sets $V_1,\dots,V_m$ and of the columns into nonempty sets $W_1,\dots,W_m$ with the following property. Let $Y$ be the set of ones of $A$ which lie in none of the submatrices $A[V_j|W_j]$. Then every line contains at most $\eta k$ elements of $Y$, and $|Y|\le C\tau k$, where $C$ depends only on $\eta$.
\end{lemma}
\begin{proof}
Let $\sigma$ be a perfect matching. A pair $(i,j)$ of rows is called one-way if $i\ne j$, $A_{i\sigma(j)}=1$ and $A_{j\sigma(i)}=0$. Let $b(\sigma)$ be the number of these pairs. Let $t(\sigma)$ be the number of triples $(i,j,l)$ of different rows with
\[
 A_{i\sigma(j)}=A_{j\sigma(i)}=A_{j\sigma(l)}=A_{l\sigma(j)}=1,\qquad A_{i\sigma(l)}=A_{l\sigma(i)}=0 .
\]
We show that
\begin{equation}\label{c:bt}
 \Delta(A)\ge\E\Bigl(\frac{b(\sigma)}{6k^2}+\frac{t(\sigma)}{270k^3}\Bigr).
\end{equation}
Let $(i,j)$ be one-way. There are at most $2k$ rows whose images are columns of ones of the row $i$ or $j$. With probability at least $1/(4k^2)$ the last two of these rows to be visited are $i$ and $j$, in this order. When $i$ is visited then, $R_i=\{\sigma(i),\sigma(j)\}$, and $\sigma(j)$ is the only column left for $j$. So $p_i$ is concentrated at $\sigma(i)$, and the inner sum in \eqref{c:kl} is $\log2>\frac46$. Let $(i,j,l)$ be a triple as above. There are at most $3k$ rows whose images are columns of ones of these three rows. With probability at least $2/(27k^3)$ the last three of them are $i,j,l$, and $i$ is the first of the three. When $i$ is visited then, the columns left for $i$, $j$, $l$ are
\[
 \{\sigma(i),\sigma(j)\},\qquad\{\sigma(i),\sigma(j),\sigma(l)\},\qquad\{\sigma(j),\sigma(l)\}.
\]
Every completion matches these three rows to these three columns. There are three ways of doing this, two of which use $(i,\sigma(i))$. Hence the inner sum is $\log2-\log3+\frac23\log2>\frac1{20}$. For given $i$, $\sigma$ and a given order at most one of all these events occurs, since $R_i$ determines $j$ and then the columns left for $j$ determine $l$. This proves \eqref{c:bt}.

By \eqref{c:loss} and \eqref{c:bt} there is a perfect matching $\sigma$ with $b(\sigma)\le6\tau k$ and $t(\sigma)\le270\tau k^2$. We permute the columns such that $\sigma(i)=i$ for all $i$, and we use the same indices for rows and columns. For $i\ne j$ write $i\sim j$ if $A_{ij}=A_{ji}=1$. Let $N[i]$ consist of $i$ and all $j\sim i$. Put $\theta=(\eta/5)^2$. We call $i$ ordinary if it belongs to at most $\theta k$ one-way pairs and to at most $\theta k^2$ of the triples counted by $t(\sigma)$. The other indices are called exceptional. There are at most $C\tau$ of them.

Let $i$ be ordinary. Then $(1-\theta)k\le|N[i]|\le k$. We consider the pairs $(j,l)$, $j\ne l$, such that $j\sim i$ and either $l\sim i$, $l\not\sim j$ or $l\notin N[i]$, $l\sim j$. Either $(j,i,l)$ respectively $(i,j,l)$ is one of the triples, or $j,l$ respectively $i,l$ form a one-way pair in some order. For each type the triples involving $i$ contribute at most $\theta k^2$. In the first type the one-way exceptions contribute at most $2b(\sigma)=O(\tau k)=o(k^2)$ ordered pairs. In the second type there are at most $\theta k$ one-way partners of $i$, each with at most $k$ choices of $j$. Hence there are at most $4\theta k^2$ of these pairs. Now let $i,i'$ be ordinary and $a=|N[i]\cap N[i']|$. If $j\in N[i]\cap N[i']$ and $l\in N[i']\setminus N[i]$, then $(j,l)$ is a pair of the second kind for $i$ or a pair of the first kind for $i'$. Therefore $a(|N[i']|-a)\le8\theta k^2$. It follows that $a\le24\theta k$ or $a\ge(1-17\theta)k$. So the relation $a>k/2$ is an equivalence relation on the ordinary indices. Let $O_1,\dots,O_{m'}$ be its classes.

Let $i\in O_j$. At most $4\sqrt\theta k$ of the $l\in N[i]$ have more than $\sqrt\theta k$ indices of $N[i]$ outside $N[l]$. Every other ordinary $l\in N[i]$ belongs to $O_j$. Thus
\begin{equation}\label{c:rowclass}
 |N[i]\cap O_j|\ge(1-\theta-4\sqrt\theta)k-C\tau\ge(1-\eta)k .
\end{equation}
Let $Y_0$ be the set of ones $(i,c)$ of $A$ such that $i$ and $c$ are ordinary and lie in different classes. If $i\sim c$ for such a pair, then at least $k/2$ indices $i'\sim i$ are not in $N[c]$. For at least $k/3$ of them $(i',i,c)$ is one of the triples. Hence
\begin{equation}\label{c:y0}
 |Y_0|\le6\tau k+\frac{3t(\sigma)}k\le C\tau k .
\end{equation}
Similarly two different indices $i,i'$ in the same class with $i\not\sim i'$ have at least $k/2$ common neighbors. So there are at most $C\tau k$ ordered pairs of this kind. Indeed a one-way pair contributes at most two orders per pair counted by $b(\sigma)$ and any other such pair gives at least $k/2$ triples with these ends. Every $i\in O_j$ occurs in at least $|O_j|-k$ of them. On the other hand the row $i\in O_j$ has at least $k-|O_j|$ ones outside the columns $O_j$. They belong to $Y_0$ or to an exceptional column. By \eqref{c:rowclass} we have $|O_j|\ge k/2$, and we conclude that $\sum_j\bigl||O_j|-k\bigr|\le C\tau$. The number of indices is $n=mk+r$, and at most $C\tau$ of them are exceptional. Hence $|m-m'|k\le C\tau$, that is $m'=m$.

We claim that for every row $i$ there is a class $O_j$ such that the row has at least $(1-\eta)k$ ones in the columns $O_j$. For ordinary $i$ this is \eqref{c:rowclass}. Let $i$ be exceptional and suppose that the claim is false for $i$. Put $K=40\tau/\eta$ and $u=K/k$. Now let $\sigma$ be a random perfect matching again. A column is called heavy if it is exceptional or if it contains at least $k/K^2$ elements of $Y_0$. By \eqref{c:y0} there are at most $C\tau^3$ heavy columns. We apply \eqref{c:phi} to the ones of the row $i$ in these columns. There $q\le C\tau^3(1+L)/k=o(1)$. If $\sigma(i)$ were heavy with probability at least $\frac12$, then $\phi(p,q)$ would be unbounded, which contradicts \eqref{c:loss}. By \eqref{c:used} the expectation of $|\sigma\cap Y_0|$ is at most $C\tau L$. So with probability at least $\frac12-o(1)$ the column $\sigma(i)$ is not heavy and $|\sigma\cap Y_0|\le\sqrt k$. 

We fix a $\sigma$ with these two properties and take times as in \eqref{c:restrict}. Let the time of $i$ be $1-v$ with $u/2\le v\le u$, and let $S$ be the set of rows whose times exceed $1-u$. With probability $1-o(1)$ no row of $S$ except $i$ and no column of $\sigma(S)$ is exceptional, and there is no $(i',c)\in Y_0$ with $i'\in S$ and $c\in\sigma(S)$. Indeed the expected number of exceptions to the first statement is at most $C\tau u$. In the second we count the elements of $\sigma\cap Y_0$, those in the column $\sigma(i)$ and the others separately. The expected number is at most $\sqrt k\,u+u\,k/K^2+C\tau ku^2=o(1)$.

Suppose that both statements hold. When $i$ is visited, every other remaining row has its ones in the remaining columns only within its own class. Let $O_j$ be the class of $\sigma(i)$. By means of $\sigma$ we see that in every other class there are as many remaining columns as remaining rows different from $i$. So these columns are needed for these rows, and every completion takes $i$ to a column of $O_j$. Thus $p_i$ is concentrated on $R_i\cap O_j$, and the inner sum in \eqref{c:kl} is at least $\log(|R_i|/|R_i\cap O_j|)$. The $k-1$ columns different from $\sigma(i)$ in which the row $i$ has a one belong to $R_i$ independently with probability $v$. More than $\eta k$ of them are not in $O_j$. As $vk\ge K/2$ tends to infinity, with probability $1-o(1)$ we have $|R_i|\le2vk$, and $R_i$ has at least $\eta vk/2$ elements outside $O_j$. Then the logarithm is at least $\eta/4$. Altogether
\[
 \Delta(A)\ge\Bigl(\frac12-o(1)\Bigr)\cdot\frac u2\cdot\frac\eta4\ge\frac{\eta u}{20}=\frac{2\tau}k ,
\]
which contradicts \eqref{c:loss}. This proves the claim. The assumptions on $A$, the number $\Delta(A)$ and the classes do not change if we replace $A$ by its transpose. So the claim also holds for the columns.

Let $V_j$ consist of the rows with at least $(1-\eta)k$ ones in the columns $O_j$, and let $W_j$ consist of the columns with at least $(1-\eta)k$ ones in the rows $O_j$. These sets form partitions, and $O_j$ is contained in $V_j$ and in $W_j$. Hence every line contains at most $\eta k$ elements of $Y$. An element of $Y$ belongs to $Y_0$ or lies in an exceptional line. This gives $|Y|\le C\tau k$.
\end{proof}

\begin{lemma}\label{c:few}
If $\eta$ is sufficiently small, then $|V_j|=|W_j|\ge k$ for all $j$ and $|Y|\le2\tau$ in Lemma~\ref{c:blocks}. Moreover no perfect matching of $A$ contains exactly one element of $Y$.
\end{lemma}
\begin{proof}
Let $\delta_0$ be the constant of Lemma~\ref{c:cross}. Put $\eta=\delta_0/300$, $K=C_0\tau$ and $u=K/k$ with an absolute constant $C_0\ge40$. We first show that $|Y|\le\frac12\delta_0k$ if $C_0$ is sufficiently large. We may suppose that $|Y|\ge4\sqrt k$, since otherwise the assertion holds for large $k$. Take $\sigma$ and $S$ as in \eqref{c:restrict} and put $Y_S=\{(i,c)\in Y:i\in S,\ c\in\sigma(S)\}$. We call $S$ good if $|Y_S|\le\delta_0K/8$ and if every row of $G=A[S|\sigma(S)]$ which meets $Y_S$ has a sum between $K/2$ and $2K$. Let $S$ be good. If the sets $V_j\cap S$ and $W_j\cap\sigma(S)$ have the same number of elements for every $j$, then no perfect matching of $G$ contains exactly one element of $Y_S$. Otherwise every perfect matching of $G$ contains an element of $Y_S$. In both cases Lemma~\ref{c:cross} can be applied to $G$ and $Y_S$, because
\[
 q\le\frac2K|Y_S|\le\frac{\delta_0}4,\qquad h=o(1).
\]
It gives $\Delta(G)\ge q/2\ge|Y_S|/(4K)$.

By \eqref{c:used} and Lemma~\ref{c:blocks} the expectation of $|\sigma\cap Y|$ is at most $C\tau L$. So $|\sigma\cap Y|\le\sqrt k$ with probability $1-o(1)$. We fix such a $\sigma$. Let $(i,c)\in Y$ with $c\ne\sigma(i)$ and let $c=\sigma(i')$. The probability of $i,i'\in S$ is $u^2$. Under this condition the expectation of $|Y_S|$ is at most
\[
 4+4\eta k\cdot u+\sqrt k\,u+|Y|u^2=\frac{\delta_0K}{75}+O(1).
\]
Here we count first the elements of $Y$ in the rows $i,i'$ and the columns $\sigma(i),\sigma(i')$, and then the elements of $\sigma\cap Y$ and the others. For a fixed matching, condition on the two indicated rows being in $S$ and, for any further row tested, on its presence in $S$. Its sum in $G$ has distribution $a+\mathrm{Bin}(k-a,u)$ for some $1\le a\le3$, as its $k$ available columns correspond under $\sigma$ to $k$ distinct row indices. Thus by Chernoff's inequality the conditional probability that some row with an element of $Y_S$ does not have a sum between $K/2$ and $2K$ is at most $2|Y|e^{-K/10}=o(1)$. Hence $S$ is good with conditional probability at least $\frac12$. From \eqref{c:restrict} we now obtain
\[
 \frac\tau k\ge\Delta(A)\ge\frac{1-o(1)}{4K}\cdot\bigl(|Y|-\sqrt k\bigr)\cdot\frac{u^2}2\ge\frac{K|Y|}{16k^2}.
\]
Therefore $|Y|\le16k/C_0$, and we choose $C_0\ge32/\delta_0$.

Counting the ones in the rows $V_j$ and in the columns $W_j$ we see that $k\bigl||V_j|-|W_j|\bigr|\le|Y|<k$. Hence $|V_j|=|W_j|$. If a perfect matching contains an element of $Y$ in the rows $V_j$, then it also contains an element of $Y$ in the columns $W_j$. This is a different element. So we can apply Lemma~\ref{c:cross} to $A$ and $Y$ with $q=|Y|/k$ and $h=(1+L)/k$. It gives $|Y|\le2k\Delta(A)\le2\tau$. If $|V_j|=|W_j|<k$, then every row of $V_j$ contains an element of $Y$. But $|V_j|\ge(1-\eta)k$ because a column of $W_j$ has at least $(1-\eta)k$ ones in the rows $V_j$. This is a contradiction.
\end{proof}

\begin{proof}[Proof of Theorem~\ref{c:large}]
Take $\eta$ as in Lemma~\ref{c:few} and put $A_j=A[V_j|W_j]$. The order of $A_j$ is $k+e_j$ with $e_j\ge0$, and $\sum_je_j=r$. Let $y_j$ be the number of elements of $Y$ in the rows $V_j$. This is also their number in the columns $W_j$. The matrix of zeros of $A_j$ has at least $e_j$ and at most $r+2\tau\le3\tau$ ones in each line, and the number of its ones is $e_j(k+e_j)+y_j$.

Let a row $i$ and a column $c$ be deleted from a binary matrix of order $N$ with at most $D$ zeros in each line. We claim that the permanent of the remaining matrix is at most $(N-1-2D)^{-1}$ times the original permanent if $N>2D+1$. Let $\pi$ be a perfect matching of the remaining matrix. For at least $N-1-2D$ rows $i'$ there are ones at $(i',c)$ and $(i,\pi(i'))$. We obtain a perfect matching of the whole matrix from $\pi$ if we replace $(i',\pi(i'))$ by these two ones. It determines $i'$ and $\pi$, which proves the claim. Now consider the perfect matchings of $A$ which contain a given subset of $Y$ with $t$ elements and no other element of $Y$. If the prescribed edges use different numbers of rows and columns in some block there is no completion. Otherwise apply the deletion bound in each block successively. At each step its current order is at least $k-2\tau$ and $D\le3\tau$, so each deletion costs a factor at most $2/k$. Their number is at most $(2/k)^t\prod_j\per A_j$. By Lemma~\ref{c:few} we have $t\ne1$ and
\[
 \per A\le\Bigl(1+\sum_{t\ge2}\binom{|Y|}t\Bigl(\frac2k\Bigr)^t\Bigr)\prod_j\per A_j\le\Bigl(1+\frac{4|Y|^2}{k^2}\Bigr)\prod_j\per A_j .
\]

Suppose that $Y$ is not empty. We apply Lemma~\ref{c:irreg} to the matrices $A_j$ with $y_j\ge1$. There are at most $|Y|\le2\tau$ of them. For the others $\per A_j\le M(k+e_j,k)$. Here $3\tau\le k^{1/4}$ for large $k$. Since $\sum_jy_j=|Y|$ and $\sum_je_j^3\le r^3$, we get
\[
 \log\frac{\per A}{\prod_jM(k+e_j,k)}\le\frac{8\tau|Y|}{k^2}+\frac{Cr^3}{k^2}+2\tau e^{-k/20}-\frac{|Y|}{3k}<0 .
\]
But the product is the permanent of a matrix in $\Lambda_n^k$. This contradicts the choice of $A$. Hence $Y$ is empty and $A$ is up to permutations of rows and columns the direct sum of the matrices $A_j\in\Lambda_{k+e_j}^k$. It follows that $\per A_j=M(k+e_j,k)$.

It remains to determine the orders. Suppose that $e_a\ge e_b+2$ for some $a,b$. We replace $A_a$ and $A_b$ by matrices of greatest permanent with the orders $k+e_a-1$ and $k+e_b+1$. By Lemma~\ref{c:expand} the logarithm of the permanent increases by
\[
 \frac{e_a-e_b-1}{2k^2}+O(k^{-9/4})>0,
\]
a contradiction. So any two of the $e_j$ differ by at most one. As their sum is $r$, they are the numbers $s_j$ of the theorem. If $m\ge r$, then all $e_j$ are zero or one, and $\Lambda_k^k$ and $\Lambda_{k+1}^k$ consist of $J_k$ and of the matrices obtained from $J_{k+1}-I$ by permutations of rows and columns. Their permanents are $k!$ and $d_{k+1}$.
\end{proof}

\section{Finite comparisons}\label{c:finite}
We finish the proof of Theorem~\ref{c:minimum}. We give the matrices and the recurrences for the finite comparisons so that the strict inequalities can be checked independently.

A word $w=w_0\cdots w_{n-1}$ denotes the cubic matrix $V(w)$ whose $i$th row has columns $i,i+1,w_i$, with subscripts and column labels taken modulo $n$ from zero. Letters $\mathtt a,\mathtt b,\ldots$ stand for $10,11,\ldots$. In each word the entries permute the labels and avoid $i,i+1$. For the family of translation matrices use all triples $(h,j,r)$ of Section~\ref{c:sparse}. In a component the three neighbors of $(a,b)$, $0\le a<h$, $0\le b<r$, are
\[
 (a,b),\qquad (a+1\bmod h,b),\qquad
 \begin{cases}
 (a,b+1)& b+1<r,\\
 (a-j\bmod h,0)&b+1=r .
 \end{cases}
\]
Use $n/(hr)$ copies. The cyclic triples are exactly those of greatest common divisor one.

For a cubic matrix $V$ put
\[
 a_n=\min_{T\in\A_n^3}\per T,\qquad c_n=\min_{T\in\C_n^3}\per T.
\]
The last two columns of Table~\ref{c:oneexamples} use Lemma~\ref{c:coef}. The witness column may be obtained by expanding the permanent on any row and retaining only its three possible entries, with the empty permanent equal to one.

\begin{table}[htbp]
\centering\small
\caption{Three ones per line. A dash denotes a minimum attained by a circulant.}\label{c:oneexamples}
\begin{tabular}{rlrrr}
\toprule
$n$&$w$&$\per V(w)$&$a_n$&$c_n$\\
\midrule
3&---&---&6&6\\
4&---&---&9&9\\
5&\texttt{24103}&12&13&13\\
6&---&---&17&17\\
7&---&---&24&24\\
8&---&---&33&33\\
9&\texttt{378612045}&42&42&45\\
10&\texttt{8967210453}&64&65&65\\
11&\texttt{4875921a036}&86&91&91\\
12&---&---&113&113\\
13&\texttt{7b8612c5a4093}&158&159&159\\
14&\texttt{6a1c8b93d54072}&228&229&229\\
15&\texttt{6b70c94e12da835}&300&304&304\\
16&\texttt{adcb2f01458e7639}&416&417&417\\
17&\texttt{cb0e723g16495a8df}&580&581&581\\
18&\texttt{beg27c0ad4f3h59681}&788&809&809\\
19&\texttt{f851gdb2c0h4ia937e6}&1091&1105&1105\\
20&\texttt{f7jhg1e953642ia8c0bd}&1528&1537&1537\\
21&\texttt{h3b62ck5efi9147j8d0ag}&2036&2064&2064\\
22&\texttt{jaki0bd5cf837hl192eg46}&2790&2953&2953\\
23&\texttt{ihg0f72be649jkm358la1cd}&3974&4097&4097\\
24&\texttt{nmfi9j2gh85k3b10ela74d6c}&5439&5508&5508\\
25&\texttt{k65cge4dj2l3afh80onb7i91m}&7596&7623&7633\\
26&\texttt{6elng7h4ad2pkbm83c1io950fj}&10551&10561&10561\\
27&\texttt{g9i7f2kel6op3ba01qnm8ch4jd5}&14619&14874&14874\\
28&\texttt{7fp0dqk9oi54nrbj3g1a28e6hclm}&18196&20064&20296\\
29&\texttt{468qmrlhnbk9pa03sc2dofe15jig7}&26499&28249&28249\\
30&\texttt{mapd17tes25jhqiokrb86f49g03lcn}&35114&38405&38405\\
\bottomrule
\end{tabular}
\end{table}

For the complementary comparison let $\bar a_n,\bar c_n$ be the corresponding minima of $\per\overline T$. In Table~\ref{c:zeroexamples} we give $g_n=\bar a_n-\per\overline V$ and $g'_n=\bar c_n-\per\overline V$. For brevity the last column records the difference $g'_n-g_n$. At order twelve take the triple displayed in place of a word. The last three rows are used only for the girth construction.

\begin{table}[htbp]
\centering\small
\caption{Three zeros per line. The word gives the zero positions.}\label{c:zeroexamples}
\begin{tabular}{@{}r@{\quad}l@{\quad}rr@{}}
\toprule
$n$&$w$ or $(h,j,r)$&$g_n$&$g'_n-g_n$\\
\midrule
9&\texttt{378612045}&0&6\\
10&\texttt{7951082436}&5&0\\
11&\texttt{4856a913072}&88&0\\
12&$(6,2,2)$&0&257\\
13&\texttt{b76810ca52349}&280&0\\
14&\texttt{7c8ba294d10653}&11981&0\\
15&\texttt{c8d0b13e462795a}&388784&0\\
16&\texttt{b8fa02d4c6e53179}&3191897&34368\\
17&\texttt{ec7d1gb0524f8693a}&45148394&0\\
18&\texttt{46h79eacfd02g3b158}&560473121&0\\
19&\texttt{c68dbeig5f279h041a3}&7489194260&0\\
20&\texttt{ac6fdbe0i3h8g91j7425}&108907849841&0\\
21&\texttt{eahbf1k24gj053i7c68d9}&1686610115470&0\\
22&\texttt{b97igk0elh5824ajc61d3f}&27887986572651&0\\
23&\texttt{g6afche3dkmj20i9bl81475}&490303614197744&0\\
24&\texttt{fhdig9041n25l7bkmec6a8j3}&9114587392601275&0\\
25&\texttt{j5lfckdimoe092861b3nag4h7}&178677640654756232&1652306028440\\
26&\texttt{dm6niapg4o1759j2k0b3c8ehlf}&3687461868887868465&0\\
27&\texttt{hncae20i16fo7kqmp5bg93d4l8j}&79732163393066313024&757490633948592\\
28&\texttt{dhjc0l3ofq2kmibnp759gar14e68}&1807369298804603190000&13822921182179432\\
29&\texttt{kn9hf1am5jgs3pi0q8cod4erb26l7}&---&---\\
30&\texttt{c6indla4jehfrtk2s5o0pg1b79m38q}&---&---\\
31&\texttt{gtnk0d3bpe2qhrimo7sa859juf1l46c}&---&---\\
\bottomrule
\end{tabular}
\end{table}

For a direct verification of the second table, let $S_i$ be the support of row $i$ of the zero pattern. Start with $F_0(\varnothing)=1$, all other values zero. For $0\le i<n$ take
\[
 F_{i+1}(U)=F_i(U)+\sum_{j\in S_i\cap U}F_i(U\setminus\{j\}).
\]
The first term skips the row. Each other term uses the indicated column. Thus $m_l=\sum_{|U|=l}F_n(U)$, and \eqref{c:int} gives the answer. Equivalently one may keep the size $l$ as an extra index and erase from $U$ the columns absent from every later row, adding entries with equal indices. For each $n$ apply the recurrence to the displayed matrix and to each of the triples. For instance at order sixteen there are $44$ triples. The least complementary permanent is $845150111201$ on these triples and $845150145569$ on the cyclic ones. The given word yields $845146919304$.
For the girth assertion at $n=15$ and $17\le n\le31$, the row sets from the table satisfy
\[
 |S_i\cap S_j|\le1\quad(i\ne j),\qquad
 S_i\cap S_j,\ S_j\cap S_l,\ S_l\cap S_i\ne\varnothing
 \ \Longrightarrow\ S_i\cap S_j\cap S_l\ne\varnothing
\]
for distinct indices, by pair and triple intersection. These are exactly the checks excluding quadrilaterals and hexagons.

\subsection*{The negative cases}
By \cite[Table~1]{CW}, the cubic minima for $n=3,4,6,7,8,9$ are $6,9,17,24,33,42$, respectively. For line sum $n-3$ the minima for $4\le n\le9$ are $1,2,17,144,1249,12000$ in order. The first five of the latter are attained by circulants, as is seen by taking the triples
\[
 (2,1,2),\ (5,1,1),\ (2,0,3),\ (7,1,1),\ (4,1,2)
\]
for the zero pattern. At $n=9$ both minima are attained by the triple $(3,0,3)$ for the cubic pattern.

We include an independent finite verification of both order-twelve minima reported in \cite{Lavi}. Read a matrix row by row with $1>0$. Some representative in each class is lexicographically greatest under row and column permutations. In such a representative the rows are nonincreasing. Columns with the same prefix are consecutive, and among these columns the next row must put its ones first. Moreover each prefix of rows is itself lexicographically greatest under permutations of those rows and all columns, since any improvement would improve the whole matrix.

Starting with no rows, append every triple of columns satisfying the first two ordering conditions. No column may exceed three entries, and a column whose deficit equals the number of rows still to be placed must be used. After $5,8,10$ rows retain only greatest prefixes. To test a prefix, begin with one block of twelve columns. Try each remaining row in the next position, putting its ones first in each current block. If the resulting row is greater than the given row, discard the prefix. A smaller row ends that branch. For a tie split each block into its ones and zeros, omit empty blocks and continue on the remaining rows. This tries every possible improvement since sorting within equal column prefixes is optimal. The numbers retained by depth are
\[
\begin{array}{c|rrrrrrr}
 \text{depth}&0&1&2&3&4&5&6\\
 \hline
 &1&1&4&29&276&360&4352\\[2pt]
 \text{depth}&7&8&9&10&11&12&\\
 \hline
 &55902&89914&681806&939668&1089849&133616&
\end{array}
\]
Taking the least of the permanents of the final matrices and, separately, their complements gives $113$ and $17846856$. For either calculation one can use $f(\varnothing)=1$ and
\[
 f(U)=\sum_{j\in U}V_{12-|U|,j}\, f(U\setminus\{j\})
\]
on the matrix in question. The triple $(3,0,4)$ realizes the first value and $(6,2,2)$ realizes the second for the complement. The first is cyclic. The second gives a group with invariant factors $2,6$.

This proves all the negative assertions. The positive comparisons in the two tables, Lemmas~\ref{c:geom} and~\ref{c:avg} with the direct sums following them, and Theorem~\ref{c:g8} complete the proof of Theorem~\ref{c:minimum}.

\section{AI declaration} AI tools assisted in the typesetting, language editing and verification of the manuscript. The author assumes full responsibility for its contents.

\end{document}